\documentclass[11pt, reqno]{article}

\usepackage[utf8]{inputenc}
\usepackage[T1]{fontenc}

\usepackage{setspace}
\usepackage[margin=1in]{geometry}
\usepackage{parskip}
\usepackage[sc]{mathpazo}
\usepackage[T1]{eulervm}
\usepackage[scaled]{helvet}

\usepackage{caption}
\usepackage{tikz}
\usepackage[sc]{mathpazo}
\usetikzlibrary{arrows.meta}
\definecolor{profile}{HTML}{B66B20}
\definecolor{pathblue}{HTML}{17669B}
\definecolor{lattice}{HTML}{DFE3E7}
\tikzset{walk/.style={draw=pathblue,line width=1.35pt,line cap=round,line join=round},
  direction/.style={-{Stealth[length=4pt,width=3pt]},draw=pathblue,line width=1.35pt},
  profilemark/.style={circle,fill=profile,inner sep=1.9pt},
  labeltext/.style={font=\small,fill=white,inner sep=1.5pt}}

\usepackage{amsmath,amsthm, amssymb, amsfonts}
\usepackage{mathtools}
\usepackage{graphicx}
\usepackage[hidelinks]{hyperref}

\theoremstyle{plain}
\newtheorem{theorem}{Theorem}
\newtheorem{lemma}[theorem]{Lemma}
\newtheorem{proposition}[theorem]{Proposition}
\newtheorem{corollary}[theorem]{Corollary}

\theoremstyle{definition}
\newtheorem{definition}[theorem]{Definition}
\newtheorem{remark}[theorem]{Remark}
\newtheorem{example}[theorem]{Example}

\newcommand{\ind}[1]{\mathbf{1}_{\{ #1 \}}}

\newcommand{\R}{\mathbb{R}}
\newcommand{\Z}{\mathbb{Z}}

\title{A new Fredholm kernel for the KPZ fixed point}
\author{Mustazee Rahman\thanks{\textsc{Department of Mathematical Sciences, Durham University}. \textit{Email}: \texttt{mustazee@gmail.com}}}
\date{}

\begin{document}
\maketitle
\begin{abstract}
\noindent We give a new Fredholm determinant formula for the KPZ fixed point starting from differentiable initial profiles. The kernel is an explicit convergent series of ordered integrals that expands the law in the slope of the profile around flat data. Truncating the series approximates the law with a superexponentially small error, and the kernel is also an integral of rank-one operators. For one-sided profiles, we prove that the kernel coincides with the Brownian scattering kernel of Matetski, Quastel and Remenik. Our series is the Dyson expansion of their scattering kernel, obtained by iterating the method of images along the graph of the profile. As applications, we obtain formulas for piecewise linear profiles and for half-parabolic profiles with curvature $\kappa < 3/4$. The derivation starts from Bernoulli last-passage percolation, analysed through the RSK correspondence and the Eynard–Mehta method. A new combinatorial argument solves the associated biorthogonalisation problem explicitly, in terms of difference Gon\v{c}arov polynomials. This yields a discrete Fredholm determinant formula for arbitrary initial data, whose KPZ scaling limit gives our result.
\end{abstract}

\newpage

\setcounter{tocdepth}{2}
\tableofcontents
\newpage

\section{The KPZ universality class} \label{sec:intro}

The Kardar--Parisi--Zhang (KPZ) universality class comprises models of random interface growth with local stochastic dynamics, whose
large-scale fluctuations are expected to share universal scaling exponents and limits; see the surveys \cite{CoKPZ,QuKPZ,Spohnsurvey,Zyg}.
Its namesake, the KPZ equation \cite{KPZ}, predicted the characteristic scaling exponents. Other central examples include directed last-passage percolation
and asymmetric simple exclusion processes, whose exact distribution formulas have enabled rigorous results on these fluctuations and
their scaling limits \cite{ACH,ACQ,BDJ,BL1,BLSZ,CH,DOV,Josh,JR,MQR,Liu,TW2}.

\subsection{Initial data and the KPZ fixed point}

The KPZ fixed point is a Markov process on height profiles $\mathbf{h}(x,t)$ introduced by Matetski, Quastel and Remenik in \cite{MQR} as the scaling limit of TASEP.
It is expected to describe the large-scale evolution of all models in the KPZ universality class.

Its dependence on initial data also has a geometric description through the directed landscape $\mathcal{L}$, introduced by Dauvergne, Ortmann and Vir\'ag \cite{DOV}. For an admissible initial profile $h_0(x)$, the evolution of the fixed point satisfies, as a space-time process,
\begin{equation} \label{eqn:KPZvariationalformula}
    \mathbf{h}(x,t;h_0) \stackrel{d}{=} \sup_{y\in\R}\big\{h_0(y)+\mathcal{L}(y,0;x,t)\big\}.
\end{equation}
The identification of the KPZ fixed point with this variational formula is established in \cite{DV, NQR}. We write $\mathcal{L}(h_0;x,t)$ for the supremum on the right. Thus the initial profile specifies the rewards available at possible starting points, and the evolution selects the largest reward plus the landscape value. Flat data give all starting points the same reward, whereas a narrow wedge fixes a single starting point. These choices give the familiar Airy-one and Airy-two processes.

For a general initial profile, the variational formula expresses the geometric dependence through a random optimisation problem. The Brownian scattering formula in \cite{MQR} expresses it through a Fredholm determinant involving a boundary-hitting problem. Here, we provide a third description. Its purpose is to answer the following natural question:
\begin{quote}
    \emph{How can the dependence on the initial profile be made explicit in the Fredholm kernel?}
\end{quote}

We find that the kernel has a presentation as an \emph{ordered series} involving the slopes of the initial profile. The rigorous statement is in our main theorem, Theorem \ref{thm:KPZfpformula} below. The kernel is assembled through an ordered exponential whose exponent is an operator-valued line integral along the graph of the profile (see Remark \ref{rem:connection}). For one-sided profiles, we identify the kernel with the Brownian scattering operator of \cite{MQR}; see Theorem \ref{thm:MQRbridge}.
Our kernel can be interpreted as the so-called Dyson series of the scattering operator, obtained by an iterated method of images construction (see Section \ref{sec:dyson}).

\subsection{Comparison to previous works}
Our main result gives a representation of the fixed-point law on a more regular class of initial profiles than that treated in \cite{MQR}. Its contribution lies in the explicit series and the organisation of its dependence on the initial data. The Brownian scattering formula remains the natural general framework, and our representation offers a complementary way to analyse the initial-data dependence within it.

We derive the formula from Bernoulli last-passage percolation, also known as the Sepp\"al\"ainen--Johansson model \cite{Sep,Joplanc}. The discrete analysis uses the dual Burge version of the RSK correspondence, intertwining with nonintersecting Bernoulli walks, and the Eynard--Mehta method. These structures connect the model to a determinantal process. The essential further step is to solve the associated biorthogonalisation problem in a form that makes the initial condition explicit and is suitable for taking a scaling limit.

There is a substantial literature on this problem. The construction of \cite{MQR} solves the biorthogonal representation of TASEP developed in \cite{BFPS,Sas}, obtaining kernels expressed through random-walk hitting probabilities. Matetski and Remenik \cite{MR,MRinhom} extend that method to a broad range of interacting particle systems. Arai \cite{Aria} obtains formulas and KPZ limits for geometric and Bernoulli discrete-time TASEPs. Bisi, Liao, Saenz and Zygouras \cite{BLSZ} develop an RSK and intertwining approach for inhomogeneous discrete-time TASEP, leading to a boundary-value problem and a hitting-probability representation.

The polynomials in our biorthogonalisation problem are difference Gon\v{c}arov polynomials; see \cite[Section 2]{ASY} and the earlier work \cite{KSY}. We develop an expansion of the resulting kernel that makes the values and slopes of the initial profile explicit. We then derive contour formulas for this expansion and prove their convergence under KPZ scaling, obtaining the series of Theorem \ref{thm:KPZfpformula} below.

For one-sided differentiable initial data, Theorem \ref{thm:MQRbridge} identifies our series directly with the Brownian scattering kernel. Related explicit formulas include the finite-wedge inclusion--exclusion expansions in \cite[Appendix A.1]{QRKP}. Continuum barrier formulas for the Airy processes were developed in \cite{CQR,QRAiryone}, and the relation between extended and path-integral kernels is treated systematically in \cite{BCR}. For compactly defined initial data, Liao and Liu \cite[Sections 6.1--6.2]{LL} give an equal-time contour formula and compare it with the path-integral formula. Their initial-data dependence is encoded in a different kernel, rather than in a series involving the slope.

\subsection{Formula for the law of the KPZ fixed point}

The KPZ fixed point has the following scale invariance:
\begin{equation} \label{eqn:kpzscaleinvariance}
    \frac{\mathcal{L}(h_0; \lambda^2x, \lambda^3 t)}{\lambda} \stackrel{d}{=} \mathcal{L}(h_0^{\lambda};x,t), \quad
    h^{\lambda}_0(x) = \frac{h_0(\lambda^2 x)}{\lambda} \;\text{for}\; \lambda>0.
\end{equation}
Consequently, to describe the fixed-time law of the KPZ fixed point, it is enough to do so for time $t=1$.
Describing the multi-time law of the KPZ fixed point is a different challenge; see \cite{JR, LL, Liu, Ra} for results in that direction.

\begin{theorem} \label{thm:KPZfpformula}
    Let $h_0 : \R \to \R$ be a differentiable function with a bounded derivative: $$||h_0'||_{\sup} = \sup_{u \in \R}\, |h_0'(u)| < \infty.$$
    Let $\eta_1 > \eta_2 > \cdots > \eta_m$ and $a_1, \ldots, a_m$ be real numbers. Then,
    $$ \mathbb{P}(\mathcal{L}(h_0;\eta_i,1) \leq a_i, \;1\leq i \leq m) = \det(I-\chi_a \Lambda^{KPZ} \chi_a)_{L^2(\R \times [m])}.$$
    The kernel is as follows. Firstly, $\chi_a(\xi,i) = \ind{\xi > a_i}$ is a projection. The kernel
    $$\Lambda^{KPZ}(\xi_1,i;\xi_2,j) = - e^{\partial^2(\eta_i-\eta_j)}(\xi_1,\xi_2)\, \ind{\eta_i > \eta_j} + \mathcal{J}^{h_0}(\xi_1, \eta_i; \xi_2, \eta_j).$$
    Here $e^{\partial^2 \eta}$ for $\eta > 0$ is the heat kernel:
    $$e^{\partial^2 \eta}(\xi_1,\xi_2) = \frac{1}{\sqrt{4 \pi \eta}} e^{- \frac{(\xi_1-\xi_2)^2}{4 \eta}}.$$
    The kernel $\mathcal{J}^{h_0}$ has an expression as an alternating series:
    $$\mathcal{J}^{h_0} = \mathcal J_0 - \mathcal J_1 + \mathcal J_2 - \mathcal J_3 +  \cdots$$
    where
    \begin{align*}
        \mathcal J_k(\xi_1,\eta_1;\xi_2,\eta_2) & =  \int_{\R^{k+1}} du_1 \cdots du_{k+1} \, \ind{u_1 > u_2 > \cdots > u_{k+1}}\\
        & \frac{1}{(2\pi \mathbf{i})^{k+2}} \oint_{\mathcal C_{\langle}}dz_0 \oint_{d+\mathbf{i}\R}dz_1 \cdots \oint_{d+\mathbf{i}\R}dz_k \oint_{\mathcal{C}_{\rangle}}dz_{k+1}\\
        & \frac{e^{\frac{1}{3}z_0^3 +(\eta_1-u_1)z_0^2-(\xi_1-h_0(u_1))z_0}}{e^{\frac{1}{3}z_{k+1}^3 +(\eta_2-u_{k+1})z_{k+1}^2-(\xi_2-h_0(u_{k+1}))z_{k+1}}} \\
        & \prod_{i=0}^k 2z_i \, \prod_{i=1}^k \frac{h_0'(u_i)}{z_i+z_{i-1}} \, e^{z_i^2(u_i-u_{i+1}) + z_i(h_0(u_{i+1})-h_0(u_i))}.
    \end{align*}
    The integration contours are as follows. The contour $d + \mathbf{i}\R$ is the vertical line $\{\Re(z)=d\}$ with $d > 0$ and oriented upwards.
    The contour $\mathcal{C}_{\langle}$ is the ``Airy contour": $\{ d + te^{\pm \mathbf{i} \pi/3}\,; t\geq 0\}$ oriented from $\infty e^{-\mathbf{i}\pi/3}$ to $\infty e^{\mathbf{i}\pi/3}$.
    The contour $\mathcal{C}_{\rangle} = -\mathcal{C}_{\langle}$ is the reverse Airy contour oriented in reverse order to the Airy contour.

    The series expansion of $\mathcal{J}^{h_0}$ converges, and $\chi_a \Lambda^{KPZ}\chi_a$ is a well-defined kernel on $L^2(\R \times [m])$ with a finite Fredholm determinant after applying an appropriate conjugation.
\end{theorem}

Some comments on the formula are in order.

In each $\mathcal{J}_k$, the contour integrals are performed first and the $u$-integrals last;
for initial data that are not one-sided, the $u$-integrals converge only in this iterated sense.

Suppose for $a \in \R$, $Y:[a,\infty) \to \R$ is a differentiable function with a bounded derivative.
Consider the one-sided initial condition $$h_0 = \begin{cases} Y(u) & u \geq a \\ -\infty & u < a \end{cases}.$$
For such initial conditions, the formula in Theorem \ref{thm:KPZfpformula} holds with the integration over the $u$-variables, in the $\mathcal J_k$s,
restricted to the domain $[a,\infty)^{k+1}$. Indeed, we initially derive the formula for such initial conditions and then take the $a \to -\infty$
limit to get the formula in Theorem \ref{thm:KPZfpformula}.

In Theorem \ref{thm:BLPkernelformula} we provide an analogous Fredholm determinant formula for passage times in Bernoulli last passage percolation.
The underlying discrete formula, Theorem \ref{thm:BLPtoppath}, holds for every initial configuration; Theorem \ref{thm:BLPkernelformula} gives the contour-series form used in the scaling analysis. These formulas might be of independent interest.

The regularity assumption on $h_0$ allows us to control the ordered series and its scaling limit. Section \ref{sec:parabolaexample} proves a formula for half-parabolic profiles with curvature $0<\kappa<3/4$ by smooth truncation. This extension is separate from Theorem \ref{thm:KPZfpformula}.

For one-sided differentiable data, Theorem \ref{thm:MQRbridge} identifies the series with the Brownian scattering kernel of \cite{MQR}. The proof in Section \ref{sec:MQRbridge} interprets the ordered series as successive corrections to the method of images for Brownian motion at a moving boundary. Reflection solves the flat-boundary problem exactly; a varying boundary introduces a correction proportional to its derivative. Iterating these corrections gives the Dyson-series interpretation of $\mathcal{J}^{h_0}$. Iterated-integral expansions and Volterra equations for Brownian passage through moving boundaries have a classical literature; see \cite{DurbinWilliams,Peskir}.

\subsection{Rank-one form and approximation by a finite series} \label{sec:rankoneintro}
The series has a useful rank-one form. Let $h_0$ be as in Theorem
\ref{thm:KPZfpformula}. Then
\[
 \mathcal J^{h_0}(\xi_1,\eta_1;\xi_2,\eta_2)
 =\int_{\R} A_u(\xi_1,\eta_1)B_u(\xi_2,\eta_2)\,du,
\]
where
\[
 B_u(\xi,\eta)=e^{\frac23(u-\eta)^3+(u-\eta)(\xi-h_0(u))}
 \mathrm{Ai}\big(\xi-h_0(u)+(u-\eta)^2\big),\qquad
 A_u=\sum_{k\geq0}(-1)^ka_k(u).
\]
Here $a_k(u)$ is obtained from $\mathcal J_k$ by fixing
$u_{k+1}=u$ and omitting the last contour integral; see \eqref{eqn:ak}.
Proposition \ref{prop:rankone} proves absolute convergence
and gives uniform bounds on the series and its tails. The two
factors supply decay at opposite ends: $A_u$ decays like $e^{-cu^3}$
as $u\to+\infty$, while $B_u$ decays like $e^{-\frac43|u|^3}$ as
$u\to-\infty$ and $A_u$ grows at most exponentially there. The
proposition also expresses $A_u$ using an ordered exponential; the
piecewise linear example below reduces it to a finite product of
exponentials.

For one-sided data, with $h_0=-\infty$ on $(-\infty,0)$ and $h_0$
differentiable with a bounded derivative on $[0,\infty)$, the
$u$-integral localises to $[0,\infty)$:
$\mathcal J^{h_0}=\int_0^\infty A_uB_u\,du$
(Remark \ref{rem:rankoneonesided}). This is the form used to identify
$\mathcal J^{h_0}$ with the Brownian scattering kernel.

The same estimates give an approximation of the fixed-point law by
retaining finitely many terms. This applies both to the two-sided
profiles of Theorem \ref{thm:KPZfpformula} and to the one-sided
profiles just described.

\begin{corollary}[Approximation by truncation]\label{cor:truncation}
Let $h_0$ be as in Theorem \ref{thm:KPZfpformula}, or one-sided as above. Set
\[
 \mathcal J^{[N]}=\sum_{k=0}^N(-1)^k\mathcal J_k,\qquad
 \Lambda^{[N]}(\xi_1,i;\xi_2,j)
 =-e^{(\eta_i-\eta_j)\partial^2}(\xi_1,\xi_2)
 \mathbf1_{\eta_i>\eta_j}
 +\mathcal J^{[N]}(\xi_1,\eta_i;\xi_2,\eta_j).
\]
For fixed $a\in\R$ and $B>0$, there is $C\geq1$, depending only
on $a,B$ and $D=\max(1,|h_0(0)|,\|h_0'\|_\infty)$, such that,
for $\xi_1,\xi_2\geq a$ and $|\eta_1|,|\eta_2|\leq B$,
\begin{equation}\label{eqn:truncationkernel}
 \big|\mathcal J^{h_0}-\mathcal J^{[N]}\big|
 (\xi_1,\eta_1;\xi_2,\eta_2)
 \leq e^{-\xi_1-\xi_2}\epsilon_N,\qquad
 \epsilon_N=\sum_{k>N}C^{k+1}
 \frac{\Gamma((k+1)/6)}{\Gamma((k+1)/2)} \leq \left( \frac{C'}{N}\right)^{N/3}.
\end{equation}
For fixed $\eta_1>\cdots>\eta_m$ and thresholds $a_1,\ldots,a_m$,
the Fredholm determinants
\[
 D_N=\det(I-\chi_a\Lambda^{[N]}\chi_a)_{L^2(\R\times[m])}
\]
are well defined by their absolutely convergent Fredholm series
after conjugation, and there is $C_0$, independent of $N$, such that
\begin{equation}\label{eqn:truncationdeterminant}
 \left|D_N-
 \mathbb P\big(\mathcal L(h_0;\eta_i,1)\leq a_i,\ 1\leq i\leq m\big)
 \right|\leq C_0\epsilon_N.
\end{equation}
Here take $a=\min_i a_i$ and $B\geq\max_i|\eta_i|$ in
\eqref{eqn:truncationkernel}; for one-sided data the derivative norm
is taken on $[0,\infty)$. The error $\epsilon_N$ tends to zero
faster than any geometric sequence.
\end{corollary}

The proof, given in Section \ref{sec:truncationproof}, uses the
uniform series estimate and Hadamard's inequality. In particular,
the approximation controls the distribution itself, as well as its
kernel.

\subsection{Examples}
\begin{example}[Half-flat] \label{ex:halfflat}
The half-flat initial condition is $h_{hf}(u) = 0$ on $[0,\infty)$ and equal to $-\infty$ otherwise.
The process $\eta \mapsto \mathcal{L}(h_{hf};\eta,1)$ is called the Airy-two-to-one process \cite{BFS}.

In this case the integration over the $u$-variables is restricted to $u_i \geq 0$. The kernel $\mathcal J_0$
is the only non-vanishing component of $\mathcal{J}^{h_{hf}}$. It equals
$$ \mathcal{J}^{h_{hf}}(\xi_1,\eta_1;\xi_2,\eta_2) = \int_0^{\infty} du \, \frac{1}{(2\pi \mathbf{i})^2} \oint_{\mathcal{C}_{\langle}} dz \oint_{\mathcal{C}_{\rangle}} dw\,
2z \frac{e^{\frac{1}{3}z^3+(\eta_1-u)z^2-\xi_1z}}{e^{\frac{1}{3}w^3+(\eta_2-u)w^2-\xi_2w}}$$
We can deform the $z$-contour to have an angle of opening $\pi/4$ and deform the $w$-contour to the vertical line $-d'+\mathbf{i}\R$ with $0< d' < d$,
whereby we shall have $\Re(w^2-z^2) < 0$.
Then we can perform the $u$-integration first and deform contours back to find
$$ \mathcal{J}^{h_0}(\xi_1,\eta_1;\xi_2,\eta_2) = \frac{1}{(2\pi \mathbf{i})^2} \oint_{\mathcal{C}_{\langle}} dz \oint_{\mathcal{C'}_{\rangle}} dw\,
\frac{e^{\frac{1}{3}z^3+\eta_1z^2-\xi_1z}}{e^{\frac{1}{3}w^3+\eta_2w^2-\xi_2w}} \, \frac{2z}{z^2-w^2}.$$
Here $\mathcal{C'}_{\rangle}$ is a slightly shifted reverse Airy contour lying to the right of $-\mathcal{C}_{\langle}$ to ensure that the pole at $z+w=0$ is not encountered.
This matches the formula from \cite{BFS}. For its relation to the supremum of the Airy-two process minus a parabola on a half-line, see \cite{QRhalf}.
\end{example}

\begin{example}[Flat]\label{ex:flat}
For $h_{flat}(u)\equiv0$, the process
$\eta\mapsto\mathcal L(h_{flat};\eta,1)$ is the Airy-one process
\cite{BFPS,Sas}. Since $h_{flat}'=0$, only $\mathcal J_0$ contributes.
Changing $w\mapsto-w$ in its contour formula, and reversing the
orientation of the resulting $w$-contour, gives
\[
\mathcal J^{h_{flat}}
=\int_\R du\,\frac1{(2\pi\mathbf i)^2}
\oint_{\mathcal C_\langle}dz\oint_{\mathcal C_\langle}dw\,
2z\,e^{z^3/3+w^3/3+\eta_1z^2-\eta_2w^2-\xi_1z-\xi_2w
+u(w^2-z^2)}.
\]
Split the $u$-integral at zero. For $u>0$, take $w$ on a
vertical line and $z$ on rays of angles $\pm\pi/4$ to its right,
so that $\Re(w^2-z^2)<0$; for $u<0$, interchange these choices.
Integrating in $u$ gives two double contour integrals with
opposite signs and the common factor $2z/(z^2-w^2)$.
Deforming their contours to agree cancels the double integrals,
leaving the residue at $w=z$. Thus
\[
\mathcal J^{h_{flat}}(\xi_1,\eta_1;\xi_2,\eta_2)
=\frac1{2\pi\mathbf i}\oint_{\mathcal C_\langle}dz\,
e^{2z^3/3+(\eta_1-\eta_2)z^2-(\xi_1+\xi_2)z},
\]
which is the kernel in \cite{BFPS,Sas}.
For continuum hitting probabilities for the Airy-one process,
see \cite{QRAiryone}.
\end{example}

\begin{example}[Piecewise linear initial data] \label{ex:piecewiselinear}
Suppose $h_0(u)=-\infty$ for $u<0$, and $h_0$ is continuous and
piecewise linear on $[0,\infty)$, with a constant tail. Write
$0=b_0<b_1<\cdots<b_m=b$, let $c_j$ be its slope on
$(b_{j-1},b_j)$, and suppose $h_0(u)=H=h_0(b)$ for $u\geq b$.

Let $Z$ denote multiplication by $z$ acting on functions of a complex variable. Define
\[
 (Kf)(z)=\frac{1}{2\pi\mathbf i}\oint_{d+\mathbf i\R}
 \frac{2z}{z+\zeta}f(\zeta)\,d\zeta,
 \qquad G_c=c(K+Z)-Z^2,\qquad \mathfrak f(z)=2z,
\]
where $d>0$ and the vertical contour is oriented upwards.
For $b_{j-1}\leq u\leq b_j$, put
\[
 P_j(u)=e^{-(b_m-b_{m-1})G_{c_m}}\cdots
 e^{-(b_{j+1}-b_j)G_{c_{j+1}}}
 e^{-(b_j-u)G_{c_j}}.
\]
The product preceding the last factor is empty when $j=m$.
Define
\begin{align*}
 A_u(\xi_1,\eta_1)
 &=\frac{1}{2\pi\mathbf i}\oint_{\mathcal C_\langle}dz\,
 e^{z^3/3+(\eta_1-b)z^2-(\xi_1-H)z}
 [P_j(u)\mathfrak f](z),\qquad b_{j-1}\leq u\leq b_j,\\
 B_u(\xi_2,\eta_2)
 &=e^{\frac23(u-\eta_2)^3+(u-\eta_2)(\xi_2-h_0(u))}
 \mathrm{Ai}\big(\xi_2-h_0(u)+(u-\eta_2)^2\big).
\end{align*}
Then the kernel is
\begin{equation}\label{eqn:piecewiselinearexample}
\begin{split}
 \mathcal J^{h_0}(\xi_1,\eta_1;\xi_2,\eta_2)
 ={}&\sum_{j=1}^m\int_{b_{j-1}}^{b_j}
 A_u(\xi_1,\eta_1)B_u(\xi_2,\eta_2)\,du\\
 &+\mathcal J^{h_{\mathrm{hf}}}
 (\xi_1-H,\eta_1-b;\xi_2-H,\eta_2-b),
\end{split}
\end{equation}
where $h_{\mathrm{hf}}$ is the half-flat profile of Example
\ref{ex:halfflat}. The exponentials are interpreted through the
contour-integrated series of Section \ref{sec:rankone}.
The formula follows from Corollary \ref{cor:piecewiselinear} and
Proposition \ref{prop:rankone}; the estimates in Section
\ref{sec:rankone} justify convergence and passage to the limit
when the corners are smoothed.
\end{example}

\subsection{A Formula in terms of Airy functions} \label{sec:airyform}
Define the integral operator with kernel $\mathcal{S}_{\eta}$ as
\begin{equation} \label{eqn:Seta}
    \mathcal{S}_{\eta}(\xi_1,\xi_2) = \frac{1}{2\pi \mathbf{i}} \oint_{\mathcal{C}_{\langle}}dz \, e^{\frac{1}{3}z^3+\eta z^2-(\xi_2-\xi_1)z} = e^{\frac{2}{3}\eta^3+\eta(\xi_2-\xi_1)}\mathrm{Ai}(\xi_2-\xi_1+\eta^2).
\end{equation}
As an operator we have
$$ \mathcal{S}_{\eta} = e^{\eta \partial^2 + \frac{1}{3}\partial^3}.$$

A computation shows that, given an operator $\mathcal{R}$ with integral kernel $\mathcal{R}(\xi,\xi')$,
\begin{equation} \label{eqn:SRS}
    \mathcal{S}_{\eta_1}^{*} \mathcal{R} \mathcal{S}_{-\eta_2}(\xi_1,\xi_2) =
    \frac{1}{(2\pi \mathbf{i})^{2}} \oint_{\mathcal C_{\langle}}dz \oint_{\mathcal{C}_{\rangle}}d\zeta\,
    \frac{e^{\frac{1}{3}z^3 +\eta_1 z^2-\xi_1 z}}{e^{\frac{1}{3}\zeta^3 +\eta_2 \zeta^2-\xi_2 \zeta}}\, \int_{\R} d\xi \int_{\R} d\xi' \mathcal{R}(\xi,\xi') \, e^{\xi z - \xi' \zeta}.
\end{equation}
This fits the framework for the kernel $\mathcal{J}^{h_0}$.
We then arrive at the following corollary of Theorem \ref{thm:KPZfpformula}, proved at the end of Section \ref{sec:mainthmproof}.

\begin{corollary} \label{cor:kpzoperator}
For an initial condition $h_0$, the kernel is
$$\Lambda^{KPZ}(\cdot,i; \cdot,j) = e^{\eta_i \partial^2} \left (- I \cdot \ind{\eta_i>\eta_j} + e^{-\frac{1}{3}\partial^3} \mathcal{R}^{h_0} e^{\frac{1}{3}\partial^3}\right )e^{-\eta_j \partial^2}.$$
We have that
$$ e^{-\frac{1}{3}\partial^3} \mathcal{R}^{h_0} e^{\frac{1}{3}\partial^3} = \mathcal{R}_0 - \mathcal{R}_1 + \mathcal{R}_2 - \mathcal{R}_3 +  \cdots$$
where, with the convention $\lambda_{k+1} := 0$,
\begin{align*}
    \mathcal{R}_k(\xi_1,\xi_2) &= -2\partial_{\xi_1}\, \int_{\R^{k+1}}du_1 \ldots du_{k+1}\, \int_{[0,\infty)^k}d\lambda_1 \ldots d\lambda_k \, \ind{u_1 > u_2 > \cdots > u_{k+1}} \\
    & \mathrm{Ai}(\xi_1 - h_0(u_1)+u_1^2+\lambda_1)\, \mathrm{Ai}(\xi_2-h_0(u_{k+1})+u_{k+1}^2) \\
    & e^{-\frac{2}{3}u_1^3 -u_1(\xi_1-h_0(u_1)+\lambda_1) +\frac{2}{3}u_{k+1}^3 +u_{k+1}(\xi_2-h_0(u_{k+1}))} \\
    & \prod_{i=1}^k h_0'(u_i)\, \frac{(h_0(u_i)-h_0(u_{i+1})+\lambda_i+ \lambda_{i+1})}{\sqrt{4\pi}(u_i-u_{i+1})^{3/2}}e^{-\frac{(h_0(u_i)-h_0(u_{i+1})+\lambda_i + \lambda_{i+1})^2}{4(u_i-u_{i+1})}}.
\end{align*}
\end{corollary}

\subsection{Identification with the Brownian scattering operator}
%For one-sided differentiable initial data, we identify the ordered
%series directly with the Brownian scattering formula of \cite{MQR}.
%This relates the two descriptions of the initial data: a Brownian
%hitting functional and an explicit series involving the profile and
%its derivative.

Let $h_0=-\infty$ on $(-\infty,0)$ and let $h_0$ be differentiable
with a bounded derivative on $[0,\infty)$. Let $B$ be Brownian motion
with generator $\partial^2$, started at $B(0)=v$, and put
\[
\tau=\inf\{t\geq0:B(t)\leq h_0(t)\},\qquad
S^{\mathrm{hypo}(h_0)}_\eta(v,\xi)
=\mathbb E_{B(0)=v}\big[\mathcal S_{\eta-\tau}(B(\tau),\xi);
\,\tau<\infty\big].
\]
In particular, $\tau=0$ if $v\leq h_0(0)$.

\begin{theorem}[Identification with Brownian scattering]
\label{thm:MQRbridge}
For $h_0$ as above and $\xi_1,\xi_2,\eta_1,\eta_2\in\R$,
\begin{equation}\label{eqn:MQRbridge}
\mathcal J^{h_0}(\xi_1,\eta_1;\xi_2,\eta_2)
=\int_\R S^{\mathrm{hypo}(h_0)}_{\eta_1}(v,\xi_1)
             \mathcal S_{-\eta_2}(v,\xi_2)\,dv.
\end{equation}
The expectation defining $S^{\mathrm{hypo}(h_0)}$ and the integral
in \eqref{eqn:MQRbridge} are absolutely convergent. Consequently,
the kernel of Theorem \ref{thm:KPZfpformula} is
\[
\Lambda^{KPZ}(\xi_1,i;\xi_2,j)
=-e^{(\eta_i-\eta_j)\partial^2}(\xi_1,\xi_2)
       \ind{\eta_i>\eta_j}
+\big((S^{\mathrm{hypo}(h_0)}_{\eta_i})^*
                 \mathcal S_{-\eta_j}\big)(\xi_1,\xi_2).
\]
\end{theorem}

\subsection{Parabolic profiles}
As an application beyond the bounded-derivative setting, we obtain an explicit Fredholm kernel for the half-parabolic initial profile $h_0(u)=\kappa u^2$ for $u\geq0$, $h_0(u)=-\infty$ for $u<0$, and $0<\kappa<3/4$. The determinant of this kernel describes the distribution of
\[
\sup_{u\geq0}\,  \mathcal{A}_2(u)-(1-\kappa)u^2.
\]
The kernel is expressed through Airy functions by relating our series expansion to Brownian motion killed at a parabolic boundary.
Section \ref{sec:parabolaexample} contains the formula.

\subsection{Overview of the paper}
Section \ref{sec:bernoulli} introduces Bernoulli last-passage percolation -- the discrete model we study. Sections \ref{sec:GT}--\ref{sec:BLPP} develop its RSK, intertwining and determinantal representations. Sections \ref{sec:Minverse}--\ref{sec:BLPPcontourintegral} solve the biorthogonalisation problem and derive the discrete contour-series formula. Section \ref{sec:mainthmproof} proves the scaling limit and convergence estimates for Theorem \ref{thm:KPZfpformula}. Section \ref{sec:operatorformalism} develops the operator interpretation and further examples. Finally, Section \ref{sec:MQRbridge} proves Theorem \ref{thm:MQRbridge}, explains the series through successive corrections to the method of images, and applies these results to half-parabolic data with $0<\kappa<3/4$. The appendix contains tools from the literature used in the paper.

\section{Bernoulli last passage percolation} \label{sec:bernoulli}
The Bernoulli last passage percolation model (BLP), studied in \cite{Sep,Joplanc} and often called the Sepp\"al\"ainen-Johansson model, goes as follows.
Consider the square grid on the set $$\{0,1,2, \ldots\}\times \{1,\ldots ,n\}$$
with each edge directed in the non-decreasing direction (vertical edges upwards and horizontal edges rightwards).
Assign independent Bernoulli($p$) weights to the horizontal edges, that is, weights $\omega_{t,m}$ to edges of the form $(t-1,m)\to(t,m)$
where the $\omega_{t,m}$s are independent, Bernoulli($p$) random variables.
To all vertical edges of the form $(t,m)\to (t,m+1)$ for $t\geq 1$, assign weight 0. 

To set up the initial condition, let $x \in \mathbb Z^n$ have non-decreasing coordinates $x_1 \leq x_2 \leq \cdots \leq x_n$.
For each vertical edge $(0,m)\to (0,m+1)$, we assign to it weight $x_{m+1}-x_m$.

Given a directed path $\pi$ from $(t_1,m_1)$ to $(t_2,m_2)$, its weight $\omega(\pi)$ is the sum of the weights along its edges.
The last passage value $L(t,m \mid x)$ with initial condition $x$, for $t \geq 0$ and $1 \leq m \leq n$, is defined as 
\begin{equation} \label{eqn:BLPPdef}
L(t,m \mid x)=x_1+\max_\pi \omega(\pi)
\end{equation}
where the maximum is over all directed paths from $(0,1)$ to $(t,m)$.
As $x_1$ contributes to every last passage value, it is no loss of generality to assume, which we will, that
$$ x_1 = 0.$$

The process $L$ satisfies the recursion
\begin{equation} \label{eqn:BLPPrecursion} L(t,m \mid x) = \max \{ L(t-1,m \mid x) + \omega_{t,m}, L(t,m-1 \mid x)\}\end{equation}
with boundary conditions given by $x$ at $t=0$ and $0$ at $m=0$. The weights $\omega_{t,m} \sim \mathrm{Bernoulli}(p)$ are independent.
Denote by $L(t \mid x)$ the vector
\begin{equation} \label{eqn:BLP} L(t \mid x)_m = L(t,m \mid x), \quad 1 \leq m \leq n,\end{equation}
which takes values in the set
$$ \Z^n_{\leq} = \{z \in \Z^n: z_1 \leq z_2 \leq \cdots \leq z_n\}.$$
The recursion \eqref{eqn:BLPPrecursion} shows that $L(t \mid x)$ is a discrete-time, homogeneous Markov chain on the state space $\mathbb Z^n_{\leq}$.
Denote its transition probability by
\begin{equation} \label{eqn:Qt}
Q_t(x,y)=\mathbb{P}(L(t,m \mid x)=y_m;\, 1 \leq m \leq n), \quad x,y \in \Z^n_{\leq}.
\end{equation}
%We shall derive the following formula for $Q_t$:
%\begin{equation} \label{eqn:Qttransitionformula}
%    Q_t(x,y) = \det\left((\nabla^*)^{j-i}\cdot p_t(y_j-x_i)\right)_{1\leq i,j\leq n}
%\end{equation}
%where the operator $\nabla^*$ acts on functions according to $\nabla^{*}f(x) = f(x+1)-f(x)$, and the function $p_t(x) = \Pr(\mathrm{Bin}(t,p)=x) = \binom{t}{x}p^x(1-p)^{t-x}$.

\subsection{Limit shape and fluctuations} \label{sec:BLPlimit}
For the BLP model with $p = \frac{1}{2}$, define the function
$$ \ell(\rho) = \begin{cases} \rho - \frac{(\sqrt{\rho}-1)^2}{2} & \rho > 1 \\ \rho & 0 < \rho \leq 1\end{cases}.$$
For the zero initial condition $x \equiv 0$, there is an almost sure limit \cite{Sep}
\begin{equation} \label{eqn:limitshape} \frac{L(\lfloor \rho n \rfloor,n \mid 0)}{n} \to \ell(\rho)\end{equation}
as $n$ tends to infinity. For instance, when $\rho = 9$, $\ell(9) = 7$.

The fluctuations around the limit shape $\ell(\rho)$ are governed by the directed landscape under the KPZ scaling \cite{DV}.
For $0 \leq s \leq t$ and $1 \leq m \leq n$, define the four parameter function
$$L(s,m;t,n) = \max_{\pi} w(\pi)$$
where the maximum is over all directed paths from $(s,m)$ to $(t,n)$. Here all vertical edges have weight 0 (there is no initial condition) and, by convention, $L(s,m;s,m) = 0$.
Given $\rho > 1$, there are positive constants $c_1, c_2, c_3, c_4$ and $c_5$, depending on $\rho$, such that
\begin{equation} \label{eqn:dllimit}
\frac{L(0, \lfloor c_2n^{2/3}s \rfloor ; \lfloor \rho n -c_3 n^{2/3}t \rfloor ,n)-\ell(\rho)n + c_4n^{2/3}t + c_5 n^{2/3}s}{c_1 n^{1/3}} \to \mathcal{L}(s,0;t,1)
\end{equation}
as $n$ tends to infinity. The convergence here is in law in the uniform on compacts topology for $(s,t) \in [0,\infty) \times \R$.

For an arbitrary initial condition $x$, definition \eqref{eqn:BLPPdef} implies
\begin{equation} \label{eqn:BLPvariational}
L(t,n \mid x) = \max_{1 \leq m \leq n} \, x_m + L(0,m;t,n).
\end{equation}
Suppose $x^1, x^2, \ldots$ are a sequence of initial conditions such that
$$ \frac{x^n_{\lfloor c_2n^{2/3}s \rfloor} - c_5n^{2/3}s}{c_1 n^{1/3}} \to Y(s)$$
uniformly on compact subsets of $s \in [0,\infty)$. Suppose further that there is a constant $C < \infty$ such that for every $n$,
$$ \frac{x^n_{\lfloor c_2n^{2/3}s \rfloor} - c_5n^{2/3}s}{c_1 n^{1/3}} \leq C(1+s),\quad s \geq 0.$$
Then the limit \eqref{eqn:dllimit} and formula \eqref{eqn:BLPvariational} imply that
\begin{equation} \label{eqn:KPZfplimit}
\frac{L(\lfloor \rho n-c_3tn^{2/3} \rfloor,n \mid x) - \ell(\rho)n + c_4t n^{2/3}}{c_1 n^{1/3}} \to \sup_{s \geq 0}\, Y(s) + \mathcal{L}(s,0;t,1)
\end{equation}
as a process in $t \in \R$. (See \cite[Theorem 6.5]{RV} for a very similar proof in the case of exponential last passage percolation.) This is simply the KPZ fixed point with initial condition
$$ h_0(s) = \begin{cases} Y(s) & s \geq 0 \\ -\infty & s < 0 \end{cases}.$$

The BLP model with $p=1/2$ will be the discrete model that we analyse in order to derive formulas for the law of the KPZ fixed point.

%\subsection{What comes next}
%We want to access the distribution of passage times in BLP via a determinantal formula whose correlation kernel depends on the initial condition $x$ rather explicitly.
%The RSK correspondence, intertwining relations and the Eynard-Mehta theorem (Sections \ref{sec:GT} and \ref{sec:BLPP}) first give a determinantal representation. The resulting kernel still contains an inverse Gram matrix. We then solve this inversion problem and develop the resulting expression into a series indexed by ordered locations along the initial configuration (Section \ref{sec:Minverse}).
%This is the form that survives the KPZ scaling limit. The scaling limit is taken in Section \ref{sec:mainthmproof}.

To close this section, we remark that BLP is related to the discrete-time totally asymmetric simple exclusion process
with sequential updates and Bernoulli jumps. The model and its variants have been well studied in the literature through formulas.
See, for example, \cite{Aria, BF, DW, MR} and references therein.
We develop our method for BLP, which corresponds to Case D of Dieker and Warren \cite{DW}.
The other three cases share closely related RSK and determinantal structures, suggesting that our combinatorial
approach to biorthogonalisation may extend to these systems.

\section{Gelfand-Tsetlin patterns and the RSK correspondence} \label{sec:GT}
A Gelfand-Tsetlin pattern $\Gamma$ of order $n \geq 1$ is an array of $\binom{n+1}{2}$ integers arranged like so ($n=3$):
$$
\begin{array}{ccc}
     && x_{31} \\
     &x_{21}& \\
    x_{11} && x_{32}\\
     &x_{22}& \\
     && x_{33}
\end{array}
$$
The integers are non-decreasing in the up-right $\nearrow$ direction and increasing in the up-left $\nwarrow$ direction.
We denote by $$\mathrm{tedge}(\Gamma) = (x_{1,1}, x_{2,1}, \ldots, x_{n,1})$$ the top diagonal edge of the pattern.
We denote by $$\mathrm{rcol}(\Gamma) = (x_{n,n}, x_{n,n-1}, \ldots,x_{n,1})$$ the right column of the pattern.
Note that $\mathrm{tedge}(\Gamma) \in \Z^n_{\leq}$ and $\mathrm{rcol}(\Gamma) \in \Z^n_<$.

We can encode the pattern (bijectively) as a collection of $n$ non-intersecting paths in a directed graph. Consider the set
$$ [n] \times \Z$$
turned into a directed graph with vertical and diagonal edges as follows.
Each pair of the form $((i,z) ; (i,z+1))$ is directed upward as a vertical edge $(i,z) \uparrow  (i,z+1)$.
Each pair of the form $((i,z); (i-1,z+1))$ is directed up-left as a diagonal edge $(i,z) \nwarrow (i-1,z+1)$.

To each integer $x_{i,j}$ in the Gelfand-Tsetlin pattern, we associate the point $(i,x_{i,j})\in [n] \times \mathbb Z$.
We connect this set with diagonal and vertical edges of the graph above as follows.
For $i,j\ge 2$, connect the point $(i,x_{i,j})$ to $(i-1,x_{i-1,j-1})$ with a directed path that goes up until $(i,x_{i-1,j-1}-1)$ and then up-left to $(i-1,x_{i-1,j-1})$.
This gives a collection of $n$ non-intersecting paths in the directed graph above.
The paths begin at the vertices $(n,x_{n,1}), (n,x_{n,2}), \ldots, (n,x_{n,n})$ and end at the corresponding vertices $(n,x_{n,1}), (n-1, x_{n-1,1}), \ldots, (1, x_{1,1})$.
The existence of such paths is equivalent to the up-left increasing condition. 
Non-intersection of such paths is equivalent to the up-right non-decreasing condition.
Fixing the starting and ending points of such paths amounts to fixing the right column and the top edge, respectively.

\subsection{The number of Gelfand-Tsetlin patterns with prescribed edges}
For $z \in \Z^n_<$, the number of Gelfand-Tsetlin patterns with right column $z$ equals
$$ \frac{\Delta(z)}{\mathfrak{f}} = \frac{\prod_{1 \leq i < j \leq n} (z_j-z_i)}{\mathfrak{f}}, \quad \mathfrak{f} = 1!2! \cdots (n-1)! = \Delta(1,2,\ldots,n).$$
This is a classical fact; see \cite{Weyl}.

We are going to count the number of Gelfand-Tsetlin patterns with prescribed right column and top edge.

A path in the directed graph $[n] \times \Z$ from $(j,x)$ to $(i,y)$ is an increasing sequence of integers $x = x_j < x_{j-1} < \cdots < x_i =y$.
The first step of the path corresponds to going from $(j,x)$ to $(j, x_{j-1}-1)$ along vertical edges and then from $(j,x_{j-1}-1)$ to $(j-1,x_{j-1})$
along the up-left diagonal edge. The next step goes from $(j-1,x_{j-1})$ to $(j-2, x_{j-2})$ in the same manner and so on.

Let $$\kappa(j,x,i,y)$$ denote the number of paths starting at $(j,x)$ and ending at $(i,y)$. 
Introduce the kernel $$S : \Z \times \Z \to \R$$ defined by
\begin{equation} \label{eqn:S} S(x,y) = \mathbf{1}_{y > x}.\end{equation}
The kernel acts of functions $f : \Z \to \R$ with sufficient decay according to
$$ Sf (x) = \sum_{y > x} f(y).$$
Observe that $\kappa(j,x;j-1,y) = S(x,y)$. By induction, compositions of $S$ count paths in $[n] \times \Z$:
\begin{equation} \label{eqn:kappaS} \kappa(j,x;i,y) = S^{j-i}(x,y) \quad i \leq j, x,y\in \Z.\end{equation}
These paths can be counted using Binomial coefficients. Recall
$$ \binom{n}{k} = \frac{n!}{k!(n-k)!} \mathbf{1}_{0 \leq k \leq n}.$$
An elementary counting argument shows that for $i < j$,
\begin{equation} \label{eqn:kappabinom} \kappa(j,x;i,y) = \binom{y-x-1}{j-i-1}.\end{equation}
Let's adopt the convention that there is exactly one path from $(i,x)$ to itself and that $\binom{n}{-1} = \mathbf{1}_{n=-1}$.
Then,
$$ \kappa(i,x,i,y) = \mathbf{1}_{x=y} = S^0(x,y) = \binom{y-x-1}{-1}.$$

The kernel $S$ has an inverse $\nabla$ given by
$$ S^{-1}(x,y) = \nabla(x,y) = \mathbf{1}_{y=x-1} - \mathbf{1}_{x=y}, \quad \nabla f(x) = f(x-1) - f(x).$$

For $z \in \Z^n_<$  and $x \in \Z^n_\leq$, define
\begin{equation} \label{eqn:K} K(z,x) = \# \{\text{Gelfand-Tsetlin patterns of order n with right column}\; z\; \text{and top edge}\; x\}.\end{equation}
As stated in Section \ref{sec:GT}, these patterns are in one-to-one correspondence with collections of $n$
non-intersecting paths in the directed graph $[n] \times \Z$ that begin at $(n,z_1), (n,z_2), \ldots, (n,z_n)$ and end at $(1,x_1), (2,x_{2}), \ldots, (n,x_n)$, respectively.
By the Lindstr\"om-Gessel-Viennot lemma (see \ref{sec:ANIW}), the number of such paths is
\begin{equation} \label{eqn:Kdet}
K(z,x)=\det\big(\kappa(n,z_i;j,x_j)\big)_{1\leq i,j\leq n}.
\end{equation}
We can interpret $K$ as a $\Z^n_< \times \Z^n_\leq$ matrix (or integral kernel).
Since $\kappa(n,z;j,x) = S^{n-j}(z,x)$, we find that
$$ K(z,x) = \det(S^{n-j}(z_i,x_j))_{1\leq i,j\leq n}.$$

Now, fix $z \in \Z^n_<$ and denote by
\begin{equation} \label{eqn:Gammaz}\Gamma_z\end{equation}
a uniformly random Gelfand-Tsetlin pattern of order $n$ with right column $z$.
We shall abuse notation and denote $\Gamma_z$ as both a random variable and the law of the random variable.
Look at the law of its top edge: $\mathrm{tedge}(\Gamma_z)$. It is given by
\begin{equation} \label{eqn:tedgelaw} \mathbb{P}(\mathrm{tedge}(\Gamma_z)=x) = \frac{\mathfrak{f}}{\Delta(z)} K(z,x) =: \hat K(z,x).\end{equation}
Thus, $\hat K(z,\cdot)$ is the probability density of the top edge of a random Gelfand-Tsetlin pattern with right column $z$.
We express $\hat K$ in matrix notation as follows. Let
$$ D = D(z,z) = \frac{\Delta(z)}{\mathfrak{f}}$$
denote the $\Z^n_< \times \Z^n_<$ diagonal matrix with diagonal entries $\Delta(z)/\mathfrak{f}$. Then
\begin{equation} \label{eqn:hatK} \hat K = D^{-1} K.\end{equation}

\subsection{A matrix inversion}
We will need to invert the matrix $K$. A formula for the inverse of $K$ is given in \cite{DW}.
Here we will present a new combinatorial argument that leads to a formula for $K^{-1}$, and which illuminates
the nature of the inverse entries. This would be particularly useful for generalisations.

Given a collection of such non-intersecting paths in $[n] \times \Z$ that begin at the points $(n,z_1), \ldots, (n,z_n)$ and end at $(1,x_1), \ldots, (n,x_n)$, let us extend them, while keeping them non-intersecting, until they hit the first coordinate $1$.
The extended paths end at the points $(1,z_1'), \ldots, (1,z_n')$ for some $z' = (z'_1, \ldots, z'_n) \in \Z^n_<$.

Denote by $\tilde K(x,z')$ the number of $n$-collections of non-intersecting paths
that start at the points $(1,x_1), \ldots, (n,x_n)$ and end at $(1,z'_1), \ldots, (1,z'_n)$.
By the Lindstr\"om-Gessel-Viennot lemma,
\begin{equation} \label{eqn:tildeK}
    \tilde K(x,z')=\det\big(\kappa(i,x_i;1,z_j)\big)_{1\leq i,j\leq n} = \det(S^{i-1}(x_i,z_j))_{1\le i,j \le n}.
\end{equation}
Now summing over all possible intermediate points $x \in \Z^n_\leq$, we get that the number of $n$-collections of nonintersecting paths in $[n] \times \Z$
that start from $z \in \Z^n_<$ (with first coordinate $n$) and end at $z' \in \Z^n_<$ (with first coordinate $1$) is 
$$
L(z,z'):= K\tilde K(z,z').
$$
On the other hand, once again by the Lindstr\"om-Gessel-Viennot lemma,
$$ L(z,z') =\det(\kappa(n,z_i,1,z'_j)_{1 \leq i,j\leq n}.$$

Define the kernel
\begin{equation}
    \mu(x,y) = \kappa(n,x;1,y) = S^{n-1}(x,y).
\end{equation}
The kernel $\mu$ is invertible with inverse $$\mu^{-1} = S^{-(n-1)} = \nabla^{n-1}.$$
Therefore, by \eqref{eqn:M}, $L$ is invertible with inverse
$$ L^{-1}(z',z) = \det(\mu^{-1}(z'_i,z_j))_{1 \leq i,j \leq n}.$$
As $K \tilde K = L$, this gives a formula for the right inverse of $K$:
$$
K^{-1}=\tilde K (K\tilde K)^{-1}=\tilde K L^{-1}.
$$
As $\tilde K$ and $L$ have determinants as entries, by the Cauchy-Binet identity \eqref{eqn:CBsym},
\begin{equation} \label{eqn:Kinverse}
    K^{-1}(x,z) = \det(S^{i-1}\cdot\mu^{-1}(x_i,z_j))_{i,j} = \det(S^{i-n}(x_i,z_j)).
\end{equation} 

It remains to check that the formula in \eqref{eqn:Kinverse} is also a left inverse of $K$. By the Cauchy-Binet identity \eqref{eqn:CBsym},
$$ K^{-1} K(x,y) = \det(S^{i-n} \cdot S^{n-j}(x_i,y_j))_{i,j} = \det(S^{i-j}(x_i,y_j))_{i,j}.$$
Here $x,y\in\Z^n_\leq$. The identity permutation contributes
$\prod_i S^0(x_i,y_i)=\mathbf{1}_{x=y}$ to the determinant. Every other permutation
$\sigma$ gives zero. Indeed, let $i$ be its smallest moved index and
put $j=\sigma^{-1}(i)$. Then $\sigma(i)>i$ and $j>i$. If both
$S^{i-\sigma(i)}(x_i,y_{\sigma(i)})$ and $S^{j-i}(x_j,y_i)$ were
nonzero, it would imply
\[
y_{\sigma(i)}\leq x_i\leq x_j<y_i\leq y_{\sigma(i)},
\]
a contradiction. Thus $K^{-1}K=I$, completing the proof of
\eqref{eqn:Kinverse}.

\subsection{The RSK correspondence} \label{sec:RSK}
We shall discuss the RSK correspondence in the context of the Bernoulli last passage percolation model.
This version of RSK is often called the dual Burge correspondence \cite{Gan}.

Let $$A = [a_{i,j}]_{1\leq i \leq t, 1 \leq j \leq n}$$
be a $t \times n$ array of zeroes and ones. The RSK correspondence is a bijection
$$ A \longleftrightarrow (P, Q)$$
between such arrays and certain pairs of Young tableaux of a common shape.
The tableaux are constructed inductively, starting from the empty tableau $P_0 = Q_0 = \emptyset$.
Given $P_{s-1}$, $P_s$ is made by considering only the entries $a_{s,j}$. Insert the numbers $j=n, n-1, \ldots, 1$ into $P_{s-1}$
in that order for only those $j$ for which $a_{s,j}=1$. The rule, usually called the bumping procedure, to insert the number $j$ into $P_{s-1}$ is as follows:
\begin{itemize}
    \item If every entry in the first row of $P_{s-1}$ is less than or equal to $j$, then $j$ is appended to the end of the first row.
    \item Otherwise, consider the first (leftmost) entry $j'$ in the first row of $P_{s-1}$ which is (strictly) larger than $j$.
    Insert $j$ into the place of $j'$. Bump $j'$ into the second row of $P_{s-1}$ using the same rule as for inserting $j$, and continue
    bumping until a number is inserted to the end of a row or a new row in $P_{s-1}$ with a single entry is created.
 \end{itemize}
The tableau $P = P_t$. Now $P_t$ is a semi-standard Young tableau (with increasing columns and non-decreasing rows) whose content is from $\{1, 2,\ldots, n\}$ and has at most $n$ rows.
We denote by $sh(P)$ the shape of $P$: $sh(P) = (\lambda_1 \geq \lambda_2 \geq \cdots \geq \lambda_n)$ is a partition such that $\lambda_i$ is the number of entries on row $i$ of $P$ (padded with zeroes if needed).

The tableau $Q$ is the unique tableau with the property that its entries restricted to $1, 2,\ldots, s$, for every $s \leq t$, have the same shape as $P_s$.
$Q$ is a tableau with increasing rows and non-decreasing columns with content from $\{1,2,\ldots, t\}$ and at most $n$ rows.

The tableau $P$ can be encoded as a Gelfand-Tsetlin pattern $\Gamma$ of order $n$ by a standard bijection.
Let $x^{i}_j$ be the number of entries in row $j$ of $P$ with values $\leq i$. Set $x_{i,j} = x^i_j -j+1$,
and let $\Gamma$ be the Gelfand-Tsetlin pattern with entries $x_{i,j}$ for $1 \leq i,j \leq n$.

Recall the Bernoulli last passage percolation model from Section \ref{sec:bernoulli} with the random weights $\omega_{t,m}$.
Consider the $t \times n$ array of integers
$$ A_{t,n} = [\omega_{i,j}] \quad 1 \leq i \leq t, 1 \leq j \leq n.$$
Upon applying the above RSK correspondence to this $0/1$ array, one finds
$$ \mathrm{RSK} : A_{t,n} \mapsto (P(t), Q(t))$$
where $P(t)$ and $Q(t)$ are a pair of tableaux of the aforementioned types evolving with $t$.
Thus, the RSK correspondence applied to the random environment of Bernoulli last passage percolation produces a stochastic process
on pairs of Young tableaux.

We record the properties of the resulting stochastic process, which is all that is required for computation.
\begin{enumerate}
    \item The joint law of $P(t)$ and $Q(t)$ at time $t$ is given by
    $$ \mathbb{P}(P(t) = S, Q(t) = T) =
    (1-p)^{nt} \Big (\frac{p}{1-p} \Big )^{\#(S)} \, \mathbf{1}_{sh(S) = sh(T)},$$
    where $\#(S)$ is the number of entries in the tableau $S$.
    \item The processes $t \mapsto P(t)$ and $t \mapsto Q(t)$ are both Markov.
    Furthermore, for every $1 \leq m \leq n$, the joint evolution of the first $m$ rows of $P(t)$ is Markov.
    \item Let $\Gamma(t)$ be the Gelfand-Tsetlin pattern associated to $P(t)$.
    Conditional on $\mathrm{rcol}(\Gamma(t)) = z$, $\Gamma(t) \sim \Gamma_z$ is uniformly distributed among all
    Gelfand-Tsetlin patterns with right column $z$.
    \item The top edge of $\Gamma(t)$ equals the process $L(t \mid x \equiv 0)$ from \eqref{eqn:BLP}: $x_{m,1}(t) = L(t,m \mid 0)$.
    \item The right column of $\Gamma(t)$ evolves according to the Bernoulli non-intersecting walk process $X^{NIW}(t)$ started from $(-n+1,-n+2,\ldots,0)$.
\end{enumerate}

We observe the basic but important fact that
\begin{equation} \label{eqn:RSKoverlap}
    \mathrm{tedge}(\Gamma(t))_n = \mathrm{rcol}(\Gamma(t))_n
\end{equation}
as the top edge and right column of a Gelfand-Tsetlin pattern overlap at the top corner (the entry $x_{n,1})$.
This fact, together with properties (4) and (5) above, implies that as processes in $t$,
\begin{equation} \label{eqn:RSKequalitylaw}
    L(t,n \mid 0) \stackrel{d}{=} X^{NIW}_n(t).
\end{equation}

\subsection{Intertwining}
Bernoulli last passage percolation has been studied by Dieker and Warren \cite{DW} (Case D: Bernoulli jumps with pushing).
According to their notation, $L(t,m) = Y_m(t)$, where $Y$ is the particle system there.

There is a relationship between the transition matrix $Q$ of Bernoulli last passage percolation (see \eqref{eqn:Qt})
and the transition matrix $P_{NIW}$ of the non-intersection random walk process (see Section \ref{sec:NIW}).
This relation is proved by Dieker and Warren and called "intertwining"; see also \cite{OC1, War}.
Recall the matrices $K$ from \eqref{eqn:K} and $\hat K$ from \eqref{eqn:hatK}. Dieker and Warren prove that
\begin{equation} \label{eqn:intertwin}
    P_{NIW} \hat{K} = \hat{K} Q.
\end{equation}
Since $P_{NIW}$ and $Q$ are one-step transition matrices, it follows from the above and the semigroup property that
\begin{equation} \label{eqn:intertwin2} P_{NIW}^t \hat{K} = \hat{K} Q^t.\end{equation}

Let us compare our notation with Dieker-Warren.
For Gelfand-Tsetlin patterns, we have $x_{i,j}=x^i_j-j+1$, where $x^i_j$ is the notation used by Dieker-Warren.
Moreover, our patterns are rotated 90 degrees counter-clockwise from theirs (up to the shift by $1-j$).
In particular, their shape, ledge, and redge correspond to our right column, bottom edge, and top edge, respectively.
For the matrix $K$, we have
$$K^{ours}((x_1, \ldots, x_n),(y_1, \ldots, y_n)) = K^{DW}((x_n+n-1, \ldots, x_2+1, x_1), (y_1, \ldots, y_n)).$$
For the matrix $P_{NIW}$, we have
$$ P_{NIW}^{ours}((x_1, \ldots, x_n),(y_1, \ldots, y_n)) = P_{NIW}^{DW}((x_n+n-1, \ldots, x_2+1, x_1), (y_n+n-1, \ldots, y_2+1, y_1)).$$
The matrix $Q$ is the same in both.
Also, we have set their parameters $ p_k$ to be equal to $p$ for every $k$.
Intertwining leads to a formula for $Q^t$ as proved in \cite{DW}.

\section{Eynard-Mehta representation for Bernoulli last passage percolation} \label{sec:BLPP}
See Sections \ref{sec:Adet} and \ref{sec:AEM} for background on (signed) determinantal processes and the Eynard-Mehta method.

We are interested in using the identity \eqref{eqn:RSKequalitylaw} to find the law of the process $t \mapsto L(t,n \mid x)$ from \eqref{eqn:BLPPdef}.

Fix some times $0 < t_1 < t_2 < \cdots < t_m$ and consider the joint law of $L(t_1,n \mid x), \ldots, L(t_m,n \mid x)$.
By \eqref{eqn:RSKequalitylaw} and \eqref{eqn:intertwin2}, this is obtained by
\begin{enumerate}
    \item Starting the BLP process from the initial condition $x \in \Z^n_\leq$.
    \item Switching immediately from BLP to NIW by sampling a ``random" $z' \in \Z^n_<$ according to the signed measure $z \mapsto \hat K^{-1}(x,z)$.
    \item Evolving the NIW process started from $z'$ until time $t_1$ to get a random $z^1 \in \Z^n_<$, then until time $t_2$ to get a random $z^2$ and so on until time $t_m$.
    \item Projecting to the top particles/coordinates $z^1_n, \ldots, z^m_n$.
\end{enumerate}
In the 4th step, the event that every $z^k_n \leq a_k$ corresponds to a gap event for the process $(z^1, \ldots, z^m)$.

Let
$$ \nu_{t_1,\ldots, t_m}(y^1, \ldots, y^m)$$
denote the density of the signed measure on $(\Z^n_<)^m$ obtained after the first 3 steps. Then,
\begin{equation} \label{eqn:multitimes}
    \nu_{t_1, \ldots, t_m}(y^1, \ldots, y^m) = (\hat K^{-1} P_{NIW}^{t_1})(x,y^1) P_{NIW}^{t_2-t_1}(y^1,y^2) \cdots P_{NIW}^{t_m-t_{m-1}}(y^{m-1},y^m).
\end{equation}
For $x,y\in\Z^n_<$ write
\[
\tilde P_t(x,y)=\det[P^t(x_i,y_j)]_{i,j=1}^n.
\]
Since $\hat K^{-1} = K^{-1} D$ and $P_{NIW}^{t_k-t_{k-1}} = D^{-1} \tilde P_{t_k-t_{k-1}} D$ (see \eqref{eqn:NIW}), we find that
\begin{align*}
    \nu_{t_1, \ldots, t_m}(y^1, \ldots, y^m) & = (K^{-1} \tilde{P}_{t_1})(x,y^1) \tilde{P}_{t_2-t_1}(y^1,y^2) \cdots \tilde{P}_{t_m-t_{m-1}}(y^{m-1},y^m) D(y^m,y^m) \\
    &= \det(\nabla^{n-i} P^{t_1}(x_i,y^1_j)) \det(P^{t_2-t_1}(y^1_i,y^2_j)) \cdots \det(P^{t_m-t_{m-1}}(y^{m-1}_i,y^m_j)) \frac{\Delta(y^m)}{\mathfrak{f}}.
\end{align*}
The second equality follows from \eqref{eqn:Kinverse}, \eqref{eqn:M} and $S^{i-n}=\nabla^{n-i}$.
This measure is of Eynard-Mehta form (see Section \ref{sec:AEM}) with
\begin{align*}
    \Phi_1(i,y) &= \nabla^{n-i} P^{t_1}(x_i,y); \\
    \Phi_{k,k+1}(y,y') &= P^{t_{k+1}-t_k}(y,y'), \quad 1 \leq k < m;\\
    \Phi_m(y,j) &= \text{any polynomial of degree}\; n-j\; \text{in}\; y.
\end{align*}
Since $P^t$ forms a semigroup, the Gram matrix equals
\begin{equation} \label{eqn:grammulti} 
M_{i,j} = \nabla^{n-i} P^{t_1} P^{t_2-t_1} \cdots P^{t_m-t_{m-1}} \cdot \Phi_m(x_i,j) = (\nabla^{n-i} P^{t_m}) \cdot \Phi_m(x_i,j).
\end{equation}

\subsection{The matrix M}
Write $t=t_m$, $\Phi_i(y)=\nabla^{n-i}P^{t}(x_i,y)$ and $\Psi_j=\Phi_m(\cdot,j)$. By \eqref{eqn:grammulti}, $M=\Phi\Psi$, which is also the Gram matrix for the single time $t$ (the case $m=1$). Thus
\begin{equation} \label{eqn:Mij}
M_{i,j} = (\nabla^{n-i} P^t) \cdot \Psi_j(x_i),
\end{equation}
where $\Psi_j$ is a polynomial of degree $n-j$. Since $\nabla$ and $P^t$ are convolution operators, they commute.
Therefore,
$$M_{i,j} = (P^t \nabla^{n-i})\cdot \Psi_j(x_i)$$
$\nabla^{n-i} \Psi_j$ is a polynomial of degree $(n-j) - (n-i) = i-j$,
which vanishes if $i < j$. So $M$ is lower triangular. Since $\nabla^k [x^k] = (-1)^k k!$ and $P^t 1 = 1$, we have
$$ M_{j,j} = (-1)^{n-j} (n-j)! \times (\text{top coefficient of} \; \Psi_j).$$

For a polynomial $f$,
$P^tf(x)=\mathbb E[f(x+X_t)]$, where $X_t$ is a Bernoulli walk
started at zero. This preserves degree and leading coefficient, so
$P^t$ is a linear bijection on the space of polynomials of
degree at most $n-1$. Write $\Psi_j=P^{-t}\hat\Psi_j$. Then
\[
M_{i,j}=\nabla^{n-i}\hat\Psi_j(x_i).
\]
To obtain $M=I$, so that $M^{-1}$ drops out of the Eynard--Mehta kernel, we require
\[
\nabla^{n-j}\hat\Psi_j=1,\qquad
\nabla^{n-j-k}\hat\Psi_j(x_{j+k})=0\quad(1\leq k\leq n-j).
\]
These are the defining conditions of difference Gon\v{c}arov polynomials, up to normalisation. Write $\Delta f(x)=f(x)-f(x-1)=-\nabla f(x)$. The polynomial $\widetilde g_N(x;a_0,\ldots,a_{N-1})$ has degree $N$ and satisfies
\[
 (\Delta^s\widetilde g_N)(a_s)=N!\,\mathbf 1_{s=N},\qquad 0\leq s\leq N,
\]
where $a_N$ is arbitrary since $\Delta^N\widetilde g_N$ is constant; see \cite[Section 2]{ASY}. Thus
\[
 \hat\Psi_j(x)=\frac{(-1)^{n-j}}{(n-j)!}
 \widetilde g_{n-j}(x;x_n,x_{n-1},\ldots,x_{j+1}).
\]
The signs cancel when $s=n-j$, giving $M=I$. Equivalently, these polynomials can be constructed by successive discrete antiderivatives with the stated zero values. The next section gives a different representation, obtained by counting paths, which leads to the contour expansion used in the scaling limit.

The same difference Gon\v{c}arov polynomials underlie the biorthogonalisation scheme in \cite{MQR}.
After removing the exponential factor, their boundary-value problem in Theorem 2.2 gives precisely these interpolation conditions and leads to (in their notation):
$$h^n_k(0,z) = \frac{(-1)^k}{k!} 2^{z-X_0(n-k)}\tilde{g}_k(z; X_0(n), X_0(n-1),\ldots, X_0(n-k+1)).$$

\section{Inverting M: a new way to solve the biorthogonalisation problem} \label{sec:Minverse}

Denote by $$V_{n-1}$$ the $n$-dimensional vector space of polynomials having degree at most $n-1$.
As noted in Section \ref{sec:BLPP}, the matrix $M$ is
$$ M = \Phi \Psi,$$
where $\Psi$ is the $\Z \times n$-matrix whose column $j$ is a polynomial of degree $n-j$.
In fact, we can permute the columns to pick up a sign that can be absorbed into the normalising factor of the Eynard-Mehta setup.
So we simply want the columns of $\Psi$ to form a basis of the vector space $V_{n-1}$.
We want to choose $\Psi$ such that $M = I$, which is to say
$$ \sum_{y \in \Z} \Phi_i(y) \Psi_j(y) = \mathbf{1}_{i=j}.$$

We would like to invert $\Phi$ to get $\Psi$, but the former is an $n \times \Z$ matrix.
If we restrict its action to $V_{n-1}$, however, we hope to find that $\Phi$ is invertible. To this end, consider the dual viewpoint.
Test the equation $M = \Phi \Psi$ by multiplying it with a $\Z \times [n]$ matrix $T$:
$$ TM = (T \Phi) \Psi.$$
We would like $T$ to have two properties. Firstly, the columns of $T$ should be polynomials. Secondly, $T \Phi$ should act as the identity on $V_{n-1}$.
If these happen, then the identity above becomes $TM = \Psi$, and we can try to take $\Psi = T$. If $T$ is not degenerate, we will have $M = I$.

In order to do this, we go back to counting paths in the directed graph $[n] \times \Z$ from section \ref{sec:GT}.
On this graph, we mark the initial condition $x_1 \leq x_2 \leq \cdots \leq x_n$ by putting a mark at the vertex $(i,x_i)$.
We call this the graph of the initial condition and note that it is moving up-right, which is to say that $(i,x_i) \leq (i+1,x_{i+1})$ coordinate-wise.

Introduce the $n \times \Z$ matrix $N$ as
$$ N(i,y) = \kappa(i,x_i,1,y) = S^{i-1}(x_i,y).$$
We have that
$$\Phi = N \mu^{-1} P^t = N S^{1-n} P^t.$$

\subsection{Path counting}
Recall that
\begin{equation}\label{eqn:binom} \kappa(j,x;i,y) = S^{j-i}(x,y) = \binom{y-x-1}{j-i-1}.\end{equation}
Here the binomial coefficients need to be understood in their combinatorial form, namely
$$\binom{n}{k} = \frac{n(n-1) \cdots (n-k+1)}{k!} \mathbf{1}_{0 \leq k \leq n}.$$
We adopt the convention $\binom{n}{-1} = \mathbf{1}_{n=-1}$, so that $S^0(x,y) = \binom{y-x-1}{-1}$.

Consider paths in our graph from $(n,x)$ to $(1,y)$ such that $x \leq x_n$ and $y \geq x_1$.
Since the graph of the initial condition goes up-right and the paths move up/up-left, any such path must cross the graph exactly once.
The crossing can happen in one of two ways: under-crossing or over-crossing.

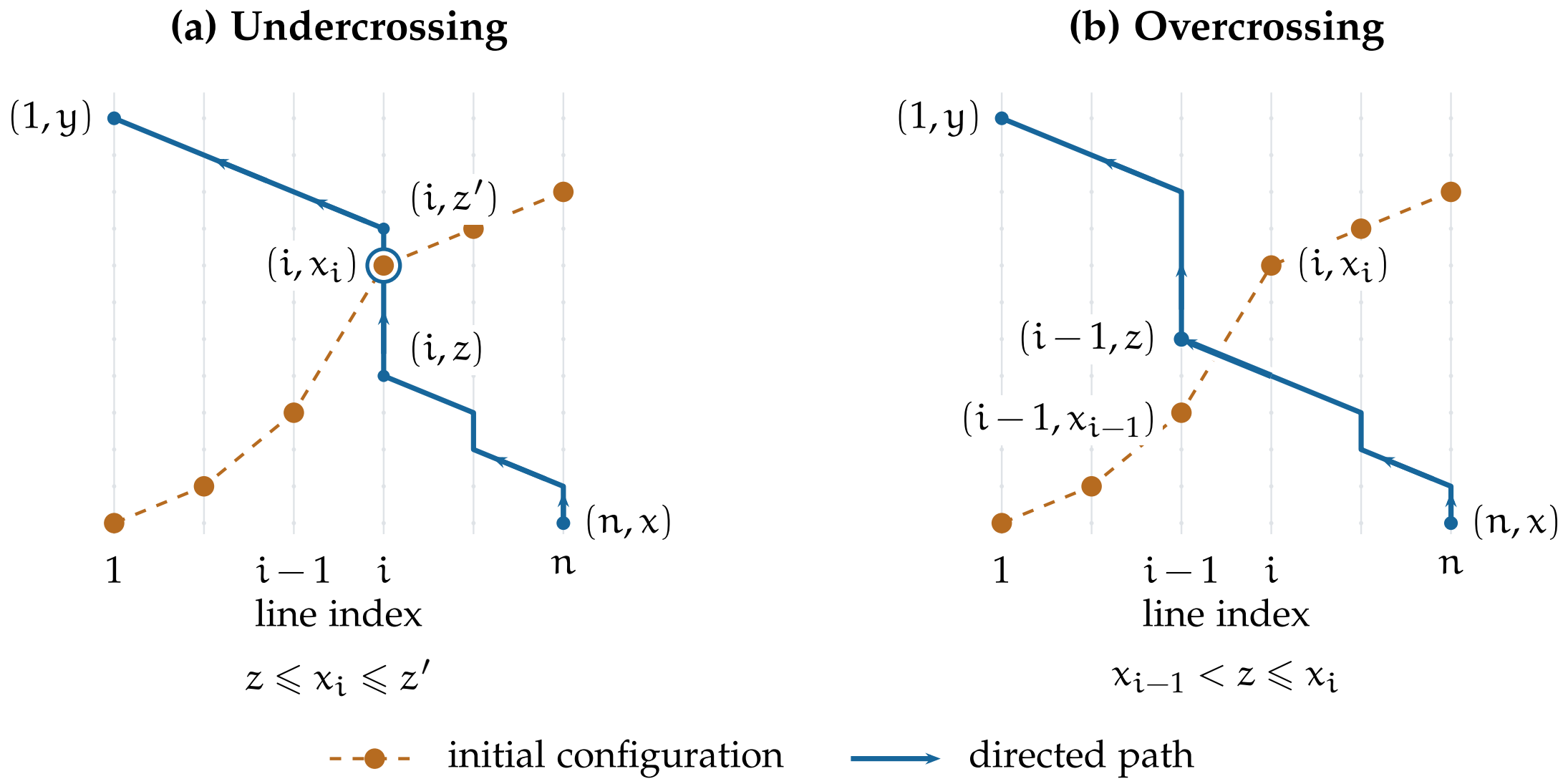
\begin{figure}
\begin{tikzpicture}[x=.83cm,y=.34cm,font=\small]
% The dashed line joins the marked initial heights only as a visual guide.
\foreach \shift in {0,8.2}{
  \begin{scope}[xshift=\shift cm]
    \foreach \j in {1,...,6}{
      \draw[lattice,line width=.45pt] (\j,.7)--(\j,12.7);
      \foreach \h in {1,...,12}{\fill[lattice] (\j,\h) circle[radius=.55pt];}
    }
    \draw[profile,dashed,line width=.85pt]
      (1,1)--(2,2)--(3,4)--(4,8)--(5,9)--(6,10);
    \foreach \p in {(1,1),(2,2),(3,4),(4,8),(5,9),(6,10)}
      \node[profilemark] at \p {};
    \foreach \j/\lab in {1/1,2/\phantom{1},3/{i-1},4/i,5/\phantom{1},6/n}
      \node[below,font=\small] at (\j,.5) {$\lab$};
    \node[below,font=\small] at (3.5,-.65) {line index};
  \end{scope}
}
% (a) A vertical stretch passes through (i,x_i).
\node[font=\bfseries] at (3.5,14.4) {(a) Undercrossing};
\draw[walk] (6,1)--(6,2)--(5,3)--(5,4)--(4,5)--(4,9)
  --(3,10)--(2,11)--(1,12);
\draw[direction] (6,1.15)--(6,1.85);
\draw[direction] (5.8,2.2)--(5.2,2.8);
\draw[direction] (4,5.6)--(4,6.8);
\draw[direction] (3.8,9.2)--(3.2,9.8);
\draw[direction] (2.7,10.3)--(2.1,10.9);
\fill[pathblue] (6,1) circle[radius=1.8pt];
\fill[pathblue] (1,12) circle[radius=1.8pt];
\node[labeltext,anchor=west] at (6.15,1) {$(n,x)$};
\node[labeltext,anchor=east] at (.85,12) {$(1,y)$};
\draw[pathblue,line width=1pt,fill=white] (4,8) circle[radius=4.3pt];
\node[profilemark] at (4,8) {};
\fill[pathblue] (4,5) circle[radius=1.6pt];
\fill[pathblue] (4,9) circle[radius=1.6pt];
\node[labeltext,anchor=west] at (4.2,5.7) {$(i,z)$};
\node[labeltext,anchor=east] at (3.8,8) {$(i,x_i)$};
\node[labeltext,anchor=west] at (4.2,9.8) {$(i,z')$};
\node at (3.5,-3.2) {$z\le x_i\le z'$};
% (b) A diagonal edge crosses the gap between consecutive marks.
\begin{scope}[xshift=8.2cm]
  \node[font=\bfseries] at (3.5,14.4) {(b) Overcrossing};
  \draw[walk] (6,1)--(6,2)--(5,3)--(5,4)--(4,5)--(3,6)
    --(3,10)--(2,11)--(1,12);
  \draw[direction] (6,1.15)--(6,1.85);
  \draw[direction] (5.8,2.2)--(5.2,2.8);
  \draw[direction] (3,6.8)--(3,8.1);
  \draw[direction] (2.7,10.3)--(2.1,10.9);
  \fill[pathblue] (6,1) circle[radius=1.8pt];
  \fill[pathblue] (1,12) circle[radius=1.8pt];
  \node[labeltext,anchor=west] at (6.15,1) {$(n,x)$};
  \node[labeltext,anchor=east] at (.85,12) {$(1,y)$};
  \draw[white,line width=4.3pt] (4,5)--(3,6);
  \draw[direction,line width=1.7pt] (4,5)--(3,6);
  \fill[pathblue] (3,6) circle[radius=2pt];
  \node[labeltext,anchor=east] at (2.8,6) {$(i-1,z)$};
  \node[labeltext,anchor=east] at (2.8,3.8) {$(i-1,x_{i-1})$};
  \node[labeltext,anchor=west] at (4.2,8) {$(i,x_i)$};
  \node at (3.5,-3.2) {$x_{i-1}<z\le x_i$};
\end{scope}
% Shared legend.
\begin{scope}[shift={(4.4,-5.4)}]
  \draw[profile,dashed,line width=.85pt] (-1,0)--(0,0);
  \node[profilemark] at (-.5,0) {};
  \node[anchor=west] at (.15,0) {initial configuration};
  \draw[direction] (4.8,0)--(5.8,0);
  \node[anchor=west] at (5.95,0) {directed path};
\end{scope}
\end{tikzpicture}
\caption{The two types of crossing of the initial configuration.
  The marked points are $(j,x_j)$; the dashed segments joining them are
  visual guides, not edges of the directed graph. Paths move upwards
  and diagonally up-left. In an undercrossing, the path enters line $i$
  at height $z\le x_i$ and leaves at height $z'\ge x_i$, passing through
  $(i,x_i)$. In an overcrossing, the diagonal step from line $i$ to line
  $i-1$ arrives at $(i-1,z)$ with $x_{i-1}<z\le x_i$, passing between
  the two consecutive marked points.} \label{fig:1}
\end{figure}

An under-crossing is a path for which there is a (unique) $i$ such that the path enters line $i$ at some $z \leq x_i$ and exits the line $i$ at some $z' \geq x_i$.
An over-crossing is a path whose diagonal step from line $i$ to line $i-1$ arrives at height $z\in(x_{i-1},x_i]$; the index $i$ is unique. See Figure \ref{fig:1}.

We thus find that
$$ \kappa(n,x; 1,y) = U(x,y) + O(x,y),$$
where $U$ and $O$ count under- and over-crossings, respectively.

The number of under-crossing paths that cross at line $i > 1$ is
$$ \sum_{z \leq x_i} \kappa(n,x; i,z) \kappa(i,x_i;1,y)$$
Indeed, such paths must enter line $i$ at some $z \leq x_i$, then move upwards to location $(i,x_i)$ and then go freely from $(i,x_i)$ to $(1,y)$.
When $i = 1$, any under-crossed path must enter line 1 at location $x_1$ and end there (so $y$ must equal $x_1$). The number of such paths
is $\kappa(n,x;1,x_1) \kappa(1,x_1;1,y)$. Therefore,
\begin{equation} \label{eqn:U}
    U(x,y) = \kappa(n,x;1,x_1) \kappa(1,x_1;1,y) + \sum_{i=2}^n \sum_{z \leq x_i} \kappa(n,x; i,z) \kappa(i,x_i;1,y).
\end{equation}
From the hockey-stick identity for binomial coefficients,
$$\sum_{z \leq x_i} \kappa(n,x; i,z) = \sum_{z \leq x_i} \binom{z-x-1}{n-i-1} = \binom{x_i-x}{n-i} =S^{n-i+1}(x,x_i+1) =: A_i(x).$$
Let us define for $1 \leq i \leq n$,
$$ A_i(x)  = \binom{x_i-x}{n-i}.$$
Denote by $A$ the $\Z \times n$ matrix whose columns are $A_1, \ldots, A_n$.

From the triangle identity for binomial coefficients, $ \kappa(n,x;1,x_1) = A_1(x) - A_1(x+1)$. We can thus write \eqref{eqn:U} as 
\begin{equation} \label{eqn:U2}
U(x,y) = A\cdot N (x,y) - A_1(x+1)\mathbf{1}_{y=x_1} = AN (x,y) - R(x,y).
\end{equation}

The number of paths that over-cross at line $i$ is
$$\sum_{z \in (x_{i-1},x_{i}]} \kappa(n,x;i-1,z) \kappa(i-1,z;1,y) = S^{n-i+1} \chi_{(x_{i-1},x_{i}]} S^{i-2}(x,y)$$
where $\chi_Sf(x) = f(x) \mathbf{1}_{x \in S}$ is the projection operator. Over-crossings can only happen at lines $i >1$.
Therefore,
\begin{equation} \label{eqn:O}
    O(x,y) = \sum_{i=1}^{n-1} S^{n-i} \chi_{(x_i,x_{i+1}]} S^{i-1}(x,y).
\end{equation}

Since $\mu(x,y) = \kappa(n,x;1,y) = (O+U) (x,y)$ for $x \leq x_n$ and $y \geq x_1$, we arrive at
\begin{equation}
\chi_{(-\infty, x_n]} \, \mu \, \chi_{[x_1,\infty)} = \chi_{(-\infty, x_n]} (AN - R + O) \chi_{[x_1,\infty)},
\end{equation}
which we rewrite as
\begin{equation}
    \chi_{(-\infty, x_n]} AN \chi_{[x_1,\infty)} = \chi_{(-\infty, x_n]} (\mu +R - O) \chi_{[x_1,\infty)}.
\end{equation}

We observe that $N \chi_{[x_1,\infty)} = N$ because any path from $(i,x_i)$ to $(1,y)$ must end at $y \geq x_1$. Similarly, $O \chi_{[x_1,\infty)} = O$ because any path that over-crosses must end at a location above $x_1$. Also, $R \chi_{[x_1,\infty)} = R$ since $R = A_1 \otimes \chi_{\{x_1\}}$. Therefore,
\begin{equation} \label{eqn:counting}
    \chi_{(-\infty, x_n]} AN = \chi_{(-\infty, x_n]} (\mu \chi_{[x_1,\infty)} +R - O).
\end{equation}

\subsection{From counting to a polynomial identity}
The entries of the matrices $A, R, O, \mu$ can be extended in the first variable to polynomials.
Denote
$$ (x)_n = x(x-1)\cdots (x-n+1), \qquad x \in \Z.$$
Define the following kernels, all of which are polynomials in the first variable.
\begin{align*}
    \bar A(x,i) &= \bar{A}_i(x) = \frac{(x_i-x)_{n-i}}{(n-i)!} \\
    \bar R (x,y) &= \bar{A}_1(x+1) \mathbf{1}_{y=x_1} = \frac{(x_1-x-1)_{n-1}}{(n-1)!} \mathbf{1}_{y=x_1} \\
    \bar S^k(x,y) &= \frac{(y-x-1)_{k-1}}{(k-1)!}\\
    \bar O(x,y) &= \sum_{i=1}^{n-1} \bar S^{n-i} \chi_{(x_i,x_{i+1}]} S^{i-1}(x,y)\\
    \bar \mu(x,y) &= \frac{(y-x-1)_{n-2}}{(n-2)!}
\end{align*}
The observation is that if $x < x_1$ then the kernels with bars agree with the corresponding kernels without the bars (the indicator in the binomial coefficients becomes 1).
As such, \eqref{eqn:counting} becomes
\begin{equation} \label{eqn:poly}
    \chi_{(-\infty, x_1)} \bar AN = \chi_{(-\infty, x_1)} (\bar \mu \chi_{[x_1,\infty)} +\bar R - \bar O).
\end{equation}
This is an identity of polynomials (column-wise with degree up to $n-1$) in the first variable, which agree over the infinite set $(-\infty, x_1)$. Therefore it agrees everywhere:
\begin{equation} \label{eqn:barcounting}
\bar AN = \bar \mu \chi_{[x_1,\infty)} +\bar R - \bar O.
\end{equation}

Recall $M = \Phi \Psi$ and $\Phi = N \mu^{-1} P^t$. Let $\hat{\Psi} = P^t \Psi$. We know that $P^t$ maps a polynomial of degree $d$ and leading coefficient $a$ to another polynomial of degree $d$ and leading coefficient $a$. As such, $P^t: V_{n-1} \to V_{n-1}$ is a linear bijection. Denote the inverse as $P^{-t}$ (which also has an explicit integral kernel as shown later). If the columns of $\Psi$ form a basis of $V_{n-1}$, then so do the columns of $\hat{\Psi}$.
Thus we wish to find a basis of $V_{n-1}$ such that $N \mu^{-1} \hat{\Psi} = I$.

From \eqref{eqn:barcounting} we see that
\begin{equation} \label{eqn:AM} \bar A M = \bar A (N \mu^{-1}) \hat{\Psi} = (\bar \mu \chi_{[x_1,\infty)}\mu^{-1} + \bar R \mu^{-1} - \bar O \mu^{-1}) \hat{\Psi}.\end{equation}

\subsection{Spectrum}
Our goal is to invert the identity \eqref{eqn:AM} to solve for $\Psi$. To this end, we have to understand how the operator $\bar R \mu^{-1} + \bar \mu \chi_{[x_1,\infty)]} \mu^{-1} - \bar O \mu^{-1}$ acts on $V_{n-1}$. We will prove

\begin{proposition} \label{prop:identity}
    The operator $\bar R \mu^{-1} + \bar \mu \chi_{[x_1,\infty)]} \mu^{-1}$ acts as the identity on $V_{n-1}$.
\end{proposition}

Recall we assumed that $x_1 = 0$. (A general $x_1$ simply conjugates the operator by a translation, which does not alter the proposition.)
The operator $\bar \mu \chi_{[0,\infty)} \mu^{-1}$ is non-trivial because it is not clear if the polynomial kernel of $\bar \mu$ can be multiplied over the infinite set $[0,\infty)$ with the kernel of $\mu^{-1}$. So firstly we devise a formula for this kernel.

\begin{lemma} \label{lem:SbarS}
Let $k \geq 1$. We have the formula
$$ \bar{S}^k \chi_{[0,\infty)} S^{-k}(x,y) = \mathbf{1}_{\{-k\leq y\leq -1\}} \frac{1}{(2\pi i)^2} \oint \limits_{\gamma_1} dw_1 \oint \limits_{\gamma_0} dw_2\,  \frac{w_1^{-x-1}w_2^y}{w_2-w_1} \big (\frac{w_2-1}{w_1-1} \big)^k.$$
Here $\gamma_1$ and $\gamma_0$ are contours enclosing 1 and 0, respectively, that do not intersect.
\end{lemma}

\begin{proof}
Applying $\nabla^k$ in $x$ to the coefficient formula for
$\mathbf{1}_{x=y}$ gives
\begin{equation}\label{eqn:Sk}
S^{-k}(x,y)=\frac{1}{2\pi i}\oint_{|w|=r>0}
w^{y-x-1}(w-1)^k\,dw.
\end{equation}
For any integer $k$ this formula also holds with $r>1$.
Likewise, extracting the coefficient of $(w-1)^{k-1}$ gives
\begin{equation}\label{eqn:barS}
\bar S^k(x,y)=\frac{1}{2\pi i}\oint_{|w-1|=r<1}
\frac{w^{y-x-1}}{(w-1)^k}\,dw.
\end{equation}
Choose the $w_2$-circle initially so large that $|w_1/w_2|<1$.
The sum over the intermediate coordinate $z\geq0$ is geometric,
and gives
\[
\bar S^k\chi_{[0,\infty)}S^{-k}(x,y)
=\frac{1}{(2\pi i)^2}\oint_{\gamma_1}dw_1\oint_{\gamma_0}dw_2\,
\frac{w_1^{-x-1}w_2^y}{w_2-w_1}
\left(\frac{w_2-1}{w_1-1}\right)^k.
\]
Shrinking the $w_2$-circle to a small circle about zero crosses
$w_2=w_1$, whose contribution is
$(2\pi i)^{-1}\oint_{\gamma_1}w_1^{y-x-1}\,dw_1=0$.
On the small circle the integral vanishes for $y\geq0$ by analyticity.
For $y<-k$, use the large circle instead: its integrand is
$O(|w_2|^{y+k-1})=O(|w_2|^{-2})$, so it vanishes upon expansion
to infinity. This proves both the formula and its support.
\end{proof}

The formula in Lemma \ref{lem:SbarS} implies $\bar S^k \chi_{[0,\infty)} S^{-k}$ safely acts on any polynomial. Introduce the sequence of polynomials $q_0,q_1,q_2, \ldots$ according to
\begin{equation} \label{eqn:qd}
    q_0 = 1, \quad q_d(x) = (x+1) (x+2) \cdots (x+d).
\end{equation}

\begin{lemma} \label{lem:spectrum}
   For every $k \geq 1$ and $d \geq 0$ it holds that
   $$ \bar S^k \chi_{[0,\infty)} S^{-k} \cdot q_d = q_d \, \mathbf{1}_{\{d < k\}}.$$
   So for every $k' \geq k$, $\bar S^k \chi_{[0,\infty)} S^{-k}$ maps $V_{k'-1}$ onto $V_{k-1}$ and $V_{k-1}$ bijectively onto itself.
\end{lemma}

\begin{proof}
Put $A_k=\bar S^k\chi_{[0,\infty)}S^{-k}$. By Lemma
\ref{lem:SbarS}, only the values at $-k,\ldots,-1$ enter $A_kf$.
Moreover, $A_kf$ is a polynomial in $x$ of degree at most $k-1$:
in its defining product, $S^{-k}(z,y)$ has finite support in $z$
for each $y$, and $\bar S^k(x,z)$ has degree $k-1$ in $x$.

We claim that $A_kf$ interpolates $f$ at these $k$ points. Set
$F(w)=\sum_{y=-k}^{-1}f(y)w^y$. For $-k\leq x\leq-1$,
the $w_1$-integrand in Lemma \ref{lem:SbarS} has no pole at zero
and is $O(|w_1|^{-2})$ at infinity. Expanding its contour past
$w_1=w_2$ therefore gives
\[
(A_kf)(x)=\frac{1}{2\pi i}\oint_{\gamma_0}
w^{-x-1}F(w)\,dw=f(x).
\]
For $d<k$, both $A_kq_d$ and $q_d$ have degree at most $k-1$
and agree at $k$ points, so they are equal. For $d\geq k$,
all these points are roots of $q_d$, so $A_kq_d=0$.
The assertion about $V_{k'-1}$ follows because the monic polynomials
$q_0,\ldots,q_{k'-1}$ form a basis.
\end{proof}

Next, we look at the action of $\bar R \mu^{-1}$ on $V_{n-1}$.

\begin{lemma} \label{lem:barR}
    Let $q \in V_{n-1}$ be a polynomial with coefficient $c$ in front of the monomial $x^{n-1}$. Then $\bar R \mu^{-1} \cdot q = c q_{n-1}$.
    In particular, $\bar R \mu^{-1} \cdot q_d = q_{n-1} \mathbf{1}_{d=n-1}$.
\end{lemma}

\begin{proof}
Since $\mu^{-1}=\nabla^{n-1}$ and $x_1=0$,
\[
\mu^{-1}q(0)=(-1)^{n-1}(n-1)!c,\qquad
\bar A_1(x+1)=\frac{(-1)^{n-1}q_{n-1}(x)}{(n-1)!}.
\]
Hence
\[
\bar R\mu^{-1}q(x)=\bar A_1(x+1)\mu^{-1}q(0)=c q_{n-1}(x).
\]
\end{proof}

Consider the linear operator $\bar R \mu^{-1} + \bar \mu \chi_{[0,\infty)} \mu^{-1}$ in the basis $q_0, \ldots, q_{n-1}$ of $V_{n-1}$.
By Lemmas \ref{lem:SbarS}, \ref{lem:spectrum} and \ref{lem:barR},
the action of this operator on this basis is the identity. Proposition \ref{prop:identity} now follows by linearity.

Finally, we consider the action of $\bar O \mu^{-1}$.

\begin{proposition} \label{prop:barO}
    If $q \in V_{n-1}$ has degree $n-d$, then $\bar O \mu^{-1} \cdot q$ has degree at most $n-d-1$.
    Thus, $\bar O \mu^{-1}$ is nilpotent of order $n$ over $V_{n-1}$ ($(\bar O \mu^{-1})^n = 0$) and, therefore,
    $I - \bar O\mu^{-1}$ is a degree and top coefficient preserving linear bijection on $V_{n-1}$. Its inverse is
    $$ (I - \bar O\mu^{-1})^{-1} = I + \bar O \mu^{-1} + \cdots + (\bar O \mu^{-1})^{n-1} = I + \sum_{k\geq 1} (\bar O \mu^{-1})^k.$$
\end{proposition}

\begin{proof}
Write
\[
\bar O\mu^{-1}=\sum_{j=1}^{n-1}
\bar S^{n-j}\chi_{(x_j,x_{j+1}]}\nabla^{n-j}.
\]
All intermediate sums are finite. If $q$ has degree $n-d$,
then $\nabla^{n-j}q=0$ for $j<d$. For $j\geq d$, the corresponding
summand has degree at most $n-j-1\leq n-d-1$ in $x$.
Thus $\bar O\mu^{-1}$ lowers degree, and all the conclusions follow.
\end{proof}

\subsection{Correlation kernel}
Recall the identity \eqref{eqn:AM}. Due to Propositions \ref{prop:identity} and \ref{prop:barO}, we may set
\begin{equation} \label{eqn:psihat} \hat{\Psi} = (I - \bar O \mu^{-1})^{-1} \cdot \bar A.\end{equation}
Here we mean that the $j$-th column of $\hat{\Psi}$ is the polynomial $(I - \bar O \mu^{-1})^{-1}\bar A_j$.
We note that the columns of $\bar A$ form a basis of $V_{n-1}$ since column $j$ is a polynomial of degree $n-j$.
As a result, the columns of $\hat{\Psi}$ form a basis of $V_{n-1}$ by Proposition \ref{prop:barO}.

Identity \eqref{eqn:AM} becomes
\begin{equation} \label{eqn:AMA} \bar A M = \bar A.\end{equation}
The columns of $\bar A$ are linearly independent, so
$\bar A(M-I)=0$ implies $M=I$.

Recalling the definition of $M$ from \eqref{eqn:grammulti}, we see that $M=I$ means
\begin{equation} \label{eqn:hatpsi} \nabla^{n-i} \cdot \hat{\Psi}_j(x_i) = \mathbf{1}_{i=j} \quad 1 \leq i,j \leq n.\end{equation}

In the case $m=1$, with $t=t_1$ and $\Lambda = \Psi \Phi$, the Eynard-Mehta theorem tells us that for $a \in \Z$,
\begin{equation} \label{eqn:EMcorr} \mathbb{P}(L(t,n \mid x) \leq a) = \det(I - \chi_{(a,\infty)}\Lambda \chi_{(a,\infty)})_{\ell^2(\Z)}.\end{equation}
We have
\begin{equation} \label{eqn:psiphi} 
\Lambda = P^{-t} (I - \bar O \mu^{-1})^{-1}\bar A N \mu^{-1} P^t.
\end{equation}
A calculation shows that
\begin{equation} \label{eqn:barAsum}
    \bar A N\mu^{-1} (x,y) = \sum_{j=1}^n \bar S^{n-j+1}(x-1,x_j) S^{j-n}(x_j,y).
\end{equation}
\begin{equation} \label{eqn:barOsum}
    \bar O \mu^{-1}(x,y) = \sum_{j=1}^{n-1} \bar S^{n-j} \chi_{(x_j,x_{j+1}]} S^{j-n}(x,y).
\end{equation}

For general $m$, the Gram matrix \eqref{eqn:grammulti} is
$$ M_{i,j} = \nabla^{n-i} P^{t_m} \Phi_m(x_i,j).$$
If we set
$$ \Phi_m = P^{-t_m} (I-\bar{O}\mu^{-1})^{-1}\bar A,$$
then \eqref{eqn:hatpsi}, with $t=t_m$, gives $M = I$.
The correlation kernel
$$ \Lambda^m = \big [ \Lambda^m_{i,j} \big ]_{1 \leq i,j \leq m}$$
has a $m \times m$ block structure with each block acting on $\ell^2(\Z)$.
The blocks are
\begin{equation} \label{eqn:lambdamulti}
\Lambda^m_{i,j} = \Phi_{i,m} \Phi_m \Phi_1 \Phi_{1,j} - \Phi_{i,j}\mathbf{1}_{i<j} = - P^{(t_j-t_i)} \mathbf{1}_{t_i < t_j} + P^{-t_i} (I - \bar O \mu^{-1})^{-1}\bar A N \mu^{-1} P^{t_j}.
\end{equation}
Eynard-Mehta Theorem then gives
\begin{equation}
    \mathbb{P}(L(t_k,n \mid x) \leq a_k, 1 \leq k \leq m) = \det(I - \chi \Lambda^m \chi)_{\ell^2(\Z \times [m])},
\end{equation}
where the projection $\chi$ equals $\chi(x,k) = \mathbf{1}_{x > a_k}$.

We have proved
\begin{theorem} \label{thm:BLPtoppath}
    Let $n \geq 2$.
    Starting from some initial condition $x \in \Z^n_\leq$, the process $t \mapsto L(t,n \mid x)$ of Bernoulli last-passage percolation
    has the following finite-dimensional laws. Let $0 < t_1 < t_2 < \ldots < t_m$ and $a_1, a_2, \ldots, a_m$ be integers. Then
    $$ \mathbb{P}(L(t_k,n \mid x) \leq a_k, 1 \leq k \leq m) = \det(I - \chi \Lambda^m \chi)_{\ell^2(\Z \times [m])}.$$
    The kernel $\Lambda^m$ is given by \eqref{eqn:lambdamulti} and $\chi(x,k) = \mathbf{1}_{x > a_k}$ is a projection.
\end{theorem}

\section{Contour integral formula for the kernel in Bernoulli last passage percolation} \label{sec:BLPPcontourintegral}
Consider the Bernoulli last passage percolation model with $p = \frac{1}{2}$ and initial conditions of the form
\begin{equation} \label{eqn:yj} x_j = j-1 + y_j, \quad 1 \leq j \leq n\end{equation}
with $y_1 = y_2 = 0$. The condition $x_{j+1} \geq x_j$ becomes $y_{j+1}-y_j \geq -1$.

We are going to prove the following theorem.
\begin{theorem} \label{thm:BLPkernelformula}
    Assume $n \geq 2$ and consider the initial condition \eqref{eqn:yj} for the Bernoulli last passage percolation model with $p = \frac{1}{2}$.
    Let $0 < t_1 < t_2 < \ldots < t_m$ and $a_1, a_2, \ldots, a_m$ be integers. Then,
    $$ \mathbb{P}(L(t_k,n \mid x) \leq a_k, 1 \leq k \leq m) = \det(I - \chi \Lambda \chi)_{\ell^2(\Z \times [m])}.$$
    Here,
    $$ \Lambda(x,i;y,j) = - Q^{t_j-t_i}(x,y) \ind{t_i < t_j} + J(x,t_i;y,t_j).$$
    
    The kernel $Q^k$ for $k \in \Z$ is given by
    \begin{equation} \label{eqn:Qk} Q^k(x,y) = \frac{1}{2\pi \mathbf{i}} \oint_{\gamma_{-1}}d\zeta\, (1+\zeta)^{y-x-k-1} \big( 1+\frac{\zeta}{3}\big )^k \end{equation}
    where $\gamma_{-1}$ is a closed contour containing only the pole at $\zeta = -1$.
    
    The kernel $J$ is given by the following alternating series.
    $$J = J_0 - J_1 + J_2 - J_3 + \cdots,$$
    where
    \begin{align} \label{eqn:JkBLP}
    J_k(x,s;y,t) & = \int_{[0,n-1]^{k+1}} \, du_1 \cdots du_{k+1}\, \ind{\lfloor u_1 \rfloor > \lfloor u_2 \rfloor > \cdots > \lfloor u_{k} \rfloor \geq \lfloor u_{k+1} \rfloor } \\ \nonumber
    & \frac{1}{(2\pi \mathbf{i})^{k+2}} \oint_{\gamma_1} d\zeta_0 \oint_{\gamma_1} d\zeta_1 \cdots \oint_{\gamma_1} d\zeta_{k} \oint_{\gamma_{-1}} d\zeta_{k+1} \\ \nonumber
    & \big( \frac{1-\zeta_{k+1}}{1-\zeta_0} \big)^{n-1} \frac{(1+\zeta_{k+1})^{y-1-t}}{(1+\zeta_0)^{x-s}} \frac{(1 + \frac{\zeta_{k+1}}{3})^t}{(1 + \frac{\zeta_{0}}{3})^s} \\ \nonumber
    & \prod_{i=0}^k (2\zeta_i) \prod_{i=1}^k \frac{\big( \frac{1+\zeta_{i-1}}{1+\zeta_i}\big)^{y_{\lfloor u_i \rfloor+2}}- \big(\frac{1+\zeta_{i-1}}{1+\zeta_i}\big)^{y_{\lfloor u_i \rfloor+1}}}
    {\zeta_i^2-\zeta_{i-1}^2} \big ( \frac{1-\zeta_{i-1}^2}{1-\zeta_i^2}\big)^{\lfloor u_i \rfloor}\\ \nonumber
    & \times \frac{\big( \frac{1+\zeta_k}{1+\zeta_{k+1}}\big)^{y_{\lfloor u_{k+1}\rfloor+1}}}{\zeta_k^2-1} \big (\frac{1-\zeta_k^2}{1-\zeta_{k+1}^2} \big )^{\lfloor u_{k+1}\rfloor}.
\end{align}
For $k = 0$ the $u_1$-integral is over $[0,n]$ rather than $[0,n-1]$, that is, $\lfloor u_1 \rfloor$ ranges over $\{0,\ldots,n-1\}$; for $k \geq 1$ the constraint $\lfloor u_{k+1}\rfloor \leq \lfloor u_k \rfloor \leq n-2$ is automatic.
The contours are arranged as follows. The $\zeta_i$-contours for $0 \leq i \leq k$ are closed contours around 1 such that the $\zeta_i$-contour contains the $\zeta_{i-1}$-contour.
The $\zeta_{k+1}$-contour is a closed contour around $-1$.
\end{theorem}

For the remainder of this section, we will build up to the proof of this theorem.

\subsection{Contour integral formulas for the kernel}
We are going to provide a formula for the kernels $\bar O \mu^{-1}$ and $\bar A N\mu^{-1}$ using contour integrals.

\begin{lemma} \label{lem:barocontour}
    Assume that $n \geq 1$ and $x_1=0$. We have that
    $$\bar O \mu^{-1}(x,y) = \frac{1}{(2 \pi \mathbf{i})^2}\oint_{\gamma_1}dw_1 \oint_{\gamma_0}dw_2\, \frac{(w_2-1)^{n-1}}{(w_1-1)^{n-1}} \frac{w_2^{y-1}}{w_1^x} \psi(w_1,w_2)$$
    where
    $$\psi(w_1,w_2) = \frac{1}{1-w_2}\sum_{j=0}^{n-2}  \big(\frac{w_1}{w_2}\big)^{x_{j+2}} \big (\frac{w_1-1}{w_2-1}\big )^j + \frac{1}{w_2-w_1}.$$
    Here $\gamma_1$ is a small contour enclosing the pole at $w_1=1$ and $\gamma_0$ is any contour enclosing the pole at $w_2= 0$.
    Furthermore, $\bar O \mu^{-1}(x,y) = 0$ unless $1-n \leq y \leq x_n$.
\end{lemma}

\begin{proof}
The formulas \eqref{eqn:Sk}--\eqref{eqn:barS} and a finite geometric
sum give
\begin{equation}\label{eqn:finitecutoff}
\begin{split}
\bar S^k\chi_{(a,b]}S^{-k}(x,y)
={}&\frac{1}{(2\pi i)^2}\oint_{\gamma_1}dw_1\oint_{\gamma_0}dw_2\,
\frac{w_1^{-x-1}w_2^y}{w_1-w_2}
\left(\frac{w_2-1}{w_1-1}\right)^k\\
&\hspace{15mm}\times\left[
\left(\frac{w_1}{w_2}\right)^{b+1}
-\left(\frac{w_1}{w_2}\right)^{a+1}\right].
\end{split}
\end{equation}
Set $r=w_1/w_2$ and $q=(w_1-1)/(w_2-1)$. Substitution in
\eqref{eqn:barOsum} gives the common factor
$q^{-n}w_2^{y-1}w_1^{-x}/(w_1-w_2)$ multiplied by
\[
\sum_{j=1}^{n-1}(r^{x_{j+1}}-r^{x_j})q^j
=r^{x_n}q^n-q-(q-1)\sum_{j=1}^{n-1}r^{x_{j+1}}q^j.
\]
Here we used $x_1=0$. The first term has no pole at $w_1=1$
and integrates to zero; the other two give the stated $\psi$.

For the support, $S^{j-n}(z,y)$ can be nonzero only when
$z-(n-j)\leq y\leq z$. Since $x_j<z\leq x_{j+1}$ and
$x_j\geq0$, every term of \eqref{eqn:barOsum} is supported in
$1-n\leq y\leq x_n$.
\end{proof}

\begin{lemma} \label{lem:barAcontour}
    Assume that $n \geq 1$ and $x_1=0$. We have that   
    $$\bar A N \mu^{-1}(x,y) = \frac{1}{(2\pi \mathbf{i})^2} \oint_{\gamma_1} dw_1 \oint_{\gamma_0} dw_2\,\frac{(w_2-1)^{n-1}}{(w_1-1)^n} \frac{w_2^{y-1}}{w_1^x} \sum_{j=0}^{n-1}(\frac{w_1}{w_2})^{x_{j+1}}(\frac{w_1-1}{w_2-1})^j.$$
    This equals zero unless $1-n \leq y \leq x_n$.
\end{lemma}

\begin{proof}
This follows from the formulas for the kernels of $\bar S^k$ and $S^{-k}$ from \eqref{eqn:Sk} and \eqref{eqn:barS} together with the representation \eqref{eqn:barAsum} for $\bar A N \mu^{-1}$.
\end{proof}

\subsection{A formula for $(I-\bar O \mu^{-1})^{-1}\bar A N\mu^{-1}$}

\begin{lemma} \label{lem:barocontouryj}
    Assume that $n \geq 2$ and the initial condition is given by \eqref{eqn:yj}.
    We have that
    $$\bar O \mu^{-1}(x,y) = \frac{1}{(2 \pi \mathbf{i})^2}\oint_{\gamma_1}dw_1 \oint_{\gamma_0}dw_2\, \frac{(w_2-1)^{n-1}}{(w_1-1)^{n-1}} \frac{w_2^{y-1}}{w_1^x} \psi(w_1,w_2)$$
    where
    \begin{align*}\psi(w_1,w_2) & = \frac{w_1}{(w_1-w_2)(w_2+w_1-1)}\sum_{j=1}^{n-2}  \left(\big(\frac{w_1}{w_2}\big)^{y_{j+2}} - \big(\frac{w_1}{w_2}\big)^{y_{j+1}} \right) \big (\frac{w_1(w_1-1)}{w_2(w_2-1)}\big )^j \\
    & + \frac{1-w_2}{(w_1-w_2)(w_2+w_1-1)}.\end{align*}
    Here $\gamma_1$ is any closed contour containing 1 and lying inside the disk $\{|w_1-1| < 1/2\}$ while $\gamma_0$ is any closed contour enclosing 0
    and lying inside $\{|w_2| < 1/2\}$ such that $1-\gamma_0$ contains $\gamma_1$.
    Furthermore, $\bar O \mu^{-1}(x,y) = 0$ unless $1-n \leq y \leq y_n+n-1$.
\end{lemma}

\begin{proof}
Arrange the contours as in the statement and put
\[
r=\frac{w_1(w_1-1)}{w_2(w_2-1)},\qquad
f_j=\left(\frac{w_1}{w_2}\right)^{y_{j+2}+1}.
\]
The function in Lemma \ref{lem:barocontour} is
$\psi=(1-w_2)^{-1}\sum_{j=0}^{n-2}f_jr^j+(w_2-w_1)^{-1}$.
Since $r\neq1$, summation by parts gives
\[
\sum_{j=0}^{n-2}f_jr^j
=\frac{f_0+\sum_{j=1}^{n-2}(f_j-f_{j-1})r^j-f_{n-2}r^{n-1}}{1-r}.
\]
The last term cancels the pole at $w_1=1$ and integrates to zero.
Use
\[
\frac{1}{(1-w_2)(1-r)}
=\frac{w_2}{(w_1-w_2)(w_2+w_1-1)}
\]
and $f_0=w_1/w_2$, since $y_2=0$. Combining the constant terms
gives $(1-w_2)/((w_1-w_2)(w_2+w_1-1))$; the differences give
the remaining sum. The support follows from Lemma
\ref{lem:barocontour} and $x_n=n-1+y_n$.
\end{proof}

Define an integral operator with kernel
\begin{equation} \label{eqn:1to1}
    \psi_{1,1}(w_1,\zeta) = \psi(w_1,\zeta)
\end{equation}
which acts on a function $f(w)$ according to
$$\psi_{1,1}\cdot f(w_1) = \frac{1}{2\pi \mathbf{i}}\oint_{\gamma_1'} d\zeta\, \psi_{1,1}(w_1,\zeta) f(\zeta)$$
where $\gamma'_1$ is a closed contour around 1 which contains $w_1$ inside.
We will only be interested in $w_1$ in the region $|w_1-1| < 1/2$ and we will take $\gamma_1'$ to lie insider the disk $\{|\zeta-1| < 1/2\}$ as well.
Define also the function
\begin{equation}
    \psi_{1,0}(\zeta, w_2) = \psi(\zeta,w_2)
\end{equation}
where $w_2$ lies in the disk $\{|w_2| < 1/2\}$ and $\zeta$ lies in the disk $\{|\zeta-1| < 1/2\}$.
The operator $\psi_{1,1}$ acts on $\psi_{1,0}$ according to
$$ \psi_{1,1}\cdot\psi_{1,0}(w_1,w_2) = \frac{1}{2\pi \mathbf{i}}\oint_{\gamma_1'} d\zeta\, \psi_{1,1}(w_1,\zeta) \psi_{1,0}(\zeta,w_2)$$
where the contour $\gamma'_1$ lies inside the disk $\{|\zeta-1| < 1/2\}$ while containing 1 and $w_1$ inside, and $1-\gamma'_1$ has $w_2$ outside.
Similarly, powers of $\psi_{1,1}$ act on $\psi_{1,0}$ in the usual way to give functions $\psi_{1,1}^{k-1}\cdot \psi_{1,0}(w_1,w_2)$
for every integer $k \geq 1$.

\begin{lemma} \label{lem:baropowers}
    For every $k \geq 1$,
    $$(\bar O \mu^{-1})^k(x,y) = \frac{1}{(2 \pi\mathbf{i})^2} \oint_{\gamma_1}dw_1 \oint_{\gamma_0}dw_2\,
    (\frac{w_2-1}{w_1-1})^{n-1} \frac{w_2^{y-1}}{w_1^x} \psi_{1,1}^{k-1} \cdot \psi_{1,0}(w_1,w_2).$$
    The contours are $\gamma_1 = \{|w_1-1| = \rho_1\}$ for $\rho_1 < 1/2$ and $\gamma_0 = \{|w_2| = \rho_0\}$ for $\rho_0 < 1/2$ and $\rho_0 > \rho_1$ (so that $1-\gamma_1$ is contained inside $\gamma_0$).
\end{lemma}

\begin{proof}
The case $k=1$ is Lemma \ref{lem:barocontouryj}. To compose two
copies of its kernel, use the support $z\geq1-n$ and sum the
intermediate coordinate. With variables $(w_1,w_2)$ for the first
copy and $(\zeta_1,\zeta_2)$ for the second, this inserts the factor
\[
\sum_{z\geq1-n}(w_2/\zeta_1)^z
=\left(\frac{w_2}{\zeta_1}\right)^{1-n}
\frac{\zeta_1}{\zeta_1-w_2}.
\]
The sum converges because $|w_2|<|\zeta_1|$.
Expand the $w_2$-contour to infinity. The only exterior poles are
$w_2=w_1$ and $w_2=\zeta_1$; the apparent pole at $w_2=1-w_1$
lies inside the original contour. The contribution from $w_2=w_1$
has no pole at $w_1=1$ and hence integrates to zero. The other
residue gives
\[
\begin{split}
(\bar O\mu^{-1})^2(x,y)
={}&\frac{1}{(2\pi\mathbf i)^3}
\oint_{\gamma_1}dw_1\oint_{\gamma'_1}d\zeta_1
\oint_{\gamma'_0}d\zeta_2\,
\frac{(\zeta_2-1)^{n-1}\zeta_2^{y-1}}
{(w_1-1)^{n-1}w_1^x}\\
&\hspace{20mm}\times\psi(w_1,\zeta_1)\psi(\zeta_1,\zeta_2).
\end{split}
\]
Thus composition of the discrete kernels becomes contour composition
of $\psi$. Repeating the same calculation proves the formula for
every $k$.
\end{proof}

Define the function
\begin{equation}
    \phi_{1,0}(w_1, w_2) = \frac{1}{w_1-1} \sum_{j=0}^{n-1} \big(\frac{w_1}{w_2}\big)^{y_{j+1}} \left(\frac{w_1(w_1-1)}{w_2(w_2-1)}\right)^j.
\end{equation}
Here $w_1$ lies in the disk $\{|w_1-1| < 1/2\}$ and $w_2$ lies in $\{|w_2| < 1/2\}$.
The operator $\psi_{1,1}$ above acts on $\phi_{1,0}$ in the same way it acts on $\psi_{1,0}$.

\begin{lemma} \label{lem:barObarA}
    For every $k \geq 0$,
    $$(\bar O \mu^{-1})^k \cdot \bar A N \mu^{-1}(x,y) = \frac{1}{(2 \pi\mathbf{i})^2} \oint_{\gamma_1}dw_1 \oint_{\gamma_0}dw_2\,
    (\frac{w_2-1}{w_1-1})^{n-1} \frac{w_2^{y-1}}{w_1^x} \psi_{1,1}^{k} \cdot \phi_{1,0}(w_1,w_2).$$
    The contours are $\gamma_1 = \{|w_1-1| = \rho_1\}$ for $\rho_1 < 1/2$ and $\gamma_0 = \{|w_2| = \rho_0\}$ for $\rho_0 < 1/2$ and $\rho_0 > \rho_1$ (so that $1-\gamma_1$ is contained inside $\gamma_0$).
\end{lemma}

\begin{proof}
For $k=0$, substitute $x_j=j-1+y_j$ in Lemma
\ref{lem:barAcontour}; the resulting factor is $\phi_{1,0}$.
Each further multiplication by $\bar O\mu^{-1}$ is exactly the
contour-composition calculation of Lemma \ref{lem:baropowers}.
\end{proof}

Decompose the operator $\psi_{1,1} = \psi_a + \psi_b$ where $\psi_b$ has integral kernel
$$ \psi_b(w_1,\zeta) = \frac{\zeta-1}{(\zeta-w_1)(w_1+\zeta-1)}.$$
If $f(\zeta)$ is a function such that $(\zeta-1)f(\zeta)$ is holomorphic in a neighbourhood of $\zeta = 1$, then
$$ \psi_bf(w_1) = \frac{1}{2\pi \mathbf{i}} \oint_{\gamma_1} d\zeta\, \frac{(\zeta-1)f(\zeta)}{(\zeta-w_1)(w_1+\zeta-1)} = \frac{w_1-1}{2w_1-1} f(w_1)$$
because we can contract the contour to a point and obtain a residue at $\zeta = w_1$. Let $M$ be the multiplication operator
$$ Mf(w) = \frac{w-1}{2w-1} f(w).$$
Thus, $\psi_b f = Mf$. Upon applying this to $f = \psi_a$ and $f = \phi_{1,0}$ inductively, we infer the following.

\begin{lemma} \label{lem:psibaction}
    For $w_1 \in \{|w_1-1| < 1/2\}$ and $w_2 \in \{|w_2| < 1/2\}$,
    $$\psi_{1,1}^k\cdot \phi_{1,0}(w_1,w_2) = (\psi_a + M)^k \cdot \phi_{1,0}(w_1,w_2)$$
    for every $k \geq 0$.
\end{lemma}

Using Lemma \ref{lem:barObarA} and Lemma \ref{lem:psibaction}, we deduce that
\begin{align*}
    & (I - \bar O\mu^{-1})^{-1} \bar A N \mu^{-1}(x,y) = \sum_{k \geq 0} (\bar O \mu^{-1})^k \bar AN\mu^{-1}(x,y) \\
    =&  \frac{1}{(2 \pi\mathbf{i})^2} \oint_{\gamma_1}dw_1 \oint_{\gamma_0}dw_2\,
    (\frac{w_2-1}{w_1-1})^{n-1} \frac{w_2^{y-1}}{w_1^x} (I - M-\psi_a)^{-1}\cdot \phi_{1,0}(w_1,w_2)
\end{align*}
where the contours are as given in Lemma \ref{lem:barObarA}. We may write
$$ (I - M-\psi_a)^{-1}\cdot \phi_{1,0} = (I - (I-M)^{-1}\psi_a)^{-1}\cdot (I-M)^{-1}\phi_{1,0}$$
and $(I-M)^{-1}$ is multiplication by $(1 - \frac{w-1}{2w-1})^{-1} = \frac{2w-1}{w}$.
We conclude the following.

\begin{proposition} \label{prop:barObarA}
    Let $n \geq 2$ and consider the initial condition \eqref{eqn:yj}. Then
    \begin{align*} & (I - \bar O\mu^{-1})^{-1} \bar A N \mu^{-1}(x,y) = \\
    & \frac{1}{(2 \pi\mathbf{i})^2} \oint_{\gamma_1}dw_1 \oint_{\gamma_0}dw_2\,
    (\frac{w_2-1}{w_1-1})^{n-1} \frac{w_2^{y-1}}{w_1^x} (I -\psi)^{-1}\cdot \phi(w_1,w_2).
    \end{align*}
    The closed contour $\gamma_1$ contains 1 and lies inside the disk $\{|w_1-1| < \rho_1\}$ for $\rho_1 < 1/2$. The closed contour $\gamma_0$ contains 0 and lies inside $\{|w_2| < \rho_0\}$ for $\rho_0 < 1/2$. Furthermore, $1-\gamma_1$ is contained inside $\gamma_0$. The integral operator $\psi$ has kernel
    $$\psi(w_1,\zeta) = \frac{2w_1-1}{(w_1-\zeta)(\zeta+w_1-1)} \sum_{j=1}^{n-2} \left( \big( \frac{w_1}{\zeta}\big)^{y_{j+2}} - \big( \frac{w_1}{\zeta}\big)^{y_{j+1}}\right) \big(\frac{w_1(w_1-1)}{\zeta(\zeta-1)}\big)^{j}.$$
    The function $\phi$ is
    $$\phi(w_1,w_2) = \frac{2w_1-1}{w_1(w_1-1)} \sum_{j=0}^{n-1} \big ( \frac{w_1}{w_2}\big)^{y_{j+1}} \big( \frac{w_1(w_1-1)}{w_2(w_2-1)}\big)^j.$$
    If $f(w)$ is a function that is holomorphic on a punctured disk $\{|w-1| < \rho\}\setminus\{1\}$ for some $0 < \rho < 1/2$, then
    $\psi$ acts on $f$ according to
    $$\psi\cdot f(w_1) = \frac{1}{2\pi \mathbf{i}}\oint_{\gamma_1'} d\zeta\, \psi(w_1,\zeta) f(\zeta),$$
    where $\gamma'_1$ is a closed contour inside $\{|\zeta-1| < \rho\}$ which contains $w_1$ and $1$ inside.
    We further understand $(I-\psi)^{-1} = I + \psi + \psi^2 + \psi^3 +\cdots$, and this sum terminates after the $n$-th power.   
\end{proposition}

\subsection{The action of the semigroup $P^t$}
Suppose $0 < p <1/2$ and denote by $P$ the one-step transition kernel of a random walk with $\mathrm{Bernoulli}(p)$ steps. Then for any $t \in \Z$,
\begin{equation} \label{eqn:Pcontour} P^t(x,y) = \frac{1}{2 \pi \mathbf{i}} \oint_{\gamma_0} dz\, \frac{(1-p + pz)^t}{z^{y-x+1}} .\end{equation}
Here $\gamma_0$ is a closed contour that contains zero, lies outside the unit disk and does not contain $- (1-p)/p$. This is possible since $0< p < 1/2$.
We note that $P^t(x,y) = 0$ unless $y-x \geq 0$.

\begin{lemma} \label{lem:PIP}
    Suppose $I$ is a kernel of the form
    $$ I(x,y) = \frac{1}{(2\pi \mathbf{i})^2} \oint_{\gamma_1} dw_1 \oint_{\gamma_0} dw_2 \, f(w_1,w_2) \frac{w_2^{y-1}}{w_1^x}$$
    with $x,y \in \Z$. Here $\gamma_1$ is a closed contour around 1 inside the disk $\{|w-1| < 1/2\}$ and $\gamma_0$ is a closed contour around 0 inside $\{|w| < 1/2\}$.
    Then for $s,t \geq 0$,
    $$P^{-s} I P^t(x,y) = \frac{1}{(2\pi \mathbf{i})^2} \oint_{\gamma_1} dw_1 \oint_{\gamma_0} dw_2 \, \frac{(1-p+pw_2^{-1})^t}{(1-p+pw_1^{-1})^s}f(w_1,w_2) \frac{w_2^{y-1}}{w_1^x}.$$
\end{lemma}

\begin{proof}
Take the $w_1$-contour sufficiently close to $1$ that
$|w_1|>p/(1-p)$. The generating function of $P^{-s}$ then gives
the absolutely convergent sum
\[
\sum_zP^{-s}(x,z)w_1^{-z}
=w_1^{-x}(1-p+pw_1^{-1})^{-s}.
\]
On the right, the binomial sum is finite and gives
\[
\sum_z w_2^{z-1}P^t(z,y)
=w_2^{y-1}(1-p+pw_2^{-1})^t.
\]
Insert these two identities into the contour formula for $I$.
This gives the required formula, with any subsequent contour
deformations taken without crossing poles.
\end{proof}

Letting $p \nearrow 1/2$ we conclude that for $p=1/2$ and $s,t \geq 0$,
\begin{equation} \label{eqn:PIPcontour}
    P^{-s}IP^t(x,y) = \frac{2^{s-t}}{(2\pi \mathbf{i})^2} \oint_{\gamma_1} dw_1 \oint_{\gamma_0} dw_2 \, \frac{(1+ w_2)^t}{(1+w_1)^s}f(w_1,w_2) \frac{w_2^{y-1-t}}{w_1^{x-s}}.
\end{equation}

\subsection{Proof of Theorem \ref{thm:BLPkernelformula}}
According to Theorem \ref{thm:BLPtoppath}, the finite-dimensional laws of $t \mapsto L(t,n \mid x)$ are given in terms of a Fredholm determinant whose kernel is
$$ \Lambda^m(x,s;y,t) = - P^{t-s}\ind{s<t} + P^{-s}(I- \bar O \mu^{-1})^{-1} \bar A N \mu^{-1} P^t(x,y).$$
Proposition \ref{prop:barObarA} gives a contour integral formula for $(I- \bar O \mu^{-1})^{-1} \bar A N \mu^{-1}$.

\begin{lemma} \label{lem:seriesrep}
    With the notation from Proposition \ref{prop:barObarA}, for $k \geq 0$ we have that
    \begin{align*}
        & \psi^k \phi(\zeta_0,\zeta_{k+1}) = \sum_{\substack{(j_1,j_2,\ldots, j_{k+1}) \\ j_1 > j_2 > \cdots > j_k \geq j_{k+1} \\ 0 \leq j_i \leq n-2}}
        \frac{(-1)^k}{(2\pi \mathbf{i})^{k}} \oint_{\gamma_1} d\zeta_1 \cdots \oint_{\gamma_1} d\zeta_{k}\\
        & \prod_{i=0}^k (2\zeta_i-1)
        \prod_{i=1}^k \frac{\big( \frac{\zeta_{i-1}}{\zeta_i}\big)^{y_{j_i+2}}- \big(\frac{\zeta_{i-1}}{\zeta_i}\big)^{y_{j_i+1}}}{(\zeta_i-\zeta_{i-1})(\zeta_i+\zeta_{i-1}-1)}
        r^{j_i}(\zeta_{i-1},\zeta_i)
        \times \frac{\big( \frac{\zeta_k}{\zeta_{k+1}}\big)^{y_{j_{k+1}+1}}}{\zeta_k(\zeta_k-1)} r^{j_{k+1}}(\zeta_k,\zeta_{k+1}).
    \end{align*}
    For $k = 0$ the single index $j_1$ ranges over $0 \leq j_1 \leq n-1$ (this is the range of the sum defining $\phi$). Here $r(w_1,w_2) = \frac{w_1 (w_1-1)}{w_2(w_2-1)}$. The contours are arranged such that the $\zeta_i$-contour contains the $\zeta_{i-1}$-contour for every $i$, and they are closed contours containing 1 and lying inside the disk $\{|\zeta-1| < 1/2\}$.
\end{lemma}

\begin{proof}
Expand the $k$ factors of $\psi$ and the final factor $\phi$ in
their contour composition. This gives precisely the displayed
integrand, initially summed over $1\leq j_i\leq n-2$ for $i\leq k$
and $0\leq j_{k+1}\leq n-1$. Reversing each denominator
$\zeta_{i-1}-\zeta_i$ produces $(-1)^k$.

For $i<k$, the dependence on $\zeta_i$ has the form
\[
\bigl(\zeta_i(\zeta_i-1)\bigr)^{j_{i+1}-j_i}f(\zeta_i),
\]
where $f$ is holomorphic near the region enclosed by its contour.
The apparent pole at $\zeta_i=\zeta_{i-1}$ is removable because
the difference of powers vanishes there; the next contour lies
outside this one. Thus the integral vanishes if $j_{i+1}\geq j_i$.
For $i=k$, the extra factor $(\zeta_k-1)^{-1}$ in $\phi$ instead
requires $j_k\geq j_{k+1}$. Only the stated ordered indices survive.
\end{proof}

Combining Lemma \ref{lem:seriesrep} with Proposition \ref{prop:barObarA} and formula \eqref{eqn:PIPcontour}, we get a formula for
$ P^{-s}(I-\bar O \mu^{-1})^{-1}\bar A N \mu^{-1} P^t$. Then we make the change of variables $\zeta \mapsto \frac{1+\zeta}{2}$ in every contour integral.
This gives an overall conjugation factor of $(2/3)^{s-t} 2^{x-y}$, which we remove from the kernel without affecting the Fredholm determinant,
but which transforms the kernel $P^{t-s}$ to $Q^{t-s}$.
Finally, we rewrite the sums over the indices $j_i$ as integrals in the obvious way. Since $(I-\psi)^{-1} = \sum_k \psi^k$, the sign $(-1)^k$ of Lemma \ref{lem:seriesrep} produces the alternating series $J_0 - J_1 + J_2 - \cdots$. This yields the formula for the kernel $\Lambda^m$ in the statement of Theorem \ref{thm:BLPkernelformula}.

\section{Proof of Theorem \ref{thm:KPZfpformula}} \label{sec:mainthmproof}

\subsection{Proof guide}
The proof proceeds by taking the KPZ scaling limit of the discrete
Fredholm formula in Theorem \ref{thm:BLPkernelformula}. The main issue is
to control the entire series defining the kernel, rather than only
its individual terms. For each fixed order, the contour integrals have
Airy and Gaussian limits. To obtain the limiting Fredholm formula, we
must also control the sums over the $u$-variables, sum over all
orders, and pass to the limit in the Fredholm determinant.

We will prove Theorem \ref{thm:KPZfpformula} for ``one-sided" initial conditions of the form
$$ h_0(u) = \begin{cases}
    Y(u) & u \geq 0 \\ -\infty & u < 0.
\end{cases}
$$
Here $Y: [0,\infty) \to \R$ is a differentiable function with a bounded derivative: $||Y'||_{\sup} < \infty$.
Afterwards, we will extend the proof to all initial conditions as stipulated in Theorem \ref{thm:KPZfpformula}.

The first difficulty concerns the approximation of the initial
profile. The discrete formula depends on the integer increments of the
initial configuration, so uniform approximation of $Y$ alone is not
sufficient for our estimates. Ordinary rounding can produce many
artificial jumps when the profile oscillates near an integer level.
In Section \ref{sec:rounding} we therefore use a rounding procedure
that controls both the approximation error and the separation of jump
sites. Lemma \ref{lem:hysteresis} gives these bounds, while
Lemma \ref{lem:jumpmeasure} shows that the signed measure of discrete
increments converges to $Y'(u)\,du$. This identifies the slope factors
in the limiting series.

The local asymptotic analysis identifies the Airy factors at the two
ends of each term and the Gaussian factors associated with the gaps $u_i-u_{i+1}$.
The global analysis must additionally control
$u$-locations that approach one another or escape to infinity. After
estimating the contour integrals, the dependence on successive $u$-gaps
is bounded by inverse square roots, while the outermost location
has cubic exponential decay. Lemma \ref{lem:fattening} uses the
separation of jump sites to compare the resulting discrete sums with
ordered integrals. This leads to the summable bound of
Proposition \ref{prop:globaldecay}, uniformly in the scaling parameter
and in the order of the series.

We then combine the local limits with these global estimates. At each
fixed order, we first restrict the $u$-locations to a bounded
region with gaps bounded away from zero, where convergence follows
from the contour asymptotics and convergence of the increment
measures. The global bounds allow us to remove these restrictions
and then sum over all orders. Finally, the heat-kernel estimates and
the block-dependent conjugation of
Lemma \ref{lem:conjugationdecay} provide the domination needed to pass
to the limit in the Fredholm determinant. This proves the theorem
for one-sided initial data.

To treat a profile on the whole real line, we truncate it on the left
and apply the one-sided result after a spatial translation. The
variational formula identifies the limit of the corresponding
fixed-point laws. A further estimate, uniform in the truncation
point and summable in the series order, justifies the limit of the
kernels and Fredholm determinants. This last step also gives the
iterated-integral interpretation of the formula for two-sided data.

\subsection{Scaling constants and setup}
Consider the Bernoulli last passage percolation model with $p = \frac{1}{2}$.
Recall the discussion from Section \ref{sec:BLPlimit} about the scaling limit of this model to the KPZ fixed point \eqref{eqn:KPZfplimit}.
We take $\rho = 9$ so that $L(9n,n)/n \to \ell(9) = 7$ as $n$ tends to infinity.
Introduce the following scaling constants:
\begin{equation} \label{eqn:scaleconstants}
    c_1 = 2 \cdot 3^{-1/3}, \quad c_2 = c_1^{2}, \quad c_3 = 9 c_1^{2}, \quad c_4 = 6c_1^{2}.
\end{equation}
Without loss of generality, we assume that $Y(0)=0$. Indeed, replacing $Y$ by $Y+c$ shifts $\mathcal{L}(h_0;\eta,1)$ by $c$, and it correspondingly replaces $(\xi_1,\xi_2)$ by $(\xi_1-c,\xi_2-c)$ in the kernel of Theorem \ref{thm:KPZfpformula}: the heat kernel depends only on $\xi_1-\xi_2$, and $\mathcal{J}_k$ depends on $\xi_1,\xi_2$ and $h_0$ only through $\xi_i - h_0(u)$.
Fix a constant
$$D \geq \max(1, ||Y'||_{\sup}),$$
so that $|Y(u)-Y(u')| \leq D|u-u'|$ and $|Y(u)| \leq Du$.
For an integer $n \geq 2$, the initial condition is
$x_j = j-1 + y_j$ for $1 \leq j \leq n$, where $y_1=y_2=0$ and the integers $y_j$ are obtained from $Y$ by the rounding procedure of Definition \ref{def:hysteresis} in Section \ref{sec:rounding} below.
(The naive choice $y_j = \lfloor c_1 n^{1/3} Y(j/c_2n^{2/3}) \rfloor$ is not adequate for the global estimates; see Remark \ref{rem:rounding}.)
For $\eta \in \R$ define the scaled process
$$ \mathcal{L}_n(h_0; (\eta,1)) = \frac{L(\lfloor 9n - c_3 \eta n^{2/3} \rfloor,n) - 7n +c_4\eta n^{2/3}}{c_1 n^{1/3}}.$$
According to \eqref{eqn:KPZfplimit} and Lemma \ref{lem:hysteresis}(5) below, we have that $\mathcal{L}_n(h_0; (\eta,1)) \to \mathcal{L}(h_0; \eta,1)$ in law as $n$ goes to infinity.
So to derive the f.d.d.s of $\mathcal{L}(h_0; \eta,1)$ we need to consider the limit of
$$ \mathbb{P}(\mathcal{L}_n(h_0; \eta_i,1) \leq a_i; 1 \leq i \leq m)$$
for which we have a Fredholm determinant formula by Theorem \ref{thm:BLPkernelformula} that we can analyse.

\subsection{The discretised initial condition} \label{sec:rounding}
Throughout the rest of Section \ref{sec:mainthmproof} we use the notation
\begin{equation} \label{eqn:latticenotation}
\lambda = \frac{1}{c_2 n^{2/3}}, \quad \beta = \frac{1}{c_1 n^{1/3}}, \quad v_j = \lambda j, \quad T_j = c_1 n^{1/3}\, Y(v_j)\;\;(j \geq 1), \quad \delta_n = \frac{c_1 D}{c_2 n^{1/3}} = \frac{D\lambda}{\beta}.
\end{equation}
Since $Y$ is $D$-Lipschitz, $|T_{j+1}-T_j| \leq \delta_n$ for every $j$, and $|T_j| \leq j\delta_n$. We always assume that $n$ is so large that $\delta_n \leq 1/4$.

\begin{definition}[Hysteresis rounding] \label{def:hysteresis}
Set $y_1 = y_2 = 0$ and, recursively for $2 \leq j \leq n-1$,
$$ y_{j+1} = \begin{cases} y_j & \text{if}\; |T_{j+1}-y_j| < 1, \\ y_j + \mathrm{sgn}(T_{j+1}-y_j) & \text{if}\; |T_{j+1}-y_j| \geq 1. \end{cases}$$
In words, $y$ follows the target $T$, but it moves (by one unit) only once the target has drifted a full unit away from it.
For $0 \leq j \leq n-2$ define
$$ \mathcal{J} = \{ j : y_{j+2} \neq y_{j+1}\}, \qquad \varepsilon_j = y_{j+2}-y_{j+1}, \qquad m_j = \min(y_{j+1},y_{j+2}).$$
We call the elements of $\mathcal{J}$ the jump sites. Note that $0 \notin \mathcal{J}$ because $y_1=y_2$.
\end{definition}

\begin{lemma} \label{lem:hysteresis}
Assume $\delta_n \leq 1/4$. The following hold.
\begin{enumerate}
    \item $|y_j - T_j| < 1$ for $1 \leq j \leq n$, and $|m_j - T_{j+1}| < 2$ for $0 \leq j \leq n-2$.
    \item $y_{j+1}-y_j \in \{-1,0,1\}$ for every $j$. In particular $x_{j+1} \geq x_j$, so $x$ is an admissible initial condition for Theorem \ref{thm:BLPkernelformula}, and $\varepsilon_j \in \{-1,1\}$ for $j \in \mathcal{J}$.
    \item (Separation) If $j \neq j'$ are jump sites then $|j-j'| \geq 1/(2\delta_n)$; equivalently,
    $$ |v_j - v_{j'}| \geq \sigma_n := \frac{\lambda}{2\delta_n} = \frac{\beta}{2D}.$$
    \item (Counting) Any set of $m$ consecutive integers contains at most $1 + 2\delta_n m$ jump sites.
    \item $\big(x_{\lfloor c_2n^{2/3}s \rfloor} - c_2n^{2/3}s\big)/(c_1 n^{1/3}) \to Y(s)$ uniformly on compact subsets of $s \in [0,\infty)$. Consequently \eqref{eqn:KPZfplimit} applies to this initial condition.
\end{enumerate}
\end{lemma}

\begin{proof}
(1) Initially $|y_j-T_j|\leq2\delta_n<1$ for $j=1,2$.
If $|y_j-T_j|<1$, then $|T_{j+1}-y_j|<1+\delta_n$.
Either there is no jump and the error remains below $1$, or the
unit step towards $T_{j+1}$ leaves
\begin{equation}\label{eqn:afterjump}
|T_{j+1}-y_{j+1}|<\delta_n.
\end{equation}
This proves the first bound by induction. Since
$m_j\in\{y_{j+1},y_{j+2}\}$ and $|T_{j+2}-T_{j+1}|\leq\delta_n$,
the bound for $m_j$ follows too.

(2) The increments are $0$ or $\pm1$ by construction, and hence
$x_{j+1}-x_j=1+y_{j+1}-y_j\geq0$.

(3) Let $t<t'$ be consecutive times with $y_{t+1}\neq y_t$.
Between them $y$ is constant, so \eqref{eqn:afterjump} and the
threshold for the next jump give
\[
1\leq|T_{t'+1}-y_{t'}|
<\delta_n+(t'-t)\delta_n.
\]
Thus $t'-t>(1-\delta_n)/\delta_n\geq1/(2\delta_n)$.
The jump sites are these times shifted by $-1$, proving (3).

(4) By (3), $m$ consecutive integers contain at most
$1+2\delta_n(m-1)$ jump sites.

(5) For $j=\lfloor c_2n^{2/3}s\rfloor$, (1) gives
$y_j=c_1n^{1/3}Y(v_j)+O(1)$, while
$|Y(v_j)-Y(s)|\leq D\lambda$. Since $x_j=j-1+y_j$, the scaled
profile equals $Y(s)+O(n^{-1/3})$, uniformly on compact sets.
\end{proof}

\begin{remark} \label{rem:rounding}
Every admissible discrete initial condition has integer increments $y_{j+2}-y_{j+1}$. These enter the kernel $J_k$ of Theorem \ref{thm:BLPkernelformula} through the factors $\big(\frac{1+\zeta_{i-1}}{1+\zeta_i}\big)^{y_{j+2}} - \big(\frac{1+\zeta_{i-1}}{1+\zeta_i}\big)^{y_{j+1}}$. Such a factor vanishes unless $j$ is a jump site, and it is of order one at a jump site (Lemma \ref{lem:ratiobound}). Thus no pointwise bound of order $n^{-1/3}$ is available for any choice of rounding. What the global analysis needs instead is that the jump sites have density of order $n^{1/3}$ per unit of the scaled variable, uniformly on short scales; this is the content of Lemma \ref{lem:hysteresis}(3)--(4). The naive rounding $\lfloor c_1n^{1/3}Y(v_j)\rfloor$ may violate this: if $c_1n^{1/3}Y$ oscillates around an integer level, its floor can jump back and forth many times in a short window. (If $Y$ has finitely many intervals of monotonicity on every compact set, the naive rounding also works, after minor changes to the arguments below.)
\end{remark}

The jump sites define a signed measure which approximates $dY$. Let
\begin{equation} \label{eqn:jumpmeasure}
\mu_n = \sum_{j \in \mathcal{J}} \beta\, \varepsilon_j\, \delta_{v_j}, \qquad \ell_n = \lambda \sum_{j=0}^{n-1} \delta_{v_j},
\end{equation}
and denote by $|\mu_n|$ the total variation measure of $\mu_n$.

\begin{lemma} \label{lem:jumpmeasure}
Assume $\delta_n \leq 1/4$.
\begin{enumerate}
    \item For every $0 \leq p \leq q$, $|\mu_n|([p,q]) \leq 2D(q-p) + 2\beta$.
    \item If $\varphi : [0,\infty) \to \R$ is Lipschitz with compact support, then $\int \varphi \, d\mu_n \to \int_0^{\infty} \varphi(v)\, Y'(v)\,dv$ as $n \to \infty$.
    \item Let $k \geq 1$ and let $F$ be a continuous function with compact support on $[0,\infty)^{k+1}$. Then
    $$\int F \, d\big(\mu_n^{\otimes k} \otimes \ell_n\big) \to \int_{[0,\infty)^{k+1}} F(v_1,\ldots,v_{k+1}) \prod_{i=1}^k Y'(v_i)\; dv_1 \cdots dv_{k+1}.$$
\end{enumerate}
\end{lemma}

\begin{proof}
(1) The set $[p,q] \cap \Z$ contains at most
$(q-p)/\lambda+1$ points. By Lemma \ref{lem:hysteresis}(4),
its jump sites have cardinality at most
\[
\beta\left[1+2\delta_n\left(\frac{q-p}{\lambda}+1\right)\right]
\leq2D(q-p)+2\beta.
\]

(2) Put $e_j=y_j-T_j$, so $|e_j|<1$. On the support of $\varphi$,
\[
\int\varphi\,d\mu_n
=\beta\sum_j(T_{j+2}-T_{j+1})\varphi(v_j)
+\beta\sum_j(e_{j+2}-e_{j+1})\varphi(v_j).
\]
Summation by parts bounds the second term by
$\beta(2\|\varphi\|_\infty+\mathrm{TV}(\varphi))$, which tends
to zero. In the first term, use
\[
\beta(T_{j+2}-T_{j+1})
=\int_{v_{j+1}}^{v_{j+2}}Y'(w)\,dw.
\]
Since $|w-v_j|\leq2\lambda$ on this interval, the Lipschitz
bound for $\varphi$ shows that the sum converges to
$\int_0^\infty\varphi(w)Y'(w)\,dw$.

(3) For products of compactly supported Lipschitz functions, the
claim follows from (2) and the Riemann-sum convergence of $\ell_n$.
Finite sums of such products approximate a compactly supported
continuous $F$ uniformly, with all supports contained in a fixed
larger box. This follows from Stone--Weierstrass and multiplication
by a product of compactly supported Lipschitz cutoffs. By (1), the
total variations of $\mu_n^{\otimes k}\otimes\ell_n$ on that box
are uniformly bounded. The approximation error therefore tends
to zero uniformly in $n$, proving the claim for $F$.
\end{proof}

\subsection{Local asymptotics}
For $\eta_1,\eta_2,\xi_1,\xi_2 \in \R$, set
\begin{align} \label{eqn:scaledvariables}
    s &= 9n - c_3 \eta_1 \, n^{2/3} \\ \nonumber
    t &= 9n -c_3 \eta_2 \, n^{2/3} \\ \nonumber
    x &= 7n -c_4\eta_1 \, n^{2/3} + c_1 \xi_1 \, n^{1/3} \\ \nonumber
    y &= 7n -c_4\eta_2 \, n^{2/3} +c_1 \xi_2 \, n^{1/3}
\end{align}

\begin{lemma} \label{lem:airylocal}
    Let $f(\zeta) = (1-\zeta)^n (1+\zeta)^{y-t}(1+\frac{\zeta}{3})^t$, where $t$ and $y$ are in \eqref{eqn:scaledvariables}.
    Suppose $\zeta = \frac{z}{c_1 n^{1/3}}$ with $|z| \leq L$. Suppose also that $|\eta_i|, |\xi_i| \leq L$ for $i=1,2$.
    Then as $n \to \infty$,
    $$ f(\zeta) = e^{-\frac{1}{3}z^3 -\eta_2 z^2+\xi_2 z + O_L(n^{-1/3})}.$$
\end{lemma}

\begin{proof}
Write
\[
\log f(\zeta)=nf_1(\zeta)-c_3\eta_2n^{2/3}f_2(\zeta)
+c_1\xi_2n^{1/3}f_3(\zeta),
\]
where Taylor expansion at zero gives
\begin{align*}
f_1(\zeta)&=\log(1-\zeta)-2\log(1+\zeta)
+9\log(1+\zeta/3)=-\tfrac89\zeta^3+O(\zeta^4),\\
f_2(\zeta)&=-\tfrac13\log(1+\zeta)+\log(1+\zeta/3)
=\tfrac19\zeta^2+O(\zeta^3),\\
f_3(\zeta)&=\log(1+\zeta)=\zeta+O(\zeta^2).
\end{align*}
Substitute $\zeta=z/(c_1n^{1/3})$ and use $c_1^3=8/3$ and
$c_3=9c_1^2$. The remainders are uniform for the bounded
parameters in the statement.
\end{proof}

\begin{lemma} \label{lem:gausslocal}
    Suppose $\zeta = \frac{z}{c_1 n^{1/3}}$ with $|z| \leq L$ and $u = c_2 n^{2/3} v$ for $0 \leq v \leq L$. Then as $n \to \infty$,
    $$ (1-\zeta^2)^{\lfloor u \rfloor} = e^{-vz^2 + O_L(n^{-1/3})}.$$
\end{lemma}

\begin{proof}
    From Taylor's theorem (with remainder), we have $1-\zeta^2 = e^{-c_1^{-2}n^{-2/3} z^2 + O_L(n^{-4/3})}$.
    Since $c_2 = c_1^2$ and $\lfloor u \rfloor = c_2n^{2/3}v + O(1)$ with $v \leq L$, the lemma follows.
\end{proof}

\begin{lemma} \label{lem:linearlocal}
    Suppose $\zeta = \frac{z}{c_1 n^{1/3}}$  and $\zeta' = \frac{z'}{c_1 n^{1/3}}$ with $|z|, |z'| \leq L$.
    Suppose $y = c_1 n^{1/3} Y$ with $|Y| \leq D$ and $y' = (c_1/c_2)n^{-1/3} Y'$ with $|Y'| \leq D$. Then
    \begin{align*}
        (1+\zeta)^y &= e^{Yz + O_{L,D} (n^{-1/3})} \\
(z+z')\frac{\left( \frac{1+\zeta}{1+\zeta'}\right)^{y'} - 1}{\zeta'^2-\zeta^2} &= -Y' + O_{L,D}(n^{-1/3}).
    \end{align*}
    In the second line the product on the left is understood by its
    continuous extension at $z'=z$ and $z'=-z$. Away from $z+z'=0$,
    division by $z+z'$ gives the corresponding estimate for the quotient.
\end{lemma}

\begin{proof}
Put $\beta=(c_1n^{1/3})^{-1}$, so that $y=Y/\beta$ and
$y'=\beta Y'$. Taylor's theorem gives
$y\log(1+\beta z)=Yz+O_{L,D}(\beta)$, proving the first estimate.
For the second, put
$a=\beta Y'[\log(1+\beta z)-\log(1+\beta z')]$. Uniformly on
the bounded sets in the statement,
\[
a=\beta^2Y'(z-z')\bigl(1+O_L(\beta)\bigr),\qquad
e^a-1=a\bigl(1+O_{L,D}(\beta^2)\bigr).
\]
Since $\zeta'^2-\zeta^2=\beta^2(z'-z)(z'+z)$, cancellation
gives the claimed uniform estimate, including its continuous extension.
\end{proof}

\subsection{Global asymptotics}
Let $\gamma_1(d,\sigma)$ and $\gamma_{-1}(d,\sigma)$ denote the following circular contours:
\begin{align} \label{eqn:gamma1}
    \gamma_1(d, \sigma) &= 1 - (1- \frac{d}{c_1 n^{1/3}})e^{\mathbf{i}\sigma/c_1n^{1/3}} \quad |\sigma| \leq \pi c_1 n^{1/3}\\ \nonumber
    \gamma_{-1}(d,\sigma) &= -1 + (1- \frac{d}{c_1 n^{1/3}})e^{\mathbf{i}\sigma/c_1n^{1/3}} \quad |\sigma| \leq \pi c_1 n^{1/3}
\end{align}
We stipulate that $0 < d < c_1n^{1/3}$. So $\gamma_1(d,\sigma)$ is a circle centered at $1$ of radius $1 - \frac{d}{c_1n^{1/3}}$ and
$\gamma_{-1}(d, \sigma)$ is a circle around $-1$ with the same radius.

\begin{lemma} \label{lem:airydecay}
    Let the numbers $x,s,y,t$ be given by \eqref{eqn:scaledvariables}, with $|\eta_1|, |\eta_2| \leq L$ and $\xi_1, \xi_2 \geq a$. Let $D \geq 1$ and $0 \leq u \leq n^{1/3}/c_2$, and let $Y(u)$ be a real number with $|Y(u)| \leq Du + 1$. Define
    \begin{align*}
        F_n(\zeta) &= (1-\zeta)^{-n} (1+\zeta)^{s-x} (1+\tfrac{\zeta}{3})^{-s} (1-\zeta^2)^{c_2 n^{2/3}u} (1+\zeta)^{c_1 n^{1/3} Y(u)},\\
        G_n(\omega) &= (1-\omega)^n (1+\omega)^{y-t} (1 + \tfrac{\omega}{3})^{t}(1-\omega^2)^{-c_2 n^{2/3}u}(1+\omega)^{-c_1 n^{1/3} Y(u)},
    \end{align*}
    and choose the radii
    \begin{equation} \label{eqn:dchoice}
        d_+(u) = \tfrac54\, u + K, \quad K = 37 + 10L + 4D, \qquad\qquad d_- = 1 + c_1 + \tfrac{32}{3}L .
    \end{equation}
    Let $\kappa = (2\pi^2c_1^2)^{-1}$. There are an integer $n_0$ and a constant $C$, both depending only on $a$, $D$ and $L$, such that the following hold for all $n \geq n_0$, all $u \in [0, n^{1/3}/c_2]$ and all $|\sigma| \leq \pi c_1 n^{1/3}$.
    \begin{align} \label{eqn:Fbound}
        |F_n(\gamma_1(d_+(u),\sigma))| & \leq e^{- \kappa \sigma^2} \cdot e^{-\frac{2}{3}u^3 + C(1+u^2)} \cdot e^{-\xi_1}, \\ \label{eqn:Gbound}
        |G_n(\gamma_{-1}(d_-,\sigma))| & \leq e^{- \kappa \sigma^2} \cdot e^{C(1+u)} \cdot e^{-\xi_2}.
    \end{align}
    Moreover, $d_+(u)\beta \leq \frac12$ and $d_-\beta \leq \frac12$, where $\beta = (c_1n^{1/3})^{-1}$.
\end{lemma}

\begin{proof}
    Throughout, $\beta = (c_1 n^{1/3})^{-1}$. We use repeatedly that
\[
    \begin{gathered}
    c_2n^{2/3}\beta^2=1,\qquad n\beta^3=c_1^{-3}=\tfrac38,
    \qquad n\beta=c_1^{-1}n^{2/3},\\
    c_2un^{2/3}=c_1^3n(u\beta)=\tfrac83nx,
    \qquad x:=u\beta\in[0,\tfrac38].
    \end{gathered}
    \]
    For real $\alpha$ we use the derivative formulas
    \begin{equation} \label{eqn:derivative}
\begin{aligned}
    \frac{d}{d\sigma}\log|1-\alpha e^{\mathbf i\beta\sigma}|
    &=\frac{\alpha\beta\sin(\beta\sigma)}{|1-\alpha e^{\mathbf i\beta\sigma}|^2}
    =\frac{\alpha\beta\sin(\beta\sigma)}{(1-\alpha)^2+4\alpha\sin^2(\beta\sigma/2)},\\
    \frac{d}{d\sigma}\log|1+\alpha e^{\mathbf i\beta\sigma}|
    &=-\frac{\alpha\beta\sin(\beta\sigma)}{|1+\alpha e^{\mathbf i\beta\sigma}|^2}.
    \end{aligned}
    \end{equation}
    We also need four elementary functions on $[0,\frac12]$, together with their derivatives, which are checked by direct differentiation:
    \begin{align}
        g(t) &= 2\log(1+t) - 9\log(1+\tfrac t3) - \log(1-t), & g'(t) &= \frac{8t^2}{(1-t)(1+t)(3+t)}, \label{eqn:gprime}\\
        h(t) &= \log(1+t) - 2\log(1-t) + 9\log(1-\tfrac t3), & h'(t) &= \frac{8t^2}{(1-t)(1+t)(3-t)}, \label{eqn:hprime}\\
        k(t) &= 9\log(1+\tfrac t3) - 3\log(1+t), & k'(t) &= \frac{2t}{(1+t)(1+\frac t3)}, \nonumber\\
        m(t) &= 3\log(1-t) - 9\log(1-\tfrac t3), & m'(t) &= -\frac{2t}{(1-t)(1-\frac t3)}. \nonumber
    \end{align}
    All four functions vanish at $t = 0$. On $[0,\frac12]$ the derivatives give
    \begin{equation} \label{eqn:elembounds}
        0 \leq h(t) \leq \tfrac{64}{45}t^3, \qquad 0 \leq k(t) \leq t^2, \qquad |m(t)| \leq \tfrac{12}{5}t^2 .
    \end{equation}
    For $h$ we used $(1-t^2)(3-t) \geq \frac34\cdot\frac52$; for $m$ we used $(1-t)(1-\frac t3) \geq \frac12\cdot\frac56$.

    \emph{The radii.} Since $x \leq \frac38$, we have $d_+(u)\beta = \frac54x + K\beta \leq \frac{15}{32} + K\beta$ and $d_-\beta = (1+c_1+\frac{32}{3}L)\beta$. Both are at most $\frac12$ once $n \geq n_0(D,L)$.

    \medskip
    \noindent\textbf{Part 1: the bound for $F_n$.} Let $\zeta = \gamma_1(d,\sigma) = 1 - \rho e^{\mathbf{i}\theta}$, with $d = d_+(u)$, $\rho = 1-\varepsilon$, $\varepsilon = d\beta \in (0,\frac12]$ and $\theta = \beta\sigma$. Then
    $$|1-\zeta| = \rho, \qquad |1+\zeta| = 2|1-\alpha_1e^{\mathbf{i}\theta}|, \qquad |1+\tfrac\zeta3| = \tfrac43|1-\alpha_2e^{\mathbf{i}\theta}|, \qquad \alpha_1 = \tfrac\rho2,\; \alpha_2 = \tfrac\rho4.$$
    Write $Y = Y(u)$. Then $\log|F_n(\zeta)| = A\log|1+\zeta| + B\log|1+\frac\zeta3| + E\log|1-\zeta|$, where
    \begin{align*}
        A &= 2n - 3c_1^2\eta_1 n^{2/3} + c_2 u n^{2/3} - c_1(\xi_1 - Y)n^{1/3}, \\
        B &= -9n + 9c_1^2 \eta_1 n^{2/3}, \\
        E &= -n + c_2 u n^{2/3}.
    \end{align*}
    (We used $s - x = 2n + (c_4 - c_3)\eta_1n^{2/3} - c_1\xi_1n^{1/3}$ and $c_3 - c_4 = 3c_1^2$.) Let $f(\sigma) = \log|F_n(\zeta(\sigma))|$. Then $f$ is even, so we may assume $0 \leq \sigma \leq \pi c_1n^{1/3}$, that is, $0 \leq \theta \leq \pi$.

    \emph{Step 1a: decay in $\sigma$.} By \eqref{eqn:derivative}, with $\mathcal{D}_i = |1-\alpha_ie^{\mathbf{i}\theta}|^2 = (1-\alpha_i)^2 + 4\alpha_i\sin^2(\theta/2)$,
    $$ f'(\sigma) = \beta\sin\theta\cdot\frac{N_0 + 4\alpha_1\alpha_2(A+B)\sin^2(\theta/2)}{\mathcal{D}_1\mathcal{D}_2}, \qquad N_0 = A\,p_1(\rho) + B\,p_2(\rho),$$
    where $p_1(\rho) = \alpha_1(1-\alpha_2)^2 = \frac{\rho(4-\rho)^2}{32}$ and $p_2(\rho) = \alpha_2(1-\alpha_1)^2 = \frac{\rho(2-\rho)^2}{16}$.

    First, $A + B < 0$. Indeed, $c_2un^{2/3} \leq n$ and $|Y| \leq Dn^{1/3}/c_2 + 1$, so
    $$A + B = -7n + 6c_1^2\eta_1n^{2/3} + c_2un^{2/3} - c_1(\xi_1-Y)n^{1/3} \leq -6n + O_{a,D,L}(n^{2/3}) < 0$$
    for $n \geq n_0$.

    Next, we compute $N_0$ exactly. One checks that $2p_1 - 9p_2 = -\frac{\rho}{4}(1-\rho)(5-2\rho)$. With $\rho = 1-\varepsilon$ and $c_2un^{2/3} = \frac83 nx$, this gives
    \begin{equation} \label{eqn:N0exact}
        N_0 = -\frac{n(1-\varepsilon)}{12}\Big[3\varepsilon(3+2\varepsilon) - x(3+\varepsilon)^2\Big] + c_1^2\eta_1n^{2/3}\,q(\rho) - c_1(\xi_1 - Y)n^{1/3}\,p_1(\rho),
    \end{equation}
    where $q = 9p_2 - 3p_1 = \frac{3\rho}{4} - \frac{3\rho^2}{2} + \frac{15\rho^3}{32}$. We bound the three terms in turn.
    \begin{itemize}
        \item \emph{First term.} Since $d \geq \frac54 u$, we have $x \leq \frac45\varepsilon$, and so
        $$3\varepsilon(3+2\varepsilon) - x(3+\varepsilon)^2 \geq \varepsilon\big(9 + 6\varepsilon - \tfrac45(3+\varepsilon)^2\big) = \tfrac{\varepsilon}{5}(9 + 6\varepsilon - 4\varepsilon^2) \geq \tfrac95\varepsilon .$$
        With $1-\varepsilon \geq \frac12$, the first term is at most $-\frac{3}{40}n\varepsilon = -\frac{3}{40c_1}\,d\,n^{2/3}$.
        \item \emph{Second term.} The function $q$ is decreasing on $[\frac12,1]$, with $q(1) = -\frac{9}{32}$ and $q(\frac12) = \frac{15}{256}$. So $|q| \leq \frac9{32}$, and the second term is at most $\frac{9}{32}c_1^2Ln^{2/3}$.
        \item \emph{Third term.} We have $0 < p_1 \leq \frac9{32}$, $-\xi_1 \leq |a|$ and $c_1|Y|n^{1/3} \leq c_1(Dn^{1/3}/c_2 + 1)n^{1/3} = \frac{D}{c_1}n^{2/3} + c_1n^{1/3}$. So the third term is at most $\frac{9}{32}\big(\frac{D}{c_1}n^{2/3} + c_1(|a|+1)n^{1/3}\big)$.
    \end{itemize}
    Hence, since $d \geq K$,
    $$N_0 \leq n^{2/3}\Big[-\frac{3K}{40c_1} + \frac{9}{32}\Big(c_1^2L + \frac{D}{c_1}\Big) + \frac{9c_1(|a|+1)}{32\,n^{1/3}}\Big].$$
    Now $\frac{3}{40c_1}\cdot 37 > 2$, $\frac{3}{40c_1}\cdot 10L = \frac{9}{32}c_1^2L$ (because $c_1^3 = \frac83$), and $\frac{3}{40c_1}\cdot 4D \geq \frac{9}{32}\frac{D}{c_1}$. Therefore $N_0 \leq -n^{2/3}$ for $n \geq n_0(a)$.

    Since $A+B<0$, $\sin\theta \geq 0$, $\mathcal{D}_1 \leq (1+\alpha_1)^2 \leq \frac94$ and $\mathcal{D}_2 \leq (1+\alpha_2)^2 \leq \frac{25}{16}$, we get
    $$f'(\sigma) \leq -\frac{64}{225}\, n^{2/3}\beta\sin(\beta\sigma).$$
    Integrating from $0$ to $\sigma$, and using $\sin t \geq \frac{2}{\pi}t$ for $0 \leq t \leq \frac\pi2$,
    $$ f(\sigma) - f(0) \leq -\frac{128}{225}\,n^{2/3}\sin^2(\tfrac{\beta\sigma}{2}) \leq -\frac{128}{225\pi^2}\,n^{2/3}\beta^2\sigma^2 = -\frac{128}{225\pi^2c_1^2}\,\sigma^2 \leq -\kappa\sigma^2 .$$

    \emph{Step 1b: the value at $\sigma = 0$.} Here $\zeta = \varepsilon \in (0,\frac12]$ is real. Grouping the terms of $A$, $B$ and $E$ according to their dependence on $n$, $u$, $\eta_1$ and $\xi_1 - Y$ gives the exact formula
    $$ f(0) = n\,\Phi(\varepsilon) + c_1^2\eta_1 n^{2/3} k(\varepsilon) - c_1(\xi_1 - Y)n^{1/3}\log(1+\varepsilon), \qquad \Phi(t) := g(t) + \tfrac83\, x\log(1-t^2).$$
    By \eqref{eqn:gprime},
    \begin{equation} \label{eqn:Phiprime}
        \Phi'(t) = \frac{8t}{1-t^2}\Big(\frac{t}{3+t} - \frac{2x}{3}\Big) \leq \frac{32}{9}t^2 - \frac{16}{3}xt, \qquad 0 \leq t \leq \tfrac12 ,
    \end{equation}
    because $1 \leq (1-t^2)^{-1} \leq \frac43$ and $\frac{t}{3+t} \leq \frac t3$. Since $\Phi(0) = 0$, it follows that $\Phi(\varepsilon) \leq \frac{32}{27}\varepsilon^3 - \frac83 x\varepsilon^2$. Since $n\varepsilon^3 = \frac38 d^3$ and $nx\varepsilon^2 = \frac38 ud^2$,
    $$ n\Phi(\varepsilon) \leq \tfrac49 d^3 - ud^2 = \tfrac49 d^2 (K - u).$$
Since $d=\frac54u+K$, expanding this cubic expression gives
    \[
    n\Phi(\varepsilon)
    \leq-\frac{25}{36}u^3-\frac{5}{12}Ku^2
    +\frac23K^2u+\frac49K^3
    \leq-\frac23u^3+C_K(1+u^2).
    \]
    The other terms have at most quadratic growth in $u$, apart
    from the required decay in $\xi_1$. Indeed,
    \[
    c_1^2\eta_1n^{2/3}k(\varepsilon)\leq Ld^2,
    \qquad c_1Yn^{1/3}\log(1+\varepsilon)\leq(Du+1)d.
    \]
    For the $\xi_1$ term, use $\frac23\varepsilon\leq
    \log(1+\varepsilon)\leq\varepsilon$ and $d\geq\frac32$.
    If $\xi_1\geq0$ this term is at most $-\xi_1$; if
    $a\leq\xi_1<0$ it is at most $-\xi_1+|a|d$.

    Adding up, and using $u \leq 1 + u^2$, we get $f(0) \leq -\frac23 u^3 + C(1+u^2) - \xi_1$, with $C$ depending only on $a$, $D$ and $L$. Together with Step 1a this proves \eqref{eqn:Fbound}.

    \medskip
    \noindent\textbf{Part 2: the bound for $G_n$.} Let $\omega = \gamma_{-1}(d_-,\sigma) = -1 + \rho e^{\mathbf{i}\theta}$, with $\rho = 1-\varepsilon$, $\varepsilon = d_-\beta \in (0,\frac12]$ and $\theta = \beta\sigma$. Then
    $$|1+\omega| = \rho, \qquad |1-\omega| = 2|1 - \tfrac\rho2 e^{\mathbf{i}\theta}|, \qquad |1+\tfrac\omega3| = \tfrac23|1 + \tfrac\rho2 e^{\mathbf{i}\theta}|, \qquad |1-\omega^2| = \rho\,|1-\omega|.$$
    So, with $A' = n - c_2un^{2/3} \geq 0$,
    $$ \log|G_n(\omega)| = A'\log|1 - \tfrac\rho2 e^{\mathbf{i}\theta}| + t\log|1 + \tfrac\rho2 e^{\mathbf{i}\theta}| + (\text{terms independent of } \sigma).$$
    In particular, $\xi_2$ and $Y$ enter only through the $\sigma$-independent factor $|1+\omega|^{y-t-c_2un^{2/3} - c_1n^{1/3}Y}$. Let $\tilde g(\sigma) = \log|G_n(\omega(\sigma))|$, which is even. Assume $0 \leq \theta \leq \pi$.

    \emph{Step 2a: decay in $\sigma$.} Put $P = 1 + \frac{\rho^2}{4}$ and $Q = \rho\cos\theta$, so that $|1 \mp \frac\rho2 e^{\mathbf{i}\theta}|^2 = P \mp Q$. Then
    $$ \tilde g'(\sigma) = \frac{\rho}{2}\,\beta\sin\theta\cdot\frac{N_G}{(P-Q)(P+Q)}, \qquad N_G = A'(P+Q) - t(P-Q).$$
    Since $t = 9n - c_3\eta_2n^{2/3}$,
    $$ N_G = n(10Q - 8P) - c_2un^{2/3}(P+Q) + c_3\eta_2n^{2/3}(P-Q).$$
    We bound the three terms:
    \begin{itemize}
        \item $10Q - 8P = -2(1-\rho)(4-\rho) - 10\rho(1-\cos\theta) \leq -6\varepsilon$;
        \item $P + Q = |1+\frac\rho2e^{\mathbf{i}\theta}|^2 \geq 0$, so the $u$-term is $\leq 0$ (it helps);
        \item $0 \leq P - Q \leq (1+\frac\rho2)^2 \leq \frac94$.
    \end{itemize}
    Hence, with $c_3 = 9c_1^2$,
    $$N_G \leq -6n\varepsilon + \tfrac{81}{4}c_1^2Ln^{2/3} = n^{2/3}\Big(-\frac{6d_-}{c_1} + \frac{81}{4}c_1^2L\Big) \leq -6n^{2/3},$$
    because $\frac{6d_-}{c_1} \geq 6 + \frac{64}{c_1}L$ and $\frac{64}{c_1} \geq \frac{81}{4}c_1^2$. Since $\rho \geq \frac12$ and $(P-Q)(P+Q) \leq (1+\frac\rho2)^4 \leq \frac{81}{16}$,
    $$\tilde g'(\sigma) \leq -\tfrac{8}{27}\,n^{2/3}\beta\sin(\beta\sigma).$$
    Integrating as in Step 1a gives $\tilde g(\sigma) - \tilde g(0) \leq -\frac{16}{27\pi^2c_1^2}\sigma^2 \leq -\kappa\sigma^2$.

    \emph{Step 2b: the value at $\sigma = 0$.} Here $\omega = -\varepsilon$ and $G_n(-\varepsilon) > 0$. Using $y - t = -2n + 3c_1^2\eta_2n^{2/3} + c_1\xi_2n^{1/3}$, one finds the exact formula
    $$ \tilde g(0) = n\,h(\varepsilon) + c_1^2\eta_2n^{2/3}m(\varepsilon) + c_1\xi_2n^{1/3}\log(1-\varepsilon) - c_2un^{2/3}\log(1-\varepsilon^2) - c_1Yn^{1/3}\log(1-\varepsilon).$$
By \eqref{eqn:elembounds}, $-\log(1-\varepsilon)\leq2\varepsilon$
    and $-\log(1-\varepsilon^2)\leq\frac43\varepsilon^2$, this gives
    \[
    \tilde g(0)\leq\frac{8}{15}d_-^3+\frac{12}{5}Ld_-^2
    -\xi_2+2|a|d_-+\frac43ud_-^2+2(Du+1)d_-.
    \]
    Here the $\xi_2$ term uses $d_-\geq1$ and $\xi_2\geq a$,
    just as in Step 1b. Since $d_-$ depends only on $L$,
    $\tilde g(0)\leq C(1+u)-\xi_2$. Together with Step 2a,
    this proves \eqref{eqn:Gbound}.

\end{proof}

\begin{lemma} \label{lem:gaussdecay}
    Define the function
    $$ H_n(\zeta) = (1-\zeta^2)^{-c_2 n^{2/3}a}(1+\zeta)^{c_1 n^{1/3}b},$$
    where $a \geq (c_2 n^{2/3})^{-1}$ and $|b| \leq D a$. Suppose $\zeta \in \gamma_1(d, \sigma)$ with $d = \delta/\sqrt{a}$ and $0 <\delta \leq 3/4$.
    There is an integer $n_0 = n_0(D)$ such that for all $n \geq n_0$, all such $a$ and $b$, and all $|\sigma| \leq \pi c_1 n^{1/3}$,
    $$|H_n(\zeta(\sigma))| \leq e^{2}\, e^{- \frac{a\sigma^2}{32 \pi^2} + D\delta \sqrt{a}}.$$
\end{lemma}

\begin{proof}
    As before, $\beta = (c_1n^{1/3})^{-1}$. The hypothesis $a \geq (c_2n^{2/3})^{-1} = \beta^2$ gives $\varepsilon := d\beta = \delta\beta/\sqrt a \leq \delta \leq \frac34$. Write $\zeta = 1 - \rho e^{\mathbf{i}\theta}$ with $\rho = 1-\varepsilon \in [\frac14,1)$ and $\theta = \beta\sigma$. Then $|1-\zeta| = \rho$ and $|1+\zeta| = 2|1-\alpha e^{\mathbf{i}\theta}|$ with $\alpha = \frac\rho2$. Hence
    $$ h(\sigma) := \log|H_n(\zeta(\sigma))| = \big(c_1n^{1/3}b - c_2n^{2/3}a\big)\log|1-\alpha e^{\mathbf{i}\theta}| + (\text{terms independent of } \sigma).$$
    The function $h$ is even, so we may assume $0 \leq \theta \leq \pi$.

    \emph{Decay in $\sigma$.} By \eqref{eqn:derivative} and $c_2 = c_1^2$,
    $$ h'(\sigma) = \frac{\sin\theta}{|1-\alpha e^{\mathbf{i}\theta}|^2}\cdot \alpha\beta\big(c_1n^{1/3}b - c_1^2n^{2/3}a\big) = -\frac{\sin\theta}{|1-\alpha e^{\mathbf{i}\theta}|^2}\cdot\frac{(1-\varepsilon)\,c_1n^{1/3}a}{2}\Big(1 - \frac{b}{c_1n^{1/3}a}\Big).$$
    Since $|b| \leq Da$, we have $\frac{b}{c_1n^{1/3}a} \leq \frac{D}{c_1n^{1/3}} \leq \frac12$ for $n \geq n_0(D)$. Moreover $1-\varepsilon \geq \frac14$ and $|1-\alpha e^{\mathbf{i}\theta}|^2 \leq (1+\alpha)^2 \leq \frac94$. So
    $$h'(\sigma) \leq -\frac{c_1n^{1/3}a}{36}\sin(\beta\sigma) \leq -\frac{a}{64\beta}\sin(\beta\sigma).$$
    Integrating, and using $\sin t \geq \frac2\pi t$ on $[0,\frac\pi2]$,
    $$ h(\sigma) - h(0) \leq -\frac{a}{32\beta^2}\sin^2(\tfrac{\beta\sigma}{2}) \leq -\frac{a\sigma^2}{32\pi^2}.$$

    \emph{The value at $\sigma = 0$.} Here $\zeta = \varepsilon \in (0,\frac34]$, and exactly
    $$ h(0) = -c_2n^{2/3}a\log(1-\varepsilon^2) + c_1n^{1/3}b\log(1+\varepsilon).$$
    Since $c_2n^{2/3}a\varepsilon^2 = \delta^2$ and $-\log(1-\varepsilon^2) \leq \frac{\varepsilon^2}{1-\varepsilon^2} \leq \frac{16}{7}\varepsilon^2$, the first term is at most $\frac{16}{7}\delta^2 \leq \frac97$. Since $c_1n^{1/3}\varepsilon = d = \delta/\sqrt a$ and $\log(1+\varepsilon) \leq \varepsilon$, the second term is at most $|b|\,\delta/\sqrt{a} \leq D\delta\sqrt a$. Hence $h(0) \leq 2 + D\delta\sqrt a$, and the lemma follows. No Taylor expansion was used, so the bound is uniform in $a \geq (c_2n^{2/3})^{-1}$, even though $\varepsilon$ is not small when $a$ is of order $n^{-2/3}$.
\end{proof}

\begin{lemma} \label{lem:ratiobound}
    Recall the notation of Section \ref{sec:rounding}.
    \begin{enumerate}
    \item (Jump representation) Let $0 \leq j \leq n-2$, and let $\zeta, \zeta'$ satisfy $1+\zeta \neq 0$, $1+\zeta' \neq 0$ and $\zeta' \neq \pm \zeta$. Put $r = \frac{1+\zeta}{1+\zeta'}$. Then
    $$ \frac{r^{y_{j+2}} - r^{y_{j+1}}}{\zeta'^2-\zeta^2} = \begin{cases} 0 & j \notin \mathcal{J}, \\[2pt] -\varepsilon_j \, \dfrac{r^{m_j}}{(1+\zeta')(\zeta'+\zeta)} & j \in \mathcal{J}. \end{cases}$$
    \item Let $\zeta \in \gamma_1(d,\sigma)$ with $d\beta \leq 1/2$. Then $1 \leq |1+\zeta| \leq 3$, $|\zeta - 1| \geq 1/2$, $\Re(\zeta) \geq \beta d$ and $|\zeta| \leq \beta(d+|\sigma|)$.
    \item Let $\zeta \in \gamma_1(d,\sigma)$ and $\zeta' \in \gamma_1(d',\sigma')$ with $d\beta, d'\beta \leq 1/2$. Then
    $$ \Big|\frac{\zeta}{\zeta+\zeta'}\Big| \leq 1 + \frac{|\sigma|}{d}.$$
    \item Let $\omega \in \gamma_{-1}(d,\sigma)$ with $d\beta \leq 1/2$. Then $1/2 \leq |1+\omega| \leq 1$ and $|1-\omega| \geq 1$.
    \end{enumerate}
\end{lemma}

\begin{proof}
(1) For a jump site, both possible signs are covered by
\[
r^{y_{j+2}}-r^{y_{j+1}}=\varepsilon_j r^{m_j}(r-1).
\]
Substitute $r-1=(\zeta-\zeta')/(1+\zeta')$ and cancel
$\zeta-\zeta'$. Off the jump sites the numerator is zero.

(2) Write $\zeta=1-\rho e^{\mathbf i\theta}$, with
$\rho=1-d\beta\in[1/2,1)$ and $\theta=\beta\sigma$.
Then $2-\rho\leq|1+\zeta|\leq2+\rho$,
$|\zeta-1|=\rho$, and $\Re\zeta\geq1-\rho=\beta d$.
Also $|\zeta-\beta d|=\rho|1-e^{\mathbf i\theta}|
\leq\beta|\sigma|$.

(3) Both real parts are positive, so
$|\zeta+\zeta'|\geq\Re\zeta+\Re\zeta'\geq\beta d$.
Combine this with (2).

(4) For $\omega=-1+\rho e^{\mathbf i\theta}$,
$|1+\omega|=\rho\in[1/2,1)$ and $|1-\omega|\geq2-\rho\geq1$.
\end{proof}

Part (1) of Lemma \ref{lem:ratiobound} shows that, in the kernel $J_k$ of Theorem \ref{thm:BLPkernelformula}, the indices $\lfloor u_1 \rfloor, \ldots, \lfloor u_k \rfloor$ effectively range over jump sites only. Each jump site carries a factor of order $1/|\zeta_i + \zeta_{i-1}|$, the discrete counterpart of $h_0'(u_i)/(z_i+z_{i-1})$. The sums over jump sites are compared with integrals by the next lemma, which relies on the separation property in Lemma \ref{lem:hysteresis}(3).

The gaps between ordered variables enter all our estimates through
inverse square roots. The following elementary integrals are used
repeatedly, here and in Sections \ref{sec:operatorformalism} and
\ref{sec:MQRbridge}.

\begin{lemma}[Gap integrals]\label{lem:gapintegral}
Let $k\geq1$ and $\alpha_1,\ldots,\alpha_k>0$, and put
$|\alpha|=\alpha_1+\cdots+\alpha_k$. For every measurable
$f:(0,\infty)\to[0,\infty]$,
\begin{equation}\label{eqn:dirichlet}
\int_{(0,\infty)^k}f(g_1+\cdots+g_k)\prod_{i=1}^kg_i^{\alpha_i-1}\,dg
=\frac{\prod_i\Gamma(\alpha_i)}{\Gamma(|\alpha|)}
\int_0^\infty f(T)\,T^{|\alpha|-1}\,dT.
\end{equation}
In particular, with $r_0=u$,
\begin{equation}\label{eqn:gapsimplex}
\int_{u<r_1<\cdots<r_k<b}\prod_{i=1}^k(r_i-r_{i-1})^{-1/2}\,dr
=\frac{\pi^{k/2}(b-u)^{k/2}}{\Gamma(1+k/2)},\qquad u<b.
\end{equation}
Moreover, for $c,\alpha>0$,
\begin{equation}\label{eqn:gammacube}
\int_0^\infty T^{\alpha-1}e^{-cT^3}\,dT=\tfrac13c^{-\alpha/3}\Gamma(\alpha/3).
\end{equation}
\end{lemma}

\begin{proof}
Both sides of \eqref{eqn:dirichlet} are integrals of $f$ against a
measure on $(0,\infty)$. For $f(T)=e^{-\lambda T}$, $\lambda>0$, both
sides equal $\prod_i\Gamma(\alpha_i)\,\lambda^{-|\alpha|}$, so the two
measures have the same Laplace transform and coincide. For
\eqref{eqn:gapsimplex}, the gaps $r_i-r_{i-1}$ have sum $r_k-u<b-u$.
Apply \eqref{eqn:dirichlet} with all $\alpha_i=\frac12$ and
$f(T)=\mathbf 1_{\{T<b-u\}}$, and use
$\Gamma(\frac12)=\sqrt\pi$ and $\frac k2\Gamma(\frac k2)=\Gamma(1+\frac k2)$. Finally, \eqref{eqn:gammacube} follows
from the substitution $s=cT^3$.
\end{proof}

\begin{lemma} \label{lem:fattening}
Assume $\delta_n \leq 1/4$ and $\sigma_n \leq 1$. There are absolute constants $C_0, C_1$ such that the following holds for every $k \geq 1$ and every Borel set $A \subset \R^k$:
\begin{align*}
& \sum_{\substack{j_1 > \cdots > j_k \\ j_i \in \mathcal{J},\, (v_{j_1},\ldots,v_{j_k}) \in A}} \beta^k \, e^{-\frac{2}{5}v_{j_1}^3} \prod_{i=1}^{k-1} (v_{j_i}-v_{j_{i+1}})^{-1/2}
\leq \\
& \quad C_0 (C_1 D)^k \int_{A^{+}} \mathbf{1}_{\{w_1 > \cdots > w_k > 0\}} \, e^{-\frac{1}{3}w_1^3} \prod_{i=1}^{k-1} (w_i - w_{i+1})^{-1/2}\, dw,
\end{align*}
where $A^{+} = A + [0,\sigma_n/2)^k$. In particular, taking $A = \R^k$,
$$ \sum_{\substack{j_1 > \cdots > j_k \\ j_i \in \mathcal{J}}} \beta^k \, e^{-\frac{2}{5}v_{j_1}^3} \prod_{i=1}^{k-1} (v_{j_i}-v_{j_{i+1}})^{-1/2} \leq C_0\, (\sqrt{\pi}\, C_1 D)^k\, \frac{\Gamma(\frac{k+1}{6})}{\Gamma(\frac{k+1}{2})}.$$
\end{lemma}

\begin{proof}
For $j \in \mathcal{J}$ let $I_j = [v_j, v_j + \sigma_n/2)$. By Lemma \ref{lem:hysteresis}(3) these cells are disjoint. Let $w_i \in I_{j_i}$. For $i<k$ we have $v_{j_i} - v_{j_{i+1}} \geq \sigma_n$. Hence
$$\tfrac12 (v_{j_i}-v_{j_{i+1}}) < w_i - w_{i+1} < \tfrac32 (v_{j_i}-v_{j_{i+1}}).$$
Thus $w_1 > \cdots > w_k > 0$ and $(v_{j_i}-v_{j_{i+1}})^{-1/2} \leq (3/2)^{1/2}(w_i-w_{i+1})^{-1/2}$. Also $v_{j_1} \geq w_1 - 1/2$, and $\frac25 v^3 - \frac13 (v+\frac12)^3$ is bounded below for $v \geq 0$. Hence $e^{-\frac25 v_{j_1}^3} \leq C_0 e^{-\frac13 w_1^3}$.

Each summand is therefore at most
$$C_0 (3/2)^{k/2} (2/\sigma_n)^k \beta^k \int_{I_{j_1}\times\cdots\times I_{j_k}} e^{-\frac13 w_1^3}\prod_{i<k}(w_i-w_{i+1})^{-1/2}\,dw.$$
Since $2\beta/\sigma_n = 4D$ and the cells are disjoint and contained in $A^+$, the first inequality follows with $C_1 = 4\cdot 3^{1/6}(3/2)^{1/2}$.

For the second inequality, use the gaps $w_1-w_2,\ldots,w_{k-1}-w_k$, with exponents $\frac12$, and $w_k$, with exponent $1$; their sum is $w_1$. By \eqref{eqn:dirichlet}, the integral equals
$$\frac{\Gamma(\frac12)^{k-1}}{\Gamma(\frac{k+1}{2})}\int_0^\infty w^{(k-1)/2}e^{-w^3/3}\,dw = \frac{\pi^{(k-1)/2}}{\Gamma(\frac{k+1}{2})}\,3^{\frac{k+1}{6}-1}\,\Gamma(\tfrac{k+1}{6}),$$
where the last step is \eqref{eqn:gammacube}. Since $\pi^{(k-1)/2}3^{\frac{k+1}{6}-1} \leq (\sqrt{\pi}\,3^{1/6})^k$, the claim follows with the stated constants.
\end{proof}

\begin{proposition} \label{prop:globaldecay}
    Let the initial condition be as in Section \ref{sec:rounding}, and suppose $x,s,y,t$ are given by \eqref{eqn:scaledvariables}. Assume $\xi_1,\xi_2 \geq a$ and $|\eta_1|, |\eta_2| \leq L$, and let $D$ be as above.
    There are a constant $C$ and an integer $n_0$, depending on $a$, $D$ and $L$, such that for all $n \geq n_0$ and all $k \geq 0$,
    \begin{equation} \label{eqn:Jkglobal}
    c_1 n^{1/3} | J_k(\lfloor x \rfloor , \lfloor s \rfloor ; \lfloor y \rfloor, \lfloor t \rfloor)| \leq C^{k+1}\, \frac{\Gamma(\frac{k+1}{6})}{\Gamma(\frac{k+1}{2})}\, e^{-(\xi_1+\xi_2)}.
    \end{equation}
    The right-hand side is summable over $k$. Consequently,
    $$ c_1 n^{1/3} \cdot | J(\lfloor x \rfloor , \lfloor s \rfloor ; \lfloor y \rfloor, \lfloor t \rfloor)| \leq C' e^{-(\xi_1+\xi_2)}.$$
\end{proposition}

\begin{proof}
    For ease of notation we ignore the rounding of the parameters $x,s,y,t$; this only affects the constants. The rounding of the initial condition, however, is taken into account exactly. We use the notation \eqref{eqn:latticenotation} and put $\tilde Y(u) = Y(u+\lambda)$, so that $T_{j+1} = c_1n^{1/3}\tilde Y(v_j)$.

    \emph{Step 1: reduction to a sum over jump sites.}
    The integrand in \eqref{eqn:JkBLP} depends on the $u$-variables only through their integer parts. Hence
    $$ J_k(x,s;y,t) = \sum_{n-2 \geq j_1 > \cdots > j_k \geq j_{k+1} \geq 0} I_k(j_1,\ldots,j_{k+1}) \quad (k \geq 1), \qquad J_0(x,s;y,t) = \sum_{j_1=0}^{n-1} I_0(j_1),$$
    where $I_k$ is the $(k+2)$-fold contour integral in \eqref{eqn:JkBLP} with $\lfloor u_i \rfloor$ replaced by $j_i$.
    Apply Lemma \ref{lem:ratiobound}(1) with $(\zeta,\zeta') = (\zeta_{i-1},\zeta_i)$ for $1 \leq i \leq k$; this is an identity of meromorphic functions, the singularity of the left-hand side at $\zeta_i = \zeta_{i-1}$ being removable. It shows that $I_k = 0$ unless $j_1,\ldots,j_k \in \mathcal{J}$, and that in this case
    \begin{equation} \label{eqn:Ikjump}
    I_k(j_1,\ldots,j_{k+1}) = \Big(\prod_{i=1}^k (-\varepsilon_{j_i})\Big)\, \tilde I_k(j_1,\ldots,j_{k+1}).
    \end{equation}
    Here $\tilde I_k$ is the same contour integral with the $i$-th factor of the product over $i$ replaced by $r_i^{m_{j_i}}/((1+\zeta_i)(\zeta_i+\zeta_{i-1}))$, where $r_i = (1+\zeta_{i-1})/(1+\zeta_i)$. ($\tilde I_k$ makes sense for all integer tuples.)

    Define the integer exponents
    $$e_0 = m_{j_1}, \qquad e_i = m_{j_{i+1}} - m_{j_i}\;\; (1 \leq i \leq k-1), \qquad e_k = y_{j_{k+1}+1} - m_{j_k}$$
    when $k \geq 1$, and $e_0 = y_{j_1+1}$ when $k=0$. Collecting factors, the integrand of $\tilde I_k$ equals
    $$ 2\zeta_0\, \hat F(\zeta_0)\, \hat G(\zeta_{k+1})\, \frac{1}{\zeta_k^2-1}\, \prod_{i=1}^k \frac{2\zeta_i}{\zeta_i+\zeta_{i-1}}\cdot \frac{\hat H_i(\zeta_i)}{1+\zeta_i},$$
    where
    \begin{align*}
    \hat F(\zeta) &= (1-\zeta)^{-(n-1)}(1+\zeta)^{s-x}(1+\tfrac{\zeta}{3})^{-s}\,(1-\zeta^2)^{j_1}(1+\zeta)^{e_0},\\
    \hat G(\omega) &= (1-\omega)^{n-1}(1+\omega)^{y-1-t}(1+\tfrac{\omega}{3})^{t}\,(1-\omega^2)^{-j_{k+1}}(1+\omega)^{-y_{j_{k+1}+1}},\\
    \hat H_i(\zeta) &= (1-\zeta^2)^{j_{i+1}-j_i}\,(1+\zeta)^{e_i}.
    \end{align*}

    \emph{Step 2: choice of contours.}
    The $\zeta_0$-contour is $\gamma_1(d_0,\sigma_0)$ with $d_0 = d_+(v_{j_1})$, and the $\zeta_{k+1}$-contour is $\gamma_{-1}(d_{k+1},\sigma_{k+1})$ with $d_{k+1} = d_-$, where $d_\pm$ are the radii \eqref{eqn:dchoice} of Lemma \ref{lem:airydecay}. For $1 \leq i \leq k$, the $\zeta_i$-contour is $\gamma_1(d_i,\sigma_i)$ with
    $$a_i = \max\big(v_{j_i}-v_{j_{i+1}},\,\lambda\big), \qquad d_i = \frac{1}{2\sqrt{a_i}}.$$
    For $i \leq k-1$ we have $j_i > j_{i+1}$, so $a_i = v_{j_i}-v_{j_{i+1}} \geq \lambda$. The choice $a_k = \lambda$ is needed only for the diagonal terms $j_k = j_{k+1}$, which appear in Theorem \ref{thm:BLPkernelformula}.
    This choice is legitimate. After the replacement in Step 1, the only singularities of the integrand in $\zeta_i$, $1 \leq i \leq k$, are at $\pm 1$ and at $-\zeta_{i\pm 1}$, and the latter have negative real part. The only singularities in $\zeta_0$ are at $\pm1$, $-3$ and $-\zeta_1$, and the only singularities in $\zeta_{k+1}$ are at $\pm 1$ and $-3$. So the original contours may be deformed to these circles, which encircle $1$ inside the right half-plane, respectively $-1$ inside the left half-plane, independently of one another.
    Since $v_j \leq n^{1/3}/c_2$ for $j \leq n-1$, Lemma \ref{lem:airydecay} gives $d_\ell \beta \leq 1/2$ for $\ell = 0, k+1$ and $n \geq n_0$. Also $d_i\beta = \frac12 (c_1n^{1/3}\sqrt{a_i})^{-1} \leq \frac12$, because $a_i \geq \lambda = \beta^2$. So Lemma \ref{lem:ratiobound}(2)--(4) applies to all contours.

    \emph{Step 3: bounds on the integrand.}
    By Lemma \ref{lem:ratiobound}:
    \begin{itemize}
    \item $|2\zeta_0| \leq 2\beta(d_0+|\sigma_0|)$;
    \item $|2\zeta_i/(\zeta_i+\zeta_{i-1})| \leq 2(1+|\sigma_i|/d_i)$;
    \item $|1+\zeta_i|^{-1} \leq 1$ and $|\zeta_k^2-1|^{-1} \leq 2$;
    \item $|d\zeta_\ell| \leq \beta\, d\sigma_\ell$.
    \end{itemize}
    The remaining factors are compared with Lemmas \ref{lem:airydecay} and \ref{lem:gaussdecay}, using Lemma \ref{lem:hysteresis}(1) to control the integer offsets. Lemma \ref{lem:airydecay} applies with $Y(u)$ replaced by $\tilde Y(u)$, because $|\tilde Y(u)| = |Y(u+\lambda)| \leq D(u+\lambda) \leq Du+1$ and $u = v_j \leq n^{1/3}/c_2$. For a real exponent $\eta$ and $\zeta$ on $\gamma_1$ we have $|(1+\zeta)^{\eta}| = |1+\zeta|^{\eta} \leq 3^{|\eta|}$; similarly $|(1+\omega)^{\eta}| \leq 2^{|\eta|}$ on $\gamma_{-1}$.
    \begin{itemize}
    \item $\hat F = (1-\zeta_0)(1+\zeta_0)^{\eta_0}\,F_n$, where $F_n$ is the function of Lemma \ref{lem:airydecay} with $u = v_{j_1}$ and $Y$ replaced by $\tilde Y$, and $\eta_0 = e_0 - c_1n^{1/3}\tilde Y(v_{j_1})$ satisfies $|\eta_0| < 2$. Hence by \eqref{eqn:Fbound},
    $$|\hat F(\zeta_0)| \leq 9\, e^{-\kappa\sigma_0^2}\,\Omega_1(v_{j_1})\, e^{-\xi_1}, \qquad \Omega_1(u) = e^{-\frac23 u^3 + C(1+u^2)}.$$
    \item $\hat G = (1-\omega)^{-1}(1+\omega)^{-1-\eta_{k+1}} G_n$, with $G_n$ as in Lemma \ref{lem:airydecay} for $u = v_{j_{k+1}}$ and $\tilde Y$, and $|\eta_{k+1}| < 1$. Hence by \eqref{eqn:Gbound},
    $$|\hat G(\zeta_{k+1})| \leq 4\, e^{-\kappa\sigma_{k+1}^2}\,\Omega_2(v_{j_{k+1}})\,e^{-\xi_2},$$
    where $\Omega_2(u) = e^{C(1+u)}$. Since $v_{j_{k+1}} < v_{j_1}$, we have $\Omega_2(v_{j_{k+1}}) \leq \Omega_2(v_{j_1})$.
    \item $\hat H_i = (1+\zeta_i)^{\eta_i} H_n$, where $H_n$ is the function of Lemma \ref{lem:gaussdecay} with $a = a_i$, $b = b_i := \tilde Y(v_{j_{i+1}}) - \tilde Y(v_{j_i})$ (so $|b_i| \leq Da_i$) and $\delta = 1/2$, and $\eta_i = e_i - c_1n^{1/3}b_i$ satisfies $|\eta_i| < 4$. Hence
    $$|\hat H_i(\zeta_i)| \leq 81\, e^{2}\, e^{-\frac{a_i\sigma_i^2}{32\pi^2} + \frac{D}{2}\sqrt{a_i}}.$$
    \item On the diagonal $j_k = j_{k+1}$ we have $\hat H_k = (1+\zeta_k)^{e_k}$ with $e_k = y_{j_k+1} - m_{j_k} \in \{0,1\}$, so $|\hat H_k| \leq 3$. There is no Gaussian factor, but since $a_k = \lambda$ and $|\sigma_k| \leq \pi c_1 n^{1/3} = \pi\lambda^{-1/2}$, we still have $\int_{|\sigma| \leq \pi c_1 n^{1/3}} (1+|\sigma|/d_k)\,d\sigma \leq C\lambda^{-1/2} = Ca_k^{-1/2}$.
    \end{itemize}

    \emph{Step 4: the $\sigma$-integrals.}
    We have $\int (d_0+|\sigma_0|)e^{-\kappa\sigma_0^2}d\sigma_0 \leq C(1+d_0) \leq C(1+v_{j_1})$ and $\int e^{-\kappa\sigma_{k+1}^2}d\sigma_{k+1} \leq C$. Since $d_i = 1/(2\sqrt{a_i})$,
    $$\int (1+|\sigma|/d_i)\, e^{-a_i\sigma^2/(32\pi^2)}\,d\sigma \leq C a_i^{-1/2}.$$
    The factors of $\beta$ coming from $2\zeta_0$ and from the $k+2$ differentials combine with the prefactor to $c_1n^{1/3}\beta^{k+3} = \beta^k\lambda$, because $c_2 = c_1^2$. By the Cauchy--Schwarz inequality, $\prod_{i=1}^k e^{\frac{D}{2}\sqrt{a_i}} \leq e^{\frac D2 \sqrt{k v_{j_1}}} \leq e^{\frac{D}{4}(k + v_{j_1})}$. Moreover $(1+u)\Omega_1(u)\Omega_2(u)e^{Du/4} \leq C e^{-u^3/2}$ for $u \geq 0$; this absorbs the factor $\Omega_2(v_{j_{k+1}}) \leq \Omega_2(v_{j_1})$ coming from $\hat G$. Altogether, with $C$ depending only on $a$, $D$ and $L$,
    \begin{equation} \label{eqn:Ikbound}
    c_1n^{1/3}\,|\tilde I_k(j_1,\ldots,j_{k+1})| \leq e^{-(\xi_1+\xi_2)}\, C^{k+1}\, \beta^k\lambda\; e^{-\frac12 v_{j_1}^3}\prod_{i=1}^k a_i^{-1/2}.
    \end{equation}
    For $k = 0$ the product is empty.

    \emph{Step 5: summation.}
    For $k=0$, \eqref{eqn:Ikbound} gives $c_1n^{1/3}|J_0| \leq e^{-(\xi_1+\xi_2)} C \sum_{j}\lambda e^{-v_j^3/2} \leq C e^{-(\xi_1+\xi_2)}$.

    Let $k \geq 1$. First sum over $j_{k+1} < j_k$. Since $w \mapsto (v_{j_k}-w)^{-1/2}$ is increasing on $[0,v_{j_k})$,
    \begin{equation} \label{eqn:lastgapsum}
    \lambda \sum_{0 \leq j < j_k} (v_{j_k}-v_j)^{-1/2} \leq \int_0^{v_{j_k}} (v_{j_k}-w)^{-1/2}\,dw = 2\sqrt{v_{j_k}} \leq 2\sqrt{v_{j_1}}.
    \end{equation}
    The diagonal term $j_{k+1} = j_k$ contributes $\lambda \cdot \lambda^{-1/2} = \lambda^{1/2}$ in place of a summand of \eqref{eqn:lastgapsum}, so the full sum over $j_{k+1} \leq j_k$ is at most $2\sqrt{v_{j_1}} + \lambda^{1/2}$. In particular, the total contribution of the diagonal terms to $c_1n^{1/3}|J_k|$ is at most $\lambda^{1/2}$ times the right-hand side of \eqref{eqn:Jkglobal}, and it tends to $0$ as $n \to \infty$.
    Using $(2+2\sqrt{v})e^{-v^3/2} \leq C e^{-2v^3/5}$, \eqref{eqn:Ikjump}, \eqref{eqn:Ikbound} and $|\varepsilon_j| = 1$, we obtain
    $$c_1n^{1/3}|J_k| \leq e^{-(\xi_1+\xi_2)}\, C^{k+1} \sum_{\substack{j_1 > \cdots > j_k\\ j_i \in \mathcal{J}}} \beta^k\, e^{-\frac25 v_{j_1}^3}\prod_{i=1}^{k-1}(v_{j_i}-v_{j_{i+1}})^{-1/2}.$$
    Lemma \ref{lem:fattening} now gives \eqref{eqn:Jkglobal} (after enlarging $C$ to absorb $\sqrt{\pi}C_1D$).

    By Stirling's formula, $\log\big(\Gamma(\frac{k+1}{6})/\Gamma(\frac{k+1}{2})\big) = -\frac{k}{3}\log k + O(k)$. So the right-hand side of \eqref{eqn:Jkglobal} is summable in $k$, and the bound for $J = \sum_k (-1)^k J_k$ follows.
\end{proof}

\subsection{Completing the proof of Theorem \ref{thm:KPZfpformula}}
Given an integral kernel $K$ on the space $\ell^2(\Z \times [m])$, we can embed it as an integral kernel $\tilde{K}$ on $L^2(\R \times [m])$ by rounding:
$$ \tilde{K}(x,i;y,j) = K(\lfloor x \rfloor ,i;\lfloor y \rfloor, j).$$
Under this embedding, $$\det(I-K)_{\ell^2} = \det(I- \tilde{K})_{L^2}.$$

According to Theorem \ref{thm:BLPkernelformula}, using the embedding above,
$$\mathbb{P}(\mathcal{L}_n(h_0; (\eta_i,1))\leq a_i, 1 \leq i \leq m) = \det(I - \chi_a \Lambda_n \chi_a)_{L^2(\R \times [m])}.$$
Here $\chi_a(\xi,i) = \ind{\xi > a_i}$ and the kernel $\Lambda_n$ is as follows:
$$\Lambda_n(\xi_1,i;\xi_2,j) = - c_1n^{1/3} Q^{\lfloor t_j\rfloor - \lfloor t_i \rfloor}(\lfloor x_1 \rfloor, \lfloor x_2 \rfloor)\ind{\lfloor t_i \rfloor < \lfloor t_j\rfloor} +
c_1 n^{1/3}J(\lfloor x_1 \rfloor, \lfloor t_i\rfloor, \lfloor x_2 \rfloor,\lfloor t_j \rfloor).$$
The quantities
$$ t_i = 9n - c_3 \eta_i n^{2/3} \quad \text{and} \quad x_1 =  7n -c_4\eta_i n^{2/3} + c_1 \xi_1 n^{1/3}, \quad x_2 = 7n -c_4\eta_j n^{2/3} + c_1 \xi_2 n^{1/3}.$$
Write $\mathcal Q_n^{\eta_i-\eta_j}(\xi_1,\xi_2) = c_1n^{1/3} Q^{\lfloor t_j\rfloor - \lfloor t_i \rfloor}(\lfloor x_1 \rfloor, \lfloor x_2 \rfloor)$ and
$\mathcal{J}_n(\eta_i,\xi_1;\eta_j,\xi_2) = c_1 n^{1/3}J(\lfloor x_1 \rfloor, \lfloor t_i\rfloor, \lfloor x_2 \rfloor,\lfloor t_j \rfloor)$. Then, for $n \geq n_0$,
$$\Lambda_n(\xi_1,i;\xi_2,j) = - \mathcal{Q}_n^{\eta_i-\eta_j}(\xi_1, \xi_2) \ind{\eta_i > \eta_j} + \mathcal{J}_n(\xi_1, \eta_i; \xi_2,\eta_j).$$

Let $a = \min_i a_i$ and $L = \max_i |\eta_i|$, and let $D$ be as in Section \ref{sec:rounding}. Proposition \ref{prop:globaldecay} states that $|\mathcal{J}_n(\xi_1,\eta_i;\xi_2,\eta_j)| \leq C_{a,L,D}\, e^{-(\xi_1 + \xi_2)}$
provided that $\xi_1,\xi_2 \geq a$, which will be the case in the Fredholm determinant due to the presence of $\chi_a$. Having found this global decay for $\mathcal J_n$, let us consider its pointwise limit.

Fix $\xi_1,\xi_2$ and the blocks $i,j$. To lighten notation, write $(\eta_1,\eta_2)$ for $(\eta_i,\eta_j)$ and $(x,s;y,t)$ for $(x_1,t_i;x_2,t_j)$.
The bound \eqref{eqn:Jkglobal} is summable in $k$, uniformly in $n$. By dominated convergence for series, it therefore suffices to show that, for each fixed $k \geq 0$,
\begin{equation} \label{eqn:Jkpointwise}
c_1n^{1/3} J_k(x,s;y,t) \to \mathcal{J}^Y_k(\xi_1,\eta_1;\xi_2,\eta_2),
\end{equation}
where $\mathcal{J}^Y_k$ is the kernel of Theorem \ref{thm:KPZfpformula} for $h_0 = Y$ on $[0,\infty)$ (and $-\infty$ on $(-\infty,0)$), so that the $u$-integration is over $[0,\infty)^{k+1}$.

\emph{Representation through the jump measure.}
Let $\Delta_k = \{v \in \R^{k+1} : v_1 > v_2 > \cdots > v_{k+1} \geq 0\}$. For integers $j_1 > \cdots > j_{k+1} \geq 0$, put
$$\Phi_n(v_{j_1},\ldots,v_{j_{k+1}}) = (-1)^k\, c_1 n^{1/3}\,\beta^{-k}\lambda^{-1}\, \tilde I_k(j_1,\ldots,j_{k+1}),$$
with $\tilde I_k$ as in Step 1 of the proof of Proposition \ref{prop:globaldecay}. Extend $\Phi_n$ to $\Delta_k$ by evaluating it at the coordinatewise lattice points $\lambda\lfloor v_\ell/\lambda\rfloor$ when these are strictly decreasing, and by $0$ otherwise.
By Step 1 of that proof and the definition \eqref{eqn:jumpmeasure} of $\mu_n$ and $\ell_n$, we have for $k \geq 1$
\begin{equation} \label{eqn:Jkmeasure}
c_1n^{1/3} J_k(x,s;y,t) = \int_{\Delta_k} \Phi_n \; d\big(\mu_n^{\otimes k}\otimes \ell_n\big) + \mathcal{D}_{n,k},
\end{equation}
and for $k = 0$, $c_1n^{1/3}J_0 = \int_{[0,\infty)}\Phi_n\,d\ell_n$. Here we used that the atoms of $\mu_n^{\otimes k}\otimes\ell_n$ in $\Delta_k$ correspond exactly to the index tuples $j_1 > \cdots > j_k > j_{k+1}$ with $j_1,\ldots,j_k \in \mathcal{J}$, and that $\prod_{i}(-\varepsilon_{j_i}) = (-1)^k\prod_i\varepsilon_{j_i}$. The term $\mathcal{D}_{n,k}$ collects the diagonal tuples $j_k = j_{k+1}$. By Step 5 of the proof of Proposition \ref{prop:globaldecay}, $\mathcal{D}_{n,k} \to 0$ as $n \to \infty$, so it does not affect \eqref{eqn:Jkpointwise}.
For $v \in \Delta_k$ let
\begin{align*}
\Psi_k(v) &= \frac{1}{(2\pi \mathbf{i})^{k+2}} \oint_{\mathcal C_{\langle}}dz_0 \oint_{d+\mathbf{i}\R}dz_1 \cdots \oint_{d+\mathbf{i}\R}dz_k \oint_{\mathcal{C}_{\rangle}}dz_{k+1}\;
\frac{e^{\frac{1}{3}z_0^3 +(\eta_1-v_1)z_0^2-(\xi_1-Y(v_1))z_0}}{e^{\frac{1}{3}z_{k+1}^3 +(\eta_2-v_{k+1})z_{k+1}^2-(\xi_2-Y(v_{k+1}))z_{k+1}}} \\
& \qquad \times \prod_{i=0}^k 2z_i \, \prod_{i=1}^k \frac{e^{z_i^2(v_i-v_{i+1}) + z_i(Y(v_{i+1})-Y(v_i))}}{z_i+z_{i-1}},
\end{align*}
so that, by definition, $\mathcal{J}^Y_k(\xi_1,\eta_1;\xi_2,\eta_2) = \int_{\Delta_k}\Psi_k(v)\prod_{i=1}^k Y'(v_i)\,dv$.

\emph{Claim A: $\Phi_n \to \Psi_k$ uniformly on compact subsets of $\Delta_k$.}
Let $K \subset \Delta_k$ be compact, so that $v_1 \leq M$ and all gaps $v_\ell - v_{\ell+1} \geq g_0 > 0$ on $K$. For $n$ large the lattice points $\lambda\lfloor v_\ell/\lambda\rfloor$ are strictly decreasing for $v \in K$. Use the contours of Step 2 of the proof of Proposition \ref{prop:globaldecay}; on $K$ the numbers $d_\ell$ stay in a compact subset of $(0,\infty)$. The bounds of Step 3 provide an integrable majorant in the variables $\sigma_0,\ldots,\sigma_{k+1}$, uniformly for $v \in K$. So, by dominated convergence, it suffices to identify the limit of the integrand for bounded $\sigma_\ell$, that is, for $\zeta_\ell = z_\ell/(c_1n^{1/3})$ with $|z_\ell|$ bounded.
\begin{itemize}
\item By Lemma \ref{lem:airylocal}, the factors $(1-\zeta_0)^{-(n-1)}(1+\zeta_0)^{s-x}(1+\zeta_0/3)^{-s}$ and $(1-\zeta_{k+1})^{n-1}(1+\zeta_{k+1})^{y-1-t}(1+\zeta_{k+1}/3)^{t}$ tend to $e^{\frac13 z_0^3 + \eta_1z_0^2 - \xi_1z_0}$ and $e^{-\frac13 z_{k+1}^3 - \eta_2z_{k+1}^2 + \xi_2z_{k+1}}$.
\item By Lemma \ref{lem:gausslocal}, $(1-\zeta_\ell^2)^{j}$ tends to $e^{-v z_\ell^2}$ when $j = \lfloor v/\lambda\rfloor$.
\item By Lemma \ref{lem:hysteresis}(1), $e_0 = c_1n^{1/3}Y(v_1) + O(1)$, $e_i = c_1n^{1/3}(Y(v_{i+1})-Y(v_i)) + O(1)$ and $y_{j_{k+1}+1} = c_1n^{1/3}Y(v_{k+1})+O(1)$, uniformly on $K$. So by Lemma \ref{lem:linearlocal}, $\hat F$, $\hat G$ and $\hat H_i$ converge to the corresponding factors of the integrand of $\Psi_k$.
\item Further, $(1+\zeta_i)^{-1} \to 1$, $2\zeta_i/(\zeta_i+\zeta_{i-1}) = 2z_i/(z_i+z_{i-1})$, $2\zeta_0 = 2\beta z_0$, $(\zeta_k^2-1)^{-1} \to -1$ and $d\zeta_\ell = \beta\, dz_\ell$.
\end{itemize}
The powers of $\beta$ combine with the normalisation to $c_1n^{1/3}\beta^{-k}\lambda^{-1}\beta^{k+3} = 1$. Locally the $\zeta_\ell$-contours become the vertical lines $\{\Re(z)=d_\ell\}$: oriented downwards for $0 \leq \ell \leq k$, and upwards (at real part $-d_{k+1}$) for $\ell = k+1$. Reorienting gives a sign $(-1)^{k+1}$. Together with $(-1)^k$ from the definition of $\Phi_n$ and $-1$ from $(\zeta_k^2-1)^{-1}$, the total sign is $+1$. The resulting $z_0$- and $z_{k+1}$-contours may be deformed to $\mathcal{C}_\langle$ and $\mathcal{C}_\rangle$, and the vertical lines for $z_1,\ldots,z_k$ may be moved to a common line $d+\mathbf{i}\R$ (the only singularities are at $z_i = -z_{i\pm1}$). The limit is $\Psi_k(v)$.

\emph{Claim B: a uniform majorant.}
By \eqref{eqn:Ikbound}, for $v \in \Delta_k$ with $\Phi_n(v) \neq 0$ we have
$$|\Phi_n(v)| \leq e^{-(\xi_1+\xi_2)} C^{k+1} e^{-\frac12 \bar v_1^3} \prod_{i=1}^{k}(\bar v_i - \bar v_{i+1})^{-1/2},$$
where $\bar v_\ell = \lambda\lfloor v_\ell/\lambda\rfloor$.
By Claim A, the same bound holds for $\Psi_k$ with $\bar v$ replaced by $v$.

\emph{Proof of \eqref{eqn:Jkpointwise}.}
For $k=0$ the claim follows from Claims A and B by convergence of Riemann sums. Let $k \geq 1$, and let $0<\epsilon<1 \leq M$. Let $\chi$ be a continuous function on $\R^{k+1}$ with $0 \leq \chi \leq 1$, such that:
\begin{itemize}
\item $\chi = 1$ on $\{v_1 \leq M,\; v_\ell - v_{\ell+1} \geq 2\epsilon \;\forall \ell \leq k\}$;
\item $\chi = 0$ off $\{v_1 \leq M+1,\; v_\ell-v_{\ell+1} \geq \epsilon\;\forall \ell \leq k\}$.
\end{itemize}
Then $K := \mathrm{supp}(\chi) \cap [0,\infty)^{k+1}$ is a compact subset of $\Delta_k$. Split \eqref{eqn:Jkmeasure} as $\int \chi\Phi_n + \int(1-\chi)\Phi_n$.

For the first part, Lemma \ref{lem:jumpmeasure}(1) gives $|\mu_n^{\otimes k}\otimes\ell_n|(K) \leq C_{M}$ uniformly in $n$. So Claim A gives $\int\chi(\Phi_n - \Psi_k)\,d(\mu_n^{\otimes k}\otimes\ell_n) \to 0$. Moreover $\chi\Psi_k$ is continuous with compact support on $[0,\infty)^{k+1}$, so Lemma \ref{lem:jumpmeasure}(3) gives
$$\int \chi\Psi_k \, d(\mu_n^{\otimes k}\otimes\ell_n) \to \int \chi\Psi_k \prod_{i=1}^k Y'(v_i)\,dv.$$

For the second part, use Claim B. The region where $\chi \neq 1$ consists of tuples with $v_1 > M$, or with $v_\ell - v_{\ell+1} < 2\epsilon$ for some $\ell \leq k$.
\begin{itemize}
\item If the last gap is small, the sum over $j_{k+1}$ in \eqref{eqn:lastgapsum} is restricted to $0 < v_{j_k}-v_j < 2\epsilon$, and is then at most $\int_{(v_{j_k}-2\epsilon-\lambda)_+}^{v_{j_k}}(v_{j_k}-w)^{-1/2}dw \leq 2\sqrt{3\epsilon}$. The remaining sum over jump sites is bounded by Lemma \ref{lem:fattening} with $A = \R^k$.
\item Otherwise, after summing over $j_{k+1}$ as in Step 5, apply Lemma \ref{lem:fattening} with $A = \{v_1 > M\}$ or $A = \{v_\ell - v_{\ell+1} < 2\epsilon\}$ for some $\ell<k$. Then $A^+ \subset \{w_1 > M\}$, respectively $A^+\subset\{w_\ell - w_{\ell+1} < 3\epsilon\}$, and the corresponding integrals of the integrable function $e^{-w_1^3/3}\prod_{i<k}(w_i-w_{i+1})^{-1/2}$ tend to $0$ as $M \to \infty$, $\epsilon \to 0$.
\end{itemize}
Thus $\sup_n|\int(1-\chi)\Phi_n\,d(\mu_n^{\otimes k}\otimes\ell_n)| \to 0$ as $M\to\infty$ and $\epsilon \to 0$, and likewise for the limit integral (by Claim B for $\Psi_k$ and $|Y'| \leq D$). Since $\int\chi\Psi_k\prod Y' \to \mathcal{J}^Y_k$ by dominated convergence, \eqref{eqn:Jkpointwise} follows.
We thus conclude that $\mathcal{J}_n \to \mathcal{J}^{Y}$ point-wise.

Next we turn to the analysis of $\mathcal Q_n$. Using the definition of $Q^k$ in the statement of Theorem \ref{thm:BLPkernelformula},
$$ \mathcal{Q}_n^{\eta_i-\eta_j}(\xi_1,\xi_2) = c_1 n^{1/3} \frac{1}{2\pi \mathbf{i}}\oint_{\gamma_{-1}}d\zeta\, e^{(\eta_i-\eta_j)n^{2/3} f_1(\zeta) + c_1n^{1/3}(\xi_2-\xi_1)f_2(\zeta)}$$
where $f_1(\zeta) = c_3\log(1+\frac{\zeta}{3})-(c_3-c_4)\log(1+\zeta)= c_3 \log(1+\frac{\zeta}{3})- \frac{c_3}{3}\log(1+\zeta)$ and $f_2(\zeta) = \log(1+\zeta)$.
Function $f_1$ has a critical point at $\zeta=0$: $f_1(0) = f_1'(0)=0$ and $f_1''(0) = 2c_3/9$. If $\zeta = z/c_1n^{1/3}$ then $f_1(\zeta) = z^2n^{-2/3} + O(n^{-1})$
and $f_2(\zeta)= z/c_1n^{1/3} + O(n^{-2/3})$. We may choose the contour $\gamma_{-1}$ to be a circle around $-1$ of radius 1, which locally around $z=0$ becomes
the vertical line $\{\Re(z)=0\}$ oriented upwards (the tangent to the circle). Thus, under local approximation we find that for $\eta_i > \eta_j$,
$$ \mathcal{Q}_n^{\eta_i-\eta_j}(\xi_1,\xi_2) \to \frac{1}{2\pi \mathbf{i}} \oint_{\mathbf{i}\R}dz\, e^{(\eta_i-\eta_j)z^2+(\xi_2-\xi_1)z} =
\frac{e^{-\frac{(\xi_2-\xi_1)^2}{4(\eta_i-\eta_j)}}}{\sqrt{4\pi(\eta_i-\eta_j)}} = e^{\partial^2(\eta_i-\eta_j)}(\xi_1,\xi_2).$$
Globally, it is not hard to show by parametrising contours that there is a positive constant $L$ (depending on $\min_{i\neq j}\{|\eta_i-\eta_j|\} $) such that
\begin{equation} \label{eqn:Qndecay} |\mathcal{Q}_n^{\eta_i-\eta_j}(\xi_1,\xi_2)| \ind{\eta_i > \eta_j} \leq L \, e^{- \frac{(\xi_2-\xi_1)^2}{L}}.\end{equation}

In order to get a global decay estimate for the kernel $\Lambda_n$, we need to introduce a block-dependent conjugation.
Consider the function $$ C(i,\xi) = (1 + \xi^2)^{\kappa_i}$$ where $\xi \in \R$, $1 \leq i \leq m$ and the numbers $\kappa_i$ are stipulated in Lemma \ref{lem:conjugationdecay} below.
We consider the conjugated kernel
$$ \Lambda_n(i,\xi_1;j,\xi_2) \mapsto \frac{C(j,\xi_2)}{C(i,\xi_1)} \Lambda_n(i,\xi_1;j,\xi_2).$$

\begin{lemma} \label{lem:conjugationdecay}
    Suppose $\kappa_1, \ldots, \kappa_m$ are chosen such that (1) $\kappa_i \geq 0$, (2) $\kappa_i \geq \kappa_j$ when $i < j$, and (3) $2(\kappa_i-\kappa_{i-1}) < -1$ for every $2 \leq i \leq m$.
    (For example, $\kappa_i=m-i$). There are functions $f_i,g_i$ such that $f_i$ is bounded over $[a_i,\infty)$, $g_i$ is integrable over $[a_i,\infty)$ and
    $$ \frac{C(j,\xi_2)}{C(i,\xi_1)} \big|\Lambda_n(i,\xi_1;j,\xi_2)\big| \leq f_i(\xi_1) g_j(\xi_2).$$
\end{lemma}
\begin{proof}
Set $\beta_j(y)=(1+y^2)^{\kappa_j-\kappa_{j-1}}$ for $j\geq2$
and $\beta_1(y)=(1+y^2)^{-1}$. These functions are integrable
by the assumed gaps between the exponents.

The heat kernel occurs only for $i<j$, since
$\eta_1>\cdots>\eta_m$. The elementary inequality
\[
1+y^2\leq2(1+x^2)(1+(y-x)^2)
\]
and \eqref{eqn:Qndecay} imply
\[
\frac{(1+y^2)^{\kappa_j}}{(1+x^2)^{\kappa_i}}
\bigl|\mathcal Q_n^{\eta_i-\eta_j}(x,y)\bigr|
\leq C(1+y^2)^{\kappa_j-\kappa_i}
\leq C\beta_j(y).
\]
Here the Gaussian absorbs the polynomial in $y-x$, and
$\kappa_i\geq\kappa_{j-1}$.
For the remaining term, Proposition \ref{prop:globaldecay} gives
\[
\frac{(1+y^2)^{\kappa_j}}{(1+x^2)^{\kappa_i}}
|\mathcal J_n(x,y)|
\leq C\,(1+x^2)^{-\kappa_i}e^{-x}
(1+y^2)^{\kappa_j}e^{-y}.
\]
Thus we may take
$f_i(x)=C(1+(1+x^2)^{-\kappa_i}e^{-x})$ and
$g_j(y)=\beta_j(y)+(1+y^2)^{\kappa_j}e^{-y}$.
They have the required boundedness and integrability on the
respective half-lines.
\end{proof}

We may now conclude that $\Lambda_n$ converges pointwise to the advertised limit $\Lambda^{KPZ}$ and (with a conjugation) satisfies a global decay as in Lemma \ref{lem:conjugationdecay}.
It follows that $\det(I-\Lambda_n) \to \det(I- \Lambda^{KPZ})$. This concludes the proof of Theorem \ref{thm:KPZfpformula} for one-sided initial conditions.

\subsection{Extending from one-sided to all initial conditions}
Let $h_0: \R \to \R$ be an initial condition with a bounded derivative. For $L > 0$ define the one-sided initial condition $h_0^L(u) = h_0(u-L)$ for $u \geq 0$.
The KPZ fixed point $\mathcal{L}(h_0,(\eta,1)) = \lim_L \mathcal{L}(h_0^L;(\eta+L,1))$ in law as can be seen from \eqref{eqn:KPZvariationalformula}.
Thus we can obtain the f.d.d.s of $\mathcal{L}(h_0,(\eta,1))$ by applying the one-sided formula to $h_0^L$ and taking the limit.

We have $$\mathbb{P}(\mathcal{L}(h_0^L;(\eta_i+L,1))\leq a_i, 1 \leq i \leq m) = \det(I - \chi_a \Lambda_L^{KPZ}\chi_a)_{L^2(\R \times [m])}$$
where
$$\Lambda_L^{KPZ}(\xi_1,i;\xi_2,j) = - e^{\partial^2(\eta_i-\eta_j)}\ind{\eta_i > \eta_j} + \mathcal{J}^{h_0^L}(\xi_1,\eta_i+L;\xi_2, \eta_j+L).$$
Consider the term $\mathcal{J}_k$. Changing variables $u_i \mapsto u_i+L$ in the $u$-integration gives
\begin{align*}
    \mathcal{J}_k(\xi_1,\eta_1+L;\xi_2,\eta_2+L) &= \int_{[-L,\infty)^{k+1}} du_1 \cdots du_{k+1} \, \ind{u_1 > u_2 > \cdots > u_{k+1}}\\
        & \frac{1}{(2\pi \mathbf{i})^{k+2}} \oint_{\mathcal C_{\langle}}dz_0 \oint_{d+\mathbf{i}\R}dz_1 \cdots \oint_{d+\mathbf{i}\R}dz_k \oint_{\mathcal{C}_{\rangle}}dz_{k+1}\\
        & \frac{e^{\frac{1}{3}z_0^3 +(\eta_1-u_1)z_0^2-(\xi_1-h_0(u_1))z_0}}{e^{\frac{1}{3}z_{k+1}^3 +(\eta_2-u_{k+1})z_{k+1}^2-(\xi_2-h_0(u_{k+1}))z_{k+1}}} \\
        & \prod_{i=0}^k 2z_i \, \prod_{i=1}^k \frac{h_0'(u_i)}{z_i+z_{i-1}} \, e^{z_i^2(u_i-u_{i+1}) + z_i(h_0(u_{i+1})-h_0(u_i))}.
\end{align*}
As $L \to \infty$, this tends pointwise to the kernel $\mathcal{J}_k$ associated to $h_0$ (the integration region $[-L,\infty)^{k+1}$ becomes $\R^{k+1}$).
To get convergence of the Fredholm determinant, we need decay estimates in the variables $\xi_1$ and $\xi_2$ that are uniform in $L$.
The following bound (Lemma \ref{lem:twosideddecay}), together with the dominated convergence theorem and Hadamard's inequality, completes the proof.

\begin{lemma} \label{lem:twosideddecay}
Let $D = \max (|h_0(0)|, ||h_0'||_{\sup})$, and suppose every $|\eta_i| \leq B$ and $\xi_1,\xi_2 \geq a$.
Let $F_k(u)$ be the contour integral appearing under the $u$-integral in the definition of $\mathcal{J}_k(\xi_1,\eta_1+L;\xi_2, \eta_2+L)$,
including $\prod_{i=1}^k h_0'(u_i)$ (but excluding the ordering indicator). Define
$$ \mathcal J_{k,L}=\int_{u_1>\cdots>u_{k+1}\ge-L}du_1\cdots du_{k+1}\, F_k(u),\qquad L\geq 0.$$
There are constants $C<\infty$ and $c>0$, depending only on $a,B,D$, such that, for every $k\ge0$, $L\ge0$ and $\xi_i,\xi_2 \geq a$,
$$ |\mathcal J_{k,L}| \leq C^{k+1}\frac{\Gamma((k+1)/6)}{\Gamma((k+1)/2)}e^{-(\xi_1+\xi_2)}.$$
\end{lemma}

\begin{proof}
    Fix $K\ge B+2$, and, for a given ordered tuple $u$, set
\[
p=K+2(u_1)_+,\qquad q=K+2(u_{k+1})_-,\qquad g_i=u_i-u_{i+1}>0,\qquad d_i=\frac{1}{2\sqrt{g_i}}.
\]
Deform the $z_0$ contour to $p+\mathbf{i}\R$, the $z_{k+1}$ contour to $-q+\mathbf{i}\R$, and each intermediate $z_i$ contour to $d_i+\mathbf{i}\R$.
Write $z_0=p+\mathbf{i} t_0$ and $z_{k+1}=-q+\mathbf{i} t_{k+1}$. The real parts of their exponents appearing in $F_k(u)$ are
\begin{align*}
E_0-A t_0^2,&\qquad A=p+\eta_1-u_1\ge1, \; E_0=\frac{p^3}{3}+(\eta_1-u_1)p^2-(\xi_1-h(u_1))p,\\
E_1-A't_{k+1}^2,&\qquad A'=q+u_{k+1}-\eta_2 \ge1,\; E_1=\frac{q^3}{3}+(u_{k+1}-\eta_2)q^2-(\xi_2-h(u_{k+1}))q.
\end{align*}

There are constants $c_0>0,C_0,C_1$, independent of $u$ and $k$, such that
\begin{align}\label{eq:endpoints}
(1+p)e^{E_0}&\le C_0e^{-\xi_1}\exp\{-c_0(u_1)_+^3+C_1(u_1)_-\},\\
 e^{E_1}&\le C_0e^{-\xi_2}\exp\{-c_0(u_{k+1})_-^3+C_1(u_{k+1})_+\}.\notag
\end{align}
Indeed, as $p\ge1$,
\[
-\xi_1p\le-\xi_1+|a|(p-1).
\]
For $u=u_1\ge0$, substitution of $p=2u+K$ gives the exact identity
\[
\frac{p^3}{3}-up^2=-\frac43u^3+K^2u+\frac{K^3}{3}.
\]
The remaining terms are bounded above by
$Bp^2+(D+Du)p+|a|(p-1)+\log(1+p)$, a quantity of at most quadratic growth, apart from a logarithm. Absorbing it into part of the negative cubic proves the claim.
For $u<0$, $p=K$ and all positive growth is at most linear in $|u|$. The second inequality follows by exactly the same calculation with $v=-u_{k+1}$ and $q=K+2v_+$.

Put $b_i=h(u_{i+1})-h(u_i)$, so $|b_i|\le Dg_i$. On $z_i=d_i+\mathbf{i} t_i$,
\[
\left|e^{g_i z_i^2+b_i z_i}\right|\le
\exp\left\{\frac14+\frac D2\sqrt{g_i}-g_it_i^2\right\}.
\]
Because both $z_i$ and $z_{i-1}$ have positive real part,
\[
\left|\frac{2z_i}{z_i+z_{i-1}}\right|
\le 2\left(1+\frac{|t_i|}{d_i}\right).
\]
Moreover,
\[
\int_\R\left(1+\frac{|t|}{d_i}\right)e^{-g_it^2}\,dt
=(\sqrt\pi+2)g_i^{-1/2}.
\]
For the $z_0$ and $z_{k+1}$ integrals, using $A,A'\ge1$,
\[
\int_\R |2z_0|e^{-At_0^2}\,dt_0\le C(1+p),\qquad
\int_\R e^{-A't_{k+1}^2}\,dt_{k+1}\le C.
\]
Thus all contour integrals on these $u$-dependent lines are absolutely convergent.

Let $R=(u_1)_+$, $S=(u_{k+1})_-$, and $T=u_1-u_{k+1}=\sum_i g_i$. Ordering gives
\[
(u_1)_-\le S,\qquad (u_{k+1})_+\le R,\qquad 0\le T\le R+S.
\]
By Cauchy--Schwarz and $\sqrt{kT}\le(k+T)/2$,
\[
\exp\left\{\frac D2\sum_{i=1}^k\sqrt{g_i}\right\}
\le e^{Dk/4}e^{DT/4}.
\]
Combine this with \eqref{eq:endpoints} and absorb all linear growth in $R+S$ into the negative cubics. The factors $D^k$ and $e^{Dk/4}$ can be included in $C^{k+1}$. We obtain the key bound
\begin{equation}\label{eq:key}
|F_k(u)|\le C^{k+1}e^{-\xi_1-\xi_2}
 e^{-c(R^3+S^3)}\prod_{i=1}^k (u_i-u_{i+1})^{-1/2}.
\end{equation}
The same formula, with empty product, holds for $k=0$.

For $k=0$, the integral in \eqref{eq:key} is simply
$\int_\R e^{-c|u|^3}\,du<\infty$.
For $k\ge1$, change variables to
\[
s=u_{k+1}\in\R,\qquad g_1,\ldots,g_k>0,\qquad T=g_1+\cdots+g_k.
\]
The Jacobian is one. Define
\[
W(T)=\int_\R \exp\{-c((s+T)_+^3+s_-^3)\}\,ds.
\]
Split the $s$-integral into $s\ge0$, $s\le-T$, and $-T\le s\le0$. The first two pieces are each bounded by $C e^{-cT^3}$, using $(x+T)^3\ge x^3+T^3$ for $x\ge0$. In the middle piece, setting $x=s+T$, $y=-s$, we have $x+y=T$ and $x^3+y^3\ge T^3/4$. Hence
\begin{equation}\label{eq:W}W(T)\le C(1+T)e^{-cT^3/4}.\end{equation}

By \eqref{eqn:dirichlet}, the integral over the positive gaps is
\[
\int_{g_i>0} W\left(\sum_i g_i\right)\prod_{i=1}^k g_i^{-1/2}\,dg
=\frac{\pi^{k/2}}{\Gamma(k/2)}\int_0^\infty W(T)T^{k/2-1}\,dT.
\]
It follows from \eqref{eq:W} and \eqref{eqn:gammacube} that the ordered $u$-integral of the right side of \eqref{eq:key}, without its $C^{k+1}e^{-\xi_1-\xi_2}$ factor, is at most
\begin{equation}\label{eq:gamma0}
\frac{C^{k+1}}{\Gamma(k/2)}\left[\Gamma(k/6)+\Gamma((k+2)/6)\right].
\end{equation}
Standard gamma-ratio asymptotics give
\[
\frac{\Gamma(k/6)+\Gamma((k+2)/6)}{\Gamma(k/2)}
\le C^{k+1}\frac{\Gamma((k+1)/6)}{\Gamma((k+1)/2)},\qquad k\ge1.
\]
This completes the proof of the bound stated in the lemma.
\end{proof}

\subsection{Proof of Corollary \ref{cor:truncation}}\label{sec:truncationproof}
Lemma \ref{lem:twosideddecay} bounds $\mathcal J_k$ by
$C^{k+1}\Gamma((k+1)/6)/\Gamma((k+1)/2)$ times
$e^{-\xi_1-\xi_2}$, for two-sided profiles and, on taking $L=0$,
for one-sided profiles. Summing over $k>N$ proves
\eqref{eqn:truncationkernel}. Stirling's formula gives
\[
 \log\left(C^{k+1}\frac{\Gamma((k+1)/6)}
 {\Gamma((k+1)/2)}\right)
 =-\tfrac13 k\log k+O(k).
\]
Thus the series converges and its tail decays faster than any
geometric sequence.

For the determinant, keep the heat-kernel part unchanged and use
the conjugation of Lemma \ref{lem:conjugationdecay}. On
$X=\{(\xi,i):\xi\geq a_i,\ 1\leq i\leq m\}$, let $K$ and $K_N$
denote the conjugated full and truncated kernels. The proof of that
lemma, applied to the bound above and its partial sums, gives a
common bound
\[
 |K(x,y)|,\ |K_N(x,y)|\leq f(x)g(y),\qquad
 |K(x,y)-K_N(x,y)|\leq\epsilon_N f(x)g(y),
\]
where $f,g\geq0$, $f$ is bounded, $g$ is integrable, and the
functions are independent of $N$. Increase them if necessary to
include the difference bound, and put $V=\int_X f(x)g(x)\,dx<\infty$.
By multilinearity in the columns, the difference of the two
$n\times n$ determinants is a sum of $n$ determinants with one
column from $K-K_N$ and the other columns from $K$ or $K_N$.
Factoring out the row and column bounds and applying Hadamard's
inequality gives
\[
 \left|\det[K(x_i,x_j)]_{i,j=1}^n-
 \det[K_N(x_i,x_j)]_{i,j=1}^n\right|
 \leq\epsilon_N n^{1+n/2}\prod_{i=1}^n f(x_i)g(x_i).
\]
Both Fredholm series converge absolutely by the same bound without
the factors $\epsilon_N n$. Integrating and summing their difference
proves \eqref{eqn:truncationdeterminant}, with
\[
 C_0=\sum_{n\geq1}\frac{n^{1+n/2}V^n}{n!}<\infty.
\]
Conjugation does not change the Fredholm series, and Theorem
\ref{thm:KPZfpformula} identifies the full determinant with the
stated probability.

\subsection{Proof of Corollary \ref{cor:kpzoperator}}
The $\eta$-dependence in the contour formula and \eqref{eqn:SRS}
give
\[
\mathcal J^{h_0}
=e^{\eta_1\partial^2}
\bigl(e^{-\partial^3/3}\mathcal R^{h_0}e^{\partial^3/3}\bigr)
e^{-\eta_2\partial^2}.
\]
It remains to evaluate each term at $\eta_1=\eta_2=0$.
For $1\leq i\leq k$, insert
\[
\frac{1}{z_i+z_{i-1}}
=\int_0^\infty e^{-\lambda_i(z_i+z_{i-1})}\,d\lambda_i,
\qquad \lambda_{k+1}=0.
\]
On the vertical contours used in Lemma \ref{lem:twosideddecay},
all these real parts are positive. Integrating the absolute values
in $\lambda$ gives the same factors $(\Re z_i+\Re z_{i-1})^{-1}$
used in that proof, so its bounds justify interchanging the integrals.

The intermediate integrals are evaluated by
\[
\frac{1}{2\pi\mathbf i}\oint_{d+\mathbf i\R}
2z\,e^{az^2-bz}\,dz
=\frac{b}{\sqrt{4\pi a^3}}e^{-b^2/(4a)},\qquad a>0.
\]
Take $a=u_i-u_{i+1}$ and
$b=h_0(u_i)-h_0(u_{i+1})+\lambda_i+\lambda_{i+1}$.
The two endpoint integrals are the Airy integrals
\eqref{eqn:Seta}; the factor $2z_0$ acts as
$-2\partial_{\xi_1}$ on the first one. These are exactly the
factors in the displayed formula for $\mathcal R_k$, including
the case $k=0$ with $\lambda_1=0$.

\section{Operator formalism} \label{sec:operatorformalism}

In this section we recast the kernel $\mathcal{J}^{h_0}$ of Theorem \ref{thm:KPZfpformula} in operator language. 
The main points are as follows.
\begin{itemize}
    \item The alternating series defining $\mathcal{J}^{h_0}$ is generated by a single operator $E^{h_0}_u$, which is a \emph{time-ordered exponential}.
    \item After a change of frame, the generator of this ordered exponential depends on $u$ only through the scalar $h_0'(u)$. For piecewise linear $h_0$, the ordered exponential becomes a finite product of ordinary exponentials.
    \item For initial conditions with a bounded derivative, the kernel $\mathcal{J}^{h_0}$ is an integral over $u\in\R$ of rank-one kernels $A_u(\xi_1)B_u(\xi_2)$. Here $B_u$ is an explicit Airy function, and $A_u$ is defined by an absolutely convergent series of contour integrals. The ordered exponential gives another expression for this series.
    %\item Theorem \ref{thm:MQRbridge}, proved in Section \ref{sec:MQRbridge}, identifies $\mathcal{J}^{h_0}$ with the Brownian scattering operator for one-sided differentiable initial conditions with a bounded derivative.
    %\item The kernel $\mathcal{J}^{h_0}$ admits an interpretation as an iterative application of \emph{the method of images} for calculating hitting probabilities. It addresses the question: ''Reflection solves the flat-boundary problem exactly. What correction is needed when the boundary moves?"
\end{itemize}

We first interpret the ordered-exponential identities term by term;
we do not construct the operators on a common function space.
The rank-one representation in Section \ref{sec:rankone} is proved
directly, under its stated assumptions.

\subsection{The operators $\Psi_u$, $\Phi_u$ and $E^{h_0}_u$} \label{sec:exprepresentation}
Define the integral operator $\Psi_u$ with kernel
\begin{equation} \label{eq:Psiu}
    \Psi_u(z,\zeta) = \frac{2z}{z+\zeta} \, h_0'(u) \, e^{u(\zeta^2-z^2)-h_0(u)(\zeta-z)}, \quad u \in \R.
\end{equation}
It acts on holomorphic functions $f(\zeta)$ on the right half plane ($\Re(\zeta)>0$) with sufficient decay according to
$$ \Psi_u \cdot f(z) = \frac{1}{2\pi \mathbf{i}} \oint_{d+\mathbf{i}\R} d\zeta\, \Psi_u(z,\zeta) f(\zeta), \quad \Re(z) > 0.$$
Compositions of such operators are defined in the same way, by integrating the intermediate variable over a vertical line. When $u > v$ the product $\Psi_u \Psi_v$ is well defined, because
\begin{align*} \Psi_u \cdot \Psi_v(z,z') & = h_0'(u)h_0'(v)\, 2z\, e^{-uz^2+h_0(u)z+vz'^2-h_0(v)z'} \, \times \\
& \frac{1}{2\pi \mathbf{i}} \oint_{d+\mathbf{i}\R} d\zeta\, \frac{2\zeta}{(\zeta+z)(\zeta+z')} e^{(u-v)\zeta^2-\zeta(h_0(u)-h_0(v))},
\end{align*}
and the integral is absolutely convergent when $u > v$. (See Section \ref{sec:heuristics} for the case $u<v$.)

Define also the function
$$\Phi_u(z,\zeta) = 2z \,  e^{u(\zeta^2-z^2)-h_0(u)(\zeta-z)},\quad \Re(z) > 0, \Re(\zeta) < 0.$$
When $u > v$, the function $\Psi_u \Phi_v(z,\zeta)$ is well defined for $\Re(z) > 0$ and $\Re(\zeta) < 0$.
Looking at the definition of $\mathcal{J}_k$ we find that
\begin{align*}
        \mathcal J_k(\xi_1,\eta_1;\xi_2,\eta_2) & =  \int_{\R^{k+1}} du_1 \cdots du_{k+1} \, \ind{u_1 > u_2 > \cdots > u_{k+1}}\\
        & \frac{1}{(2\pi \mathbf{i})^{2}} \oint_{\mathcal C_{\langle}}dz \oint_{\mathcal{C}_{\rangle}}d\zeta\,
        \frac{e^{\frac{1}{3}z^3 +\eta_1 z^2-\xi_1 z}}{e^{\frac{1}{3}\zeta^3 +\eta_2 \zeta^2-\xi_2 \zeta}} \Psi_{u_1} \Psi_{u_2} \cdots \Psi_{u_k} \Phi_{u_{k+1}}(z,\zeta).
\end{align*}
For $u \in \R$, define the operator
\begin{equation} \label{eqn:Eu} E^{h_0}_u = I + \sum_{k=1}^{\infty} (-1)^k \int_{\R^k}du_1\ldots du_k\, \ind{u_1 > u_2 > \cdots > u_k > u}\, \Psi_{u_1}\cdots \Psi_{u_k}.\end{equation}
Define the function
\begin{equation} \label{eqn:Rh0} R^{h_0}(z,\zeta) = \int_{\R} du\, E^{h_0}_u \cdot \Phi_u(z,\zeta), \quad \Re(z) > 0, \Re(\zeta) < 0.\end{equation}
Summing the series for $\mathcal{J}_k$ with alternating signs, we see that
\begin{equation} \label{eqn:JRh0}
    \mathcal{J}^{h_0}(\xi_1,\eta_1; \xi_2,\eta_2) = \frac{1}{(2\pi \mathbf{i})^{2}} \oint_{\mathcal C_{\langle}}dz \oint_{\mathcal{C}_{\rangle}}d\zeta\,
    \frac{e^{\frac{1}{3}z^3 +\eta_1 z^2-\xi_1 z}}{e^{\frac{1}{3}\zeta^3 +\eta_2 \zeta^2-\xi_2 \zeta}}\, R^{h_0}(z,\zeta).
\end{equation}
These identities are read term by term. Section \ref{sec:rankone}
gives their absolutely convergent rank-one form, an integral over
$u\in\R$ that localises to $u\geq0$ for one-sided data.

\subsubsection{$E^{h_0}_u$ is an ordered exponential}
For $a \leq b \leq \infty$, define
\begin{equation} \label{eqn:orderedexp}
U(b,a) = \mathcal{T}\exp\Big(-\int_a^b \Psi_v\, dv\Big) := I + \sum_{k=1}^{\infty} (-1)^k \int_{b > v_1 > \cdots > v_k > a} dv_1 \cdots dv_k\; \Psi_{v_1}\cdots\Psi_{v_k}.
\end{equation}
The symbol $\mathcal T$ places larger times to the left. For commuting
operators this would be the ordinary exponential; here the order
matters. By \eqref{eqn:Eu}, $E^{h_0}_u=U(\infty,u)$.
Differentiating the series term by term in its limits gives the following properties, which characterise $U$:
\begin{equation} \label{eqn:Uode}
\begin{aligned}
U(b,b)&=I,& U(c,b)U(b,a)&=U(c,a),\\
\partial_aU(b,a)&=U(b,a)\Psi_a,&
\partial_bU(b,a)&=-\Psi_bU(b,a).
\end{aligned}
\end{equation}
The derivative in $a$ removes the last time variable; the derivative in
$b$ removes the first. Splitting the ordered integration region at an intermediate
time gives the composition rule. In particular,
\[
\partial_uE^{h_0}_u=E^{h_0}_u\Psi_u,\qquad E^{h_0}_{+\infty}=I.
\]

\subsubsection{Conjugating the operators}
The operators $\Psi_u$ are all conjugates of a single $u$-independent operator. Let $Z$ denote multiplication by $z$, let $K$ be the integral operator with kernel
$$ K(z,\zeta) = \frac{2z}{z+\zeta},$$
and let $e_u$ denote multiplication by the function
$$ \varepsilon_u(z) = e^{uz^2 - h_0(u)z}.$$
Reading off \eqref{eq:Psiu} and the definition of $\Phi_u$, we find
\begin{equation} \label{eqn:Psiconj}
\Psi_u = h_0'(u)\; e_u^{-1}\, K\, e_u, \qquad \Phi_u = e_u^{-1}\,(2Z)\,\mathbb{1}\; e_u,
\end{equation}
where $\mathbb{1}$ denotes the kernel which is identically equal to $1$. Explicitly,
$$e_u^{-1}Ke_u(z,\zeta) = \varepsilon_u(z)^{-1}K(z,\zeta)\varepsilon_u(\zeta), \quad \Phi_u(z,\zeta) = \varepsilon_u(z)^{-1}\, 2z\, \varepsilon_u(\zeta).$$

We now absorb the factors $e_u$ into the ordered exponential.

\begin{proposition} \label{prop:frame}
For $a \leq b < \infty$ define $W(b,a) = e_b\, U(b,a)\, e_a^{-1}$. Then
$$ W(b,b) = I, \qquad \partial_a W(b,a) = W(b,a)\, G_a, \qquad \text{where}\quad G_a = h_0'(a)\,(K+Z) - Z^2 .$$
Equivalently,
\begin{equation} \label{eqn:Uframe}
U(b,a) = e_b^{-1}\; \mathcal{T}\exp\Big(-\int_a^b G_v\, dv\Big)\; e_a ,
\end{equation}
where the ordered exponential of $G$ is defined as in \eqref{eqn:orderedexp}, with larger $v$ to the left.
\end{proposition}

\begin{proof}
Since $\partial_a e_a^{-1}=-(Z^2-h_0'(a)Z)e_a^{-1}$,
\eqref{eqn:Uode} and \eqref{eqn:Psiconj} give
\[
\partial_a W
=W\bigl(h_0'(a)K-Z^2+h_0'(a)Z\bigr)=WG_a.
\]
Also $W(b,b)=I$, which gives \eqref{eqn:Uframe}.
\end{proof}

Thus the profile enters the generator only through $h_0'(v)$, multiplying
the fixed operator $K+Z$. This has two useful consequences.

\begin{remark}[A line integral along the graph of $h_0$] \label{rem:connection}
Since $h_0'(v)\,dv = dh_0(v)$, the exponent in \eqref{eqn:Uframe} is
$$ -\int_a^b G_v\,dv = -\int_a^b (K+Z)\, dh_0(v) + \int_a^b Z^2\, dv,$$
which is a line integral of the operator-valued form $(K+Z)\,dh - Z^2\,du$ along the graph $\{(v,h_0(v))\}$ of the initial condition. If $K+Z$ and $Z^2$ commuted, the ordered exponential would equal
$$\exp\big(-(h_0(b)-h_0(a))(K+Z) + (b-a)Z^2\big),$$
which depends only on the endpoints of the graph. Their commutator has the following simple form:
$$ [Z^2, K+Z] = [Z^2,K] \quad\text{has kernel}\quad (z^2-\zeta^2)\,\frac{2z}{z+\zeta} = 2z^2 - 2z\zeta,$$
which is a kernel of rank two. The nonzero commutator explains why the values of $h_0$ between the endpoints can affect the ordered exponential. The rank of the displayed kernel does not give a bound on its operator norm.
\end{remark}

\begin{corollary}[Piecewise linear initial data] \label{cor:piecewiselinear}
Suppose $h_0' \equiv c$ is constant on $[a,b]$. Then
$$ U(b,a) = e_b^{-1}\, \exp\!\big(-(b-a)\,G_c\big)\, e_a, \qquad G_c = c\,(K+Z) - Z^2 .$$
Consequently, suppose $h_0$ is piecewise linear on $[u,b]$: there are points $b = v_0 > v_1 > \cdots > v_m = u$ such that $h_0' \equiv c_i$ on $(v_i, v_{i-1})$. Then
$$ U(b,u) = e_b^{-1}\, e^{-(v_0 - v_1)G_{c_1}}\, e^{-(v_1-v_2)G_{c_2}} \cdots e^{-(v_{m-1}-v_m)G_{c_m}}\, e_u .$$
\end{corollary}

\begin{proof}
On an interval where $h_0'=c$, $G_v=G_c$, so the equation
$\partial_a W=WG_c$ gives $W(b,a)=e^{-(b-a)G_c}$. For several
intervals, apply the composition rule in \eqref{eqn:Uode}; the
intermediate factors $e_{v_i}e_{v_i}^{-1}$ cancel.
\end{proof}

For a general differentiable $h_0$, this suggests approximating $U(b,u)$ by such products on successively finer partitions of $[u,b]$. As with the operator identities above, this description is initially understood term by term. In the simplest case $h_0' \equiv 0$ on $[a,b]$, we get $G_v = -Z^2$, so $W(b,a)$ is multiplication by $e^{(b-a)z^2}$ and $U(b,a) = I$, as it should be.

\subsection{Some heuristics}
\label{sec:heuristics}
The ordered exponential \eqref{eqn:Eu} suggests the inverse-operator formula
\begin{equation}\label{eqn:Euresolvent}
E^{h_0}_u=\Big(I+\int_u^\infty\Psi_v\,dv\Big)^{-1}
:=I+\sum_{k\geq1}(-1)^k\Big(\int_u^\infty\Psi_v\,dv\Big)^k.
\end{equation}
The powers integrate over all $u_i>u$, rather than ordered tuples.
To recover \eqref{eqn:Eu}, products in the wrong order would have to
vanish. For $v<w$, the intermediate integral in $\Psi_v\Psi_w$ is
\[
\frac{1}{2\pi\mathbf i}\oint d\zeta\,
\frac{2\zeta\,e^{(v-w)\zeta^2-\zeta(h_0(v)-h_0(w))}}
{(\zeta+z)(\zeta+z')}.
\]
It diverges on a vertical line. On the rays
$\{d+te^{\pm\mathbf i\theta}:t\geq0\}$, with $0<\theta<\pi/4$,
it decays, and the contour can be pushed to the right without
crossing its poles at $-z,-z'$. Assigning this value gives
$\Psi_v\Psi_w=0$. The same prescription gives $\Psi_v\Phi_u=0$
for $v<u$, and would yield
\begin{equation}\label{eqn:Rheuristic}
R^{h_0}(z,\zeta)=\Big(I+\int_\R\Psi_v\,dv\Big)^{-1}
\cdot\Big(\int_\R\Phi_u\,du\Big)(z,\zeta).
\end{equation}
This is analogous to the exact discrete calculation in Lemma
\ref{lem:seriesrep} and Proposition \ref{prop:barObarA}, where
incorrectly ordered products vanish by contour contraction.
Here, however, a proof would require compatible contours for all
compositions and convergence of the integrated operators. Nested
hyperbolas with decreasing $\Re(z^2)$ suggest a possible choice,
but the factor $e^{-h_0(v)(\zeta-z)}$ complicates the integrals for
linearly growing profiles. We therefore use
\eqref{eqn:Euresolvent}--\eqref{eqn:Rheuristic} only heuristically;
the proved formula remains the ordered series of Theorem
\ref{thm:KPZfpformula}.

\begin{example}[Narrow wedge]
Let $h_0^L(u)=-Lu$ for $u\geq0$ and $h_0^L=-\infty$ otherwise.
As $L\to\infty$, the variational formula
\eqref{eqn:KPZvariationalformula} gives
$\mathcal L(h_0^L;\eta,1)\to\mathcal L(0,0;\eta,1)$,
the Airy-two process \cite{JoDPG,PS}. The heuristic above recovers
its kernel. Integrating the exponential factors in $u$ gives,
where the integrals converge,
\[
\int_0^\infty\Psi_u(z,\zeta)\,du
=\frac{2zL}{(z+\zeta)(\zeta-z)(z+\zeta+L)},\qquad
\int_0^\infty\Phi_u(z,\zeta)\,du
=\frac{2z}{(z-\zeta)(z+\zeta+L)}.
\]
For bounded holomorphic $f$ on the right half-plane, integrate the
first kernel against $f(\zeta)$ on $d+\mathbf i\R$, with
$0<d<\Re z$. Closing to the right gives minus the residue at
$\zeta=z$, namely $-Lf(z)/(2z+L)$. Thus the inverse in
\eqref{eqn:Rheuristic} acts by multiplication by $(2z+L)/(2z)$,
and the resulting kernel factor is
\[
\frac{2z+L}{(z-\zeta)(z+\zeta+L)}
\longrightarrow\frac1{z-\zeta}.
\]
This gives the familiar extended Airy-two kernel
\[
\mathcal J^{\mathrm{nw}}(\xi_1,\eta_1;\xi_2,\eta_2)
=\frac1{(2\pi\mathbf i)^2}
\oint_{\mathcal C_\langle}dz\oint_{\mathcal C_\rangle}d\zeta\,
\frac{e^{z^3/3+\eta_1z^2-\xi_1z}}
{e^{\zeta^3/3+\eta_2\zeta^2-\xi_2\zeta}}\,
\frac1{z-\zeta};
\]
see \cite{JoDPG}.
\end{example}

\subsection{A rank-one representation of the kernel} \label{sec:rankone}
In this subsection, $h_0:\R\to\R$ is differentiable with a bounded
derivative, as in Theorem \ref{thm:KPZfpformula}. Set
\[
D=\max(1,|h_0(0)|,\|h_0'\|_\infty)<\infty.
\]
Write
\[
\mathrm{Ai}_\tau(x)=e^{2\tau^3/3+\tau x}\mathrm{Ai}(x+\tau^2),
\qquad B_u(\xi_2,\eta_2)=\mathrm{Ai}_{u-\eta_2}(\xi_2-h_0(u)).
\]
For $k\geq0$, fix $u_{k+1}=u\in\R$ and define
\begin{align} \nonumber
a_k(u)={}&\int_{u_1>\cdots>u_k>u}du_1\cdots du_k\,
\frac{1}{(2\pi\mathbf i)^{k+1}}
\oint_{\mathcal C_\langle}dz_0\prod_{i=1}^k\oint_{d+\mathbf i\R}dz_i\;
e^{z_0^3/3+(\eta_1-u_1)z_0^2-(\xi_1-h_0(u_1))z_0}\\ \label{eqn:ak}
&\quad\times\prod_{i=0}^k2z_i
\prod_{i=1}^k\frac{h_0'(u_i)
e^{(u_i-u_{i+1})z_i^2+(h_0(u_{i+1})-h_0(u_i))z_i}}
{z_i+z_{i-1}}.
\end{align}
For $k=0$ this means $a_0(u)=-2\mathrm{Ai}'_{\eta_1-u}(\xi_1-h_0(u))$.
We evaluate the contour integrals first and then the $u$-integrals.
Thus $a_k(u)$ is obtained from the integrand of $\mathcal J_k$ by
fixing $u_{k+1}=u$ and omitting the last contour integral, which
gives $B_u$.

\begin{proposition}[Rank-one form]
\label{lem:rankonerig}\label{prop:rankone}
Suppose $|\eta_i|\leq B'$ and $\xi_i\geq a$. Put
\[
\gamma_0=1,\qquad \gamma_k=\frac{\Gamma(k/6)}{\Gamma(k/2)}\ (k\geq1),
\qquad
\beta_k(u)=\gamma_k+\mathbf 1_{\{u<0\}}
\frac{(1+|u|)^{k/2}}{\Gamma(1+k/2)}.
\]
There are $C,c>0$, depending only on $a,B',D$, such that:
\begin{enumerate}
\item For $u\geq0$, $|a_k(u)|\leq C^{k+1}\gamma_ke^{-\xi_1-cu^3}$.
For $u<0$, $|a_k(u)|\leq C^{k+1}\beta_k(u)e^{-\xi_1+C|u|}$.
For $b\geq\max(u,0)$, the part with $u_1>b$ is bounded by
\[
C^{k+1}\beta_k(u)e^{-\xi_1-cu_+^3+Cu_--c(b-u_+)^3}.
\]
For $k=0$ this part is zero.
\item $A_u=\sum_{k\geq0}(-1)^ka_k(u)$ converges absolutely and
uniformly on compact subsets of $\R$, is continuous, and satisfies
$|A_u|\leq Ce^{-\xi_1-cu_+^3+Cu_-}$. Moreover,
\begin{equation}\label{eqn:rankone}
\mathcal J^{h_0}(\xi_1,\eta_1;\xi_2,\eta_2)
=\int_\R A_u(\xi_1,\eta_1)B_u(\xi_2,\eta_2)\,du,
\end{equation}
and the integral is absolutely convergent.
\item For $h_b(v)=h_0(\min(v,b))$ and $b\geq\max(u,0)$,
\[
|A^{h_b}_u-A_u|\leq C'e^{-\xi_1-cu_+^3+Cu_--c(b-u_+)^3},
\]
where $C'$ depends only on $a,B',D$.
\item With $G_v=h_0'(v)(K+Z)-Z^2$ and $\mathfrak f(z)=2z$,
the moving-frame formula is
\begin{equation}\label{eqn:Auframe}
\begin{split}
A^{h_b}_u(\xi_1,\eta_1)
={}&\frac{1}{2\pi\mathbf i}\oint_{\mathcal C_\langle}dz\,
e^{z^3/3+(\eta_1-b)z^2-(\xi_1-h_0(b))z}\\
&\hspace{12mm}\times
\left[\mathcal T\exp\left(-\int_u^bG_v\,dv\right)\mathfrak f\right](z).
\end{split}
\end{equation}
To evaluate the right side, use the series below and perform
the contour integrals in each term before summing.
It converges to $A_u$ as $b\to\infty$ by (3). If $h_0$ is
constant after $b$, it already equals $A_u$.
\end{enumerate}
\end{proposition}

%For fixed $u$, the product $A_u(\xi_1,\eta_1)B_u(\xi_2,\eta_2)$
%is a rank-one kernel: each factor depends on only one of the two
%arguments. Equation \eqref{eqn:rankone} integrates these kernels over $u$.
%The two factors supply decay at opposite ends. As $u\to+\infty$,
%$A_u$ decays like $e^{-cu^3}$, because every term contains the Airy
%factor at time $\eta_1-u_1$ with $u_1\geq u$. As $u\to-\infty$, $A_u$
%grows at most exponentially, while $B_u$ decays like
%$e^{-\frac43|u|^3}$.

\begin{remark}[One-sided data]\label{rem:rankoneonesided}
Let $h_0=-\infty$ on $(-\infty,0)$, and let $h_0$ be differentiable
with a bounded derivative on $[0,\infty)$. As noted after Theorem
\ref{thm:KPZfpformula}, the $u$-integrals in each $\mathcal J_k$ are
then restricted to $[0,\infty)$. Accordingly, $a_k(u)$ and $A_u$ are
defined only for $u\geq0$, and the integral over $u$ localises to
one side:
\[
\mathcal J^{h_0}(\xi_1,\eta_1;\xi_2,\eta_2)
=\int_0^\infty A_u(\xi_1,\eta_1)B_u(\xi_2,\eta_2)\,du .
\]
Proposition \ref{prop:rankone} holds in this setting, with $u\geq0$
throughout and $\|h_0'\|_\infty$ taken over $[0,\infty)$ in the
definition of $D$; the proof is the same, with the $u$-integrals
restricted to $[0,\infty)$.
\end{remark}

To define \eqref{eqn:Auframe}, set $\mathcal D(b,a)=e_be_a^{-1}$. In \eqref{eqn:Auframe},
expand the ordered exponential as
\[
\mathcal D(b,u)+\sum_{k\geq1}(-1)^k
\int_{b>v_1>\cdots>v_k>u}
\mathcal D(b,v_1)h_0'(v_1)K\mathcal D(v_1,v_2)\cdots
h_0'(v_k)K\mathcal D(v_k,u)\,dv.
\]
Here $\mathcal D$ accounts for $Z^2-h_0'(v)Z$, and each additional
term inserts $-h_0'(v)K$ at an ordered time. Apply the terms to
$\mathfrak f$, multiply by the exponential in \eqref{eqn:Auframe},
and integrate before summing. This defines the right side of
\eqref{eqn:Auframe} by an absolutely convergent series.

\begin{proof}
We use the contour estimates in the proof of Lemma
\ref{lem:twosideddecay}, which hold for all real
$u_1>\cdots>u_{k+1}$. There each contour is deformed to a vertical line
depending on the $u$-variables, and the contour for $z_{k+1}$ depends
only on $u_{k+1}$. The bound therefore factorises into an absolute
integral over $z_0,\ldots,z_k$, which dominates the integrand of
$a_k(u)$ with $u=u_{k+1}$, and an absolute integral over $z_{k+1}$,
which dominates $|B_u|$. By \eqref{eq:endpoints}, the latter gives
\begin{equation}\label{eqn:Bubound}
|B_u|\leq Ce^{-\xi_2+C_1u_+-c_0u_-^3}.
\end{equation}

For $k\geq1$, put $g_i=u_i-u_{i+1}$ and $T=\sum_ig_i=u_1-u$. By
\eqref{eq:endpoints} and the estimates for the intermediate contours,
the absolute integral over $z_0,\ldots,z_k$ is at most
\[
C^{k+1}e^{-\xi_1-c_0(u_1)_+^3+C_1(u_1)_-+(D/2)\sum_i\sqrt{g_i}}
\prod_i g_i^{-1/2},
\]
and $\sum_i\sqrt{g_i}\leq\sqrt{kT}\leq(k+T)/2$.

Suppose first that $u\geq0$. Then $u_1\geq0$, and $(u+T)^3\geq u^3+T^3$
gives the bound
\[
C^{k+1}e^{-\xi_1-c_*(u^3+T^3)}\prod_i g_i^{-1/2}.
\]
By \eqref{eqn:dirichlet} and \eqref{eqn:gammacube}, the integral
of $e^{-c_*T^3}\prod_ig_i^{-1/2}$ over the gaps is
$\pi^{k/2}\Gamma(k/2)^{-1}\tfrac13c_*^{-k/6}\Gamma(k/6)\leq C^k\gamma_k$.
On $u_1>b$ we have $T>b-u$; split off $e^{-c_*(b-u)^3/2}$.
This proves (1) for $u\geq0$ and $k\geq1$.

Suppose now that $u<0$. Then $(u_1)_-\leq|u|$, and
$T\leq|u|+(u_1)_+$. Absorbing $e^{D(u_1)_+/4}$ into the cubic
term, the bound becomes
\[
C^{k+1}e^{-\xi_1+C|u|-c_*(u_1)_+^3}\prod_i g_i^{-1/2}.
\]
Apply \eqref{eqn:dirichlet} with all $\alpha_i=\frac12$, and split
according to $T\leq|u|$ or $T>|u|$. The first range contributes
$\pi^{k/2}|u|^{k/2}/\Gamma(1+k/2)$, as in \eqref{eqn:gapsimplex}.
In the second, put $s=T-|u|=u_1$. Then
$(s+|u|)^{k/2-1}\leq 2^{k/2}(s^{k/2-1}+|u|^{k/2-1})$ for $k\geq2$,
and $(s+|u|)^{-1/2}\leq s^{-1/2}$ for $k=1$. By
\eqref{eqn:gammacube}, this range contributes at most
$C^k\Gamma(k/2)^{-1}(\Gamma(k/6)+|u|^{k/2-1})$, and
$|u|^{k/2-1}/\Gamma(k/2)\leq k(1+|u|)^{k/2}/\Gamma(1+k/2)$.
Absorbing the factor $k$ into $C^k$, this proves
$|a_k(u)|\leq C^{k+1}\beta_k(u)e^{-\xi_1+C|u|}$. On $u_1>b\geq0$,
split off $e^{-c_*b^3/2}$ from $e^{-c_*u_1^3}$. This proves (1) for
$u<0$. For $k=0$, the endpoint estimate alone gives the bound.

By Stirling's formula, $\sum_kC^{k+1}\gamma_k<\infty$ and
\[
\sum_{k\geq0}C^{k+1}\frac{(1+|u|)^{k/2}}{\Gamma(1+k/2)}
\leq Ce^{C|u|}.
\]
Hence the series for $A_u$ converges absolutely, uniformly on compact
sets, and satisfies the stated bound on $|A_u|$, after increasing $C$.

It remains to prove that each $a_k$ is continuous; continuity of $A_u$
then follows from the locally uniform convergence. For $k=0$ this is
clear, since $a_0(u)=-2\mathrm{Ai}'_{\eta_1-u}(\xi_1-h_0(u))$ and $h_0$
is continuous. Let $k\geq1$. For $u_1>\cdots>u_k>u$, let
$\Theta_k(u_1,\ldots,u_k;u)$ be the contour integral in \eqref{eqn:ak}
with the factors $h_0'(u_i)$ removed, so that the integrand of $a_k(u)$
is $\prod_ih_0'(u_i)\,\Theta_k(u_1,\ldots,u_k;u)$.

First, $\Theta_k$ is continuous on the open set of ordered tuples.
Fix such a tuple and a neighbourhood of it on which every gap is at
least $\delta>0$. By Cauchy's theorem, on this neighbourhood we may take
$z_0\in p+\mathbf i\R$ with a fixed $p$ satisfying $p+\eta_1-u_1\geq1$,
and $z_i\in d+\mathbf i\R$ with a fixed $d>0$, for $1\leq i\leq k$.
The poles at $z_i=-z_{i-1}$ lie in the left half plane and are not
crossed. On these contours the integrand is continuous in the
$u$-variables, because $h_0$ is continuous, and it is dominated by
$e^{-t_0^2-\delta\sum_it_i^2}$ times a polynomial in $|t_0|,\ldots,|t_k|$,
uniformly on the neighbourhood. Dominated convergence gives the claim.

Second, $|\Theta_k|$ satisfies the first bound displayed after
\eqref{eqn:Bubound}, since $|h_0'|\leq D$ was the only property of the
factors $h_0'(u_i)$ used there. Substitute $u_i=u+s_i$, so that
\[
a_k(u)=\int_{\Delta}\prod_{i=1}^kh_0'(u+s_i)\,
\Theta_k(u+s;u)\,ds,\qquad
\Delta=\{s_1>\cdots>s_k>0\},
\]
where $u+s=(u+s_1,\ldots,u+s_k)$. The gaps $g_i=s_i-s_{i+1}$, with
$s_{k+1}=0$, do not depend on $u$. If $|u'-u|\leq1$, then
$(u'+s_1)_-\leq|u|+1$ and $(u'+s_1)_+\geq(s_1-|u|-1)_+$. Hence
$|\Theta_k(u'+s;u')|$ is bounded by
\begin{equation}\label{eqn:Thetadom}
m(s)=C^{k+1}e^{-\xi_1+C_1(|u|+1)-c_0(s_1-|u|-1)_+^3
+(D/2)\sum_i\sqrt{g_i}}\prod_{i=1}^kg_i^{-1/2},
\end{equation}
which does not depend on $u'$. Since $\sum_i\sqrt{g_i}\leq(k+s_1)/2$ and $s_1=\sum_ig_i$,
\eqref{eqn:dirichlet} reduces $\int_\Delta m$ to a multiple of
$\int_0^\infty T^{k/2-1}e^{DT/4-c_0(T-|u|-1)_+^3}\,dT<\infty$.
Thus $m\in L^1(\Delta)$.

Now let $u'\to u$ and put $\epsilon=u'-u$. Write
$a_k(u')-a_k(u)=I_1+I_2$, where
\begin{align*}
I_1&=\int_\Delta\prod_ih_0'(u'+s_i)
\big[\Theta_k(u'+s;u')-\Theta_k(u+s;u)\big]\,ds,\\
I_2&=\int_\Delta\Big[\prod_ih_0'(u'+s_i)-\prod_ih_0'(u+s_i)\Big]
\Theta_k(u+s;u)\,ds.
\end{align*}
The integrand of $I_1$ tends to zero pointwise on $\Delta$, by
continuity of $\Theta_k$, and is bounded by $2D^km(s)$. Dominated
convergence gives $I_1\to0$. The term $I_2$ involves only the bounded
measurable function $h_0'$, so we move the shift onto $\Theta_k$.
Let $\varphi(s)=\mathbf 1_\Delta(s)\Theta_k(u+s;u)$, so that
$\varphi\in L^1(\R^k)$ with $|\varphi|\leq m$. Let $\mathbf 1=(1,\ldots,1)$.
Substituting $s\mapsto s-\epsilon\mathbf 1$ in the first part of $I_2$
gives
\[
I_2=\int_{\R^k}\prod_ih_0'(u+s_i)
\big[\varphi(s-\epsilon\mathbf 1)-\varphi(s)\big]\,ds,
\qquad
|I_2|\leq D^k\|\varphi(\cdot-\epsilon\mathbf 1)-\varphi\|_{L^1(\R^k)}.
\]
The right side tends to zero by continuity of translation in
$L^1(\R^k)$. Thus $a_k$ is continuous, also when $h_0'$ is
discontinuous, and so is $A_u$.

The last Airy integral in $\mathcal J_k$ is $B_u$. The full integrand of
$\mathcal J_k$ is absolutely integrable on the contours above, so
Fubini's theorem gives $\mathcal J_k=\int_\R a_k(u)B_u\,du$. By (1)
and \eqref{eqn:Bubound},
\[
\sum_{k\geq0}\int_\R|a_k(u)B_u|\,du
\leq C\int_0^\infty e^{-cu^3+C_1u}\,du
+C\int_{-\infty}^0e^{C|u|-c_0|u|^3}\,du<\infty .
\]
Summing over $k$ under the integral proves (2).

The same estimates apply to $h_b$, which is constant after $b$;
its derivative is understood almost everywhere, and the constants
are unchanged since $h_b(0)=h_0(0)$ and $|h_b'|\leq|h_0'|$. Its terms
agree with those of $h_0$ on $u_1<b$ and vanish on $u_1>b$ for
$k\geq1$. Summing the tail bounds in (1) proves (3).
Finally, in each term of the series for \eqref{eqn:Auframe},
the factors $e_v^{\pm1}$ cancel by \eqref{eqn:Psiconj}.
After contour integration the result is
exactly $(-1)^ka_k(u)$ restricted to $u_1<b$ for $k\geq1$;
the zeroth term is $a_0(u)$.
Part (1) also proves absolute convergence of this series,
establishing (4).
\end{proof}

\section{Identification with the Brownian scattering operator} \label{sec:MQRbridge}

In this section we prove Theorem \ref{thm:MQRbridge} and then apply the
finite-time construction to half-parabolic initial data.
Except in the finite-time construction and Section \ref{sec:parabolaexample}, $h_0=-\infty$ on $(-\infty,0)$ and
$h_0$ is differentiable with a bounded derivative on $[0,\infty)$. Put $D = \max(|h_0(0)|, ||h_0'||_{\sup})$, as in Lemma \ref{lem:twosideddecay}, so that $|h_0(t)| \leq D(1+t)$ for $t \geq 0$. Accordingly, Proposition \ref{prop:rankone} is used in the one-sided form of Remark \ref{rem:rankoneonesided}: all its statements concern $u\geq0$, and $\mathcal J^{h_0}=\int_0^\infty A_uB_u\,du$. Let $B$ be a Brownian motion with generator $\partial^2$, that is, $\mathbb{E}[B(t)^2] = 2t$. Recall the kernel $\mathcal{S}_\eta$ from \eqref{eqn:Seta},
$$\mathcal{S}_\eta(v,\xi) = e^{\frac23\eta^3 + \eta(\xi - v)}\,\mathrm{Ai}(\xi - v + \eta^2),$$
which is the kernel of $e^{\eta\partial^2 + \frac13\partial^3}$. For fixed $\xi$ and $\eta$, the function $(u,v) \mapsto \mathcal{S}_{\eta - u}(v,\xi)$ solves the backward heat equation
\begin{equation} \label{eqn:Sharmonic}
(\partial_u + \partial_v^2)\,\mathcal{S}_{\eta-u}(v,\xi) = 0.
\end{equation}
Consequently, $t \mapsto \mathcal{S}_{\eta-t}(B(t),\xi)$ is a local martingale.

For $u \geq 0$ and $v \in \R$, start $B$ from $B(u) = v$, and let
$$\tau = \inf\{t \geq u : B(t) \leq h_0(t)\}$$
be the first time at which $B$ is at or below the graph of $h_0$. Thus $\tau = u$ if $v \leq h_0(u)$. Define the \emph{hitting functional} and its difference from $\mathcal S_{\eta-u}$ by
\begin{equation} \label{eqn:HN}
H^\eta_u(v,\xi) = \mathbb{E}_{(u,v)}\big[\mathcal{S}_{\eta-\tau}(B(\tau),\xi);\,\tau < \infty\big], \qquad N^\eta_u(v,\xi) = \mathcal{S}_{\eta-u}(v,\xi) - H^\eta_u(v,\xi).
\end{equation}
Here $\mathbb{E}_{(u,v)}$ refers to $B(u) = v$. At $u = 0$, $H^\eta_0$ is the kernel of the Brownian hitting operator of $\mathrm{hypo}(h_0)$ that appears in \cite{MQR}; we denote it by $S^{\mathrm{hypo}(h_0)}_\eta = H^\eta_0$.
Here $\mathrm{hypo}(h_0)$ is the set of points on or below the graph of $h_0$. Note that $N^\eta_u(v,\xi) = 0$ for $v \leq h_0(u)$. 

\subsection{Proof guide}
Fix $\xi_1,\eta_1,\xi_2,\eta_2$. The proof starts from the rank-one
representation of Proposition \ref{prop:rankone}, in the one-sided
form of Remark \ref{rem:rankoneonesided},
\[
\mathcal J^{h_0}(\xi_1,\eta_1;\xi_2,\eta_2)=\int_0^\infty A_u B_u\,du,
\qquad A_u=A_u(\xi_1,\eta_1),\quad B_u=B_u(\xi_2,\eta_2),
\]
and compares it with
\[
R(u)=\int_{\R} H_u^{\eta_1}(v,\xi_1)\,\mathcal S_{u-\eta_2}(v,\xi_2)\,dv =
\int_{\R} \mathbb{E}_{B(u)=v}\big[\mathcal{S}_{\eta-\tau}(B(\tau),\xi);\,\tau < \infty\big] \, S_{u-\eta_2}(v,\xi_2)\,dv .
\]
We show that $R'(u)=-A_uB_u$ and $R(u)\to0$ as $u\to\infty$. Then
\[
\mathcal J^{h_0}(\xi_1,\eta_1;\xi_2,\eta_2)
=R(0)-\lim_{u\to\infty}R(u)=R(0)
=\big((S^{\mathrm{hypo}(h_0)}_{\eta_1})^*\mathcal S_{-\eta_2}\big)(\xi_1,\xi_2),
\]
which is Theorem \ref{thm:MQRbridge}. We work with $H$ rather than
$N=\mathcal S-H$ because $H$ decays like $e^{-c|v|^{3/2}}$
(Lemma \ref{lem:compacttimebounds}), so all associated integrals converge
absolutely.

The identity \eqref{eqn:MQRbridge} has a simple interpretation in terms of Brownian paths.
Think of $\mathcal S_{u-\eta_2}(\cdot,\xi_2)$, which solves the forward
heat equation in $u$, as the density at time $u$ of paths coming from
the $\xi_2$ side, and of the martingale
$\mathcal S_{\eta_1-t}(B(t),\xi_1)$ as the weight they carry to the
$\xi_1$ side. Then $R(u)$ is the total weight of the paths that touch
$\mathrm{hypo}(h_0)$ at some time after $u$. Both sides of
\eqref{eqn:MQRbridge} add up the weight of paths that touch the graph,
but they organise these paths differently.
\begin{itemize}
\item The scattering kernel organises them by the \emph{first} time they
touch the graph. The path avoids the graph until the hitting time
$\tau$, and then receives the weight $\mathcal S_{\eta_1-\tau}(B(\tau),\xi_1)$;
by the martingale property, the path moves freely after $\tau$.
\item The rank-one representation organises them by the \emph{last} time
they touch the graph. The path moves freely from time $+\infty$ until it reaches the graph
at $(u,h_0(u))$, which gives the explicit factor
$B_u=\mathcal S_{u-\eta_2}(h_0(u),\xi_2)$, and then avoids the graph
forever after. The factor $A_u$ is the corresponding rate of escape
from the graph.
\end{itemize}
The two pictures are time reversals of each other: reversing the
direction of time turns the first touch into the last touch, and
exchanges the roles of the $\xi_1$ and $\xi_2$ sides. Accordingly, the
explicit Airy factor sits on the $\xi_1$ side in the first picture and
on the $\xi_2$ side in the second. In this language, $R(u)-R(u')$ is
the weight of the paths whose last touch lies in $[u,u')$, and the
identity $R'(u)=-A_uB_u$ expresses the last-touch decomposition.

To prove $R'(u)=-A_uB_u$, the key identity is that $A_u$ is the derivative of $N$ at the graph:
\[
A_u(\xi_1,\eta_1)=\partial_v N^{\eta_1}_u(v,\xi_1)\big|_{v=h_0(u)+}.
\]
$N$ can also be seen as the expectation for Brownian motion killed on hitting the
graph (Lemma \ref{lem:optstop}), that is, the weight of paths that avoid the graph. The proof then proceeds in five steps.
\begin{enumerate}
\item \emph{Finite interval.} For $h_0$ frozen after time $b$,
Proposition \ref{prop:finiteconstruction} constructs the ordered series
as a function $g$ of the spatial variable, takes its odd part $s_b$,
and identifies $s_b$ with a killed Brownian expectation whose
derivative at the graph is $A_u^{h_b}$.
\item \emph{Removing the truncation.} The function $s_b$ differs from
$N$ by a reflected terminal term and the tail of the hitting
functional. Both are at most $\epsilon_b\,\mathbb P(\tau>b)$, where
$\epsilon_b$ decays like $e^{-4b^3/3}$ (Lemmas \ref{lem:airybelowline},
\ref{lem:optstop} and \ref{lem:Hcontinuity}). Together with
Lemma \ref{lem:neargraph} and the convergence $A^{h_b}_u\to A_u$ of
Proposition \ref{prop:rankone}, this gives the key identity
(Proposition \ref{prop:Aflux}).
\item \emph{A source term at the graph.} Extending $N$ by zero below
the graph, its derivative jumps by $A_u$ there. Hence, in distributions,
\[
(\partial_u+\partial_v^2)H_u=-A_u\,\delta_{h_0(u)}.
\]
\item \emph{The derivative of $R$.} Pair this equation with
$\mathcal S_{u-\eta_2}$, which solves the forward heat equation. The
interior terms cancel, and the source contributes
$-A_u\,\mathcal S_{u-\eta_2}(h_0(u),\xi_2)=-A_uB_u$. Cutoffs in $v$ are
removed using the bounds of Lemma \ref{lem:compacttimebounds}, and the
continuity of Lemma \ref{lem:Hcontinuity} allows integration in $u$.
\item \emph{The limit.} Lemma \ref{lem:hittingpairing} gives
$R(u)\to0$ as $u\to\infty$.
\end{enumerate}
Section \ref{sec:dyson} explains the series as successive corrections
to the method of images; it is not needed for the proof.

\subsection{The ordered series on a finite interval}\label{sec:finiteconstruction}
For this subsection, it is enough that $h_0$ be differentiable
with a bounded derivative on $[0,b]$. The same construction applies
to Lipschitz profiles, using the derivative almost everywhere.
Write $h=h_0$ on $[0,b]$, $h_b(t)=h(\min(t,b))$, and
\[
G(u,w)=\mathcal S_{\eta-u}(h(u)+w,x),\qquad
\mathcal Kf(w)=2\mathbf1_{\{w>0\}}f'(-w).
\]
For $0\leq u<r\leq b$, set
\[
P_{u,r}f(w)=\int_\R q_{r-u}(y-w+h(r)-h(u))f(y)\,dy,
\qquad q_t(y)=\frac{e^{-y^2/(4t)}}{\sqrt{4\pi t}}.
\]
These are the transition operators of Brownian motion after
subtracting the graph. The Gaussian integral gives
$P_{u,r}G(r,\cdot)=G(u,\cdot)$.

\begin{proposition}[Finite-interval construction]\label{prop:finiteconstruction}
Define
\[
g_0(u,w)=G(u,w),\qquad
g_k(u,w)=\int_u^b h'(r)\big[P_{u,r}\mathcal K(g_{k-1}(r,\cdot))\big](w)\,dr
\quad(k\geq1).
\]
The operators act on the $w$-variable, with $x,\eta$ fixed;
we also write $g_k(u)=g_k(u,\cdot)$.
Then $g=\sum_{k\geq0}(-1)^kg_k$ and its first derivative in $w$
converge locally uniformly on $[0,b]\times\R$. Both are continuous,
and
\begin{equation}\label{eqn:finiteA}
2\left.\partial_w g(u,w)\right|_{w=0}=A_u^{h_b}(x,\eta).
\end{equation}
The function $s_b(u,w)=g(u,w)-g(u,-w)$, $w\geq0$, vanishes at
$w=0$ and satisfies
\begin{equation}\label{eqn:finitekilled}
s_b(u,w)=\mathbb E_{(u,h(u)+w)}\big[\mathcal S_{\eta-b}(B(b),x)-\mathcal S_{\eta-b}(2h(b)-B(b),x);\,\tau>b\big].
\end{equation}
In particular, $\left. \partial_ws_b(u,w)\right|_{w=0}=A_u^{h_b}$.
\end{proposition}

\begin{proof}
Put $D_b=\|h'\|_{\infty,[0,b]}$ and choose $a>b+|\eta|+1$.
Use the norms
\[
\|f\|_{a,0}=\sup_{w\in\R}e^{-aw}|f(w)|,\qquad
\|f\|_{a,1}=\sup_{w\in\R}e^{-aw}(|f(w)|+|f'(w)|).
\]
The Airy function bounds give
$M=\sup_{0\leq u\leq b}\|G(u,\cdot)\|_{a,1}<\infty$.
Completing the square in the Gaussian integral gives
\[
\int_\R q_t(z)e^{az}\,dz=e^{a^2t}.
\]
Writing $t=r-u$ and $\delta=h(r)-h(u)$, this identity and the
same calculation with $|q_t'(z)|=|z|q_t(z)/(2t)$ give
\[
\|P_{u,r}F\|_{a,0}\leq e^{a^2t-a\delta}\|F\|_{a,0},\qquad
\|\partial_wP_{u,r}F\|_{a,0}
\leq e^{a^2t-a\delta}\left(a+\frac1{\sqrt{\pi t}}\right)
\|F\|_{a,0}.
\]
Also $\|\mathcal Kf\|_{a,0}\leq2\|f\|_{a,1}$. Since
$|\delta|\leq D_bt$, it follows that
\begin{equation}\label{eqn:finiteheatbound}
\|P_{u,r}\mathcal Kf\|_{a,1}
\leq C(r-u)^{-1/2}\|f\|_{a,1},
\end{equation}
with $C$ depending only on $a,b,D_b$. Iterating this estimate and
integrating over the ordered simplex with \eqref{eqn:gapsimplex} gives
\begin{equation}\label{eqn:finitepicardbound}
\|g_k(u)\|_{a,1}
\leq M\,\frac{(CD_b\sqrt\pi)^k(b-u)^{k/2}}
{\Gamma(1+k/2)}.
\end{equation}
This proves convergence of the series and its first derivative.
We give the details of continuity in $u$. For $k\geq1$, put
$M_{k-1}=\sup_{0\leq r\leq b}\|g_{k-1}(r)\|_{a,1}<\infty$,
by \eqref{eqn:finitepicardbound}. The part of the defining integral
next to its lower endpoint satisfies, by \eqref{eqn:finiteheatbound},
\[
\left\|\int_u^{\min(u+\varepsilon,b)}
h'(r)P_{u,r}\mathcal K g_{k-1}(r)\,dr\right\|_{a,1}
\leq CD_bM_{k-1}\int_0^\varepsilon t^{-1/2}\,dt
=2CD_bM_{k-1}\sqrt\varepsilon.
\]
Thus this part tends to zero uniformly in $u$.

For the remaining part, fix $u<b$ and $0<\varepsilon<b-u$,
and compare $u'$ with $u$, using the common lower endpoint
$u+\varepsilon$. If $|u'-u|<\varepsilon/2$, the omitted part
for $u'$ has length at most $3\varepsilon/2$, so the same
estimate applies. For $r\geq u+\varepsilon$, write
\[
t=r-u,\quad t'=r-u',\qquad
\delta=h(r)-h(u),\quad\delta'=h(r)-h(u').
\]
For every $F$ with $\|F\|_{a,0}<\infty$, the Gaussian kernel
formula and its derivative in $w$ give
\[
\begin{split}
\|P_{u',r}F-P_{u,r}F\|_{a,1}
\leq\|F\|_{a,0}\int_\R e^{az}\big(&
|q_{t'}(z+\delta')-q_t(z+\delta)|\\
&+|q'_{t'}(z+\delta')-q'_t(z+\delta)|\big)\,dz.
\end{split}
\]
Here the primes on $q$ denote derivatives in its argument.
As $u'\to u$, continuity of $h$ gives $t'\to t$ and
$\delta'\to\delta$. Since $t,t'\geq\varepsilon/2$ and all
parameters are bounded, the integrand is bounded by
$C_\varepsilon(1+|z|)e^{az-c_\varepsilon z^2}$, uniformly in
$r\in[u+\varepsilon,b]$. This bound is integrable. Dominated
convergence therefore shows that the displayed integral tends to
zero. Apply this with $F=\mathcal K g_{k-1}(r)$, whose
$\|\cdot\|_{a,0}$ norm is at most $2M_{k-1}$, and then use
dominated convergence in $r$. The parts over $[u+\varepsilon,b]$
converge in $\|\cdot\|_{a,1}$. Letting $\varepsilon\downarrow0$
proves continuity in $u$ for each $g_k$ and its first derivative in $w$. At $u=b$, the first estimate applies to the entire
integral and gives convergence to zero for $k\geq1$.

For fixed $u$, continuity in $w$ of each term and its first
derivative in $w$ follows in the same way: remove the part
$r-u<\varepsilon$ and use continuity of the Gaussian kernels
on the remainder. The term $g_0=G$ is jointly continuous together
with its first derivative in $w$. The uniform summability in
\eqref{eqn:finitepicardbound} now gives joint continuity of $g$
and $\partial_w g$, including at $w=0$ and $u=b$. The argument
uses only boundedness and measurability of $h'$ and continuity
of $h$, so it also applies to Lipschitz profiles.

We next compare with the contour series $A_u$; recall \eqref{eqn:ak}. If
\[
f(w)=\frac1{2\pi\mathbf i}\oint_{c+\mathbf i\R}\alpha(z)e^{wz}\,dz,
\]
Gaussian inversion gives, for $r>u$,
\begin{equation}\label{eqn:heatdictionary}
\begin{split}
P_{u,r}\mathcal Kf(w)
={}&\frac1{(2\pi\mathbf i)^2}
\oint_{c+\mathbf i\R}dz\oint_{d+\mathbf i\R}d\zeta\,
\alpha(z)\frac{2z}{z+\zeta}\\
&\hspace{10mm}\times
e^{(r-u)\zeta^2+(w-h(r)+h(u))\zeta}.
\end{split}
\end{equation}
Here $c,d>0$, and both vertical contours are oriented upwards.
Indeed, differentiating the contour representation of $f$ and
then evaluating at $-y$ gives
\[
f'(-y)=\frac1{2\pi\mathbf i}\oint_{c+\mathbf i\R}
z\alpha(z)e^{-yz}\,dz.
\]
Substitute this expression into
\[
P_{u,r}\mathcal Kf(w)
=\int_0^\infty q_{r-u}(y-w+h(r)-h(u))\,2f'(-y)\,dy,
\]
and use $\int_0^\infty e^{-y(z+\zeta)}dy=(z+\zeta)^{-1}$.
In our application,
$f(w)=G(r,w)=\mathrm{Ai}_{\eta-r}(x-h(r)-w)$.
Choose all contours on $c+\mathbf i\R$, with $c>b+|\eta|+1$.
At strictly ordered values of the integration variables,
all contour and $y$ integrals are absolutely convergent, so
Fubini applies. The first contour may then be deformed to
$\mathcal C_\langle$ without crossing a pole.

To see explicitly how this identifies the terms, write
\[
F_r(z)=e^{z^3/3+(\eta-r)z^2-(x-h(r))z},
\qquad
G(r,w)=\frac1{2\pi\mathbf i}\oint F_r(z)e^{wz}\,dz.
\]
For the first correction, \eqref{eqn:heatdictionary} gives
\[
\begin{split}
g_1(u,w)
={}&\int_u^b h'(r)\,dr\,
\frac1{(2\pi\mathbf i)^2}\oint dz_0\oint dz_1\,
F_r(z_0)\frac{2z_0}{z_0+z_1}\\
&\hspace{8mm}\times
e^{(r-u)z_1^2+(h(u)-h(r))z_1}e^{wz_1}.
\end{split}
\]
The contours are the upward vertical lines chosen above.
Applying $2\partial_w$ and setting $w=0$ replaces $e^{wz_1}$
by $2z_1$. The resulting contour expression is precisely
$a_1^{h_b}(u)$ in \eqref{eqn:ak}, so
$2\left.\partial_wg_1(u,w)\right|_{w=0}=a_1^{h_b}(u)$.

For general $k$, expanding the recursion for $g_k$ gives
\[
\begin{split}
g_k(u)
={}&\int_{u<r_1<\cdots<r_k<b}
\prod_{j=1}^k h'(r_j)\,
P_{u,r_1}\mathcal K P_{r_1,r_2}\mathcal K\cdots\\
&\hspace{25mm}\cdots
P_{r_{k-1},r_k}\mathcal K G(r_k,\cdot)\,
dr_1\cdots dr_k.
\end{split}
\]
Apply \eqref{eqn:heatdictionary} from right to left, first to
$P_{r_{k-1},r_k}\mathcal K G(r_k,\cdot)$, and then to each
remaining pair $P\mathcal K$. Relabel the integration variables by
$u_i=r_{k+1-i}$ for $1\leq i\leq k$, and set $u_{k+1}=u$.
Thus $b>u_1>\cdots>u_k>u$. Each application introduces a
new variable $z_i$ and the factor
\[
\frac{2z_{i-1}}{z_{i-1}+z_i}
e^{(u_i-u_{i+1})z_i^2+
             (h(u_{i+1})-h(u_i))z_i}.
\]
After all $k$ applications the remaining dependence on $w$ is
$e^{wz_k}$. Applying $2\partial_w$ at zero supplies the factor
$2z_k$, so the numerator becomes
\[
\left(\prod_{i=1}^k2z_{i-1}\right)2z_k
=\prod_{i=0}^k2z_i.
\]
All factors now agree with \eqref{eqn:ak}, with $u_1<b$.
This is exactly the restriction for $h_b$, whose derivative
vanishes after $b$. Hence
\[
2\left.\partial_wg_k(u,w)\right|_{w=0}=a_k^{h_b}(u).
\]
The identity also holds for $k=0$, since
$2\left.\partial_wG(u,w)\right|_{w=0}=-2\mathrm{Ai}'_{\eta-u}(x-h(u))$.
Here the contour integrals are evaluated at strictly ordered values of the $u_i$
before integrating in these variables.

Finally, \eqref{eqn:finitepicardbound} gives
$\sum_{k\geq0}\|g_k(u)\|_{a,1}<\infty$, uniformly for
$u\in[0,b]$. Since this norm controls both the function and
its first derivative, we may differentiate the series for $g$
and evaluate it at zero:
\[
2\left.\partial_w g(u,w)\right|_{w=0}
=\sum_{k\geq0}(-1)^k\,2\left.\partial_wg_k(u,w)\right|_{w=0}
=\sum_{k\geq0}(-1)^ka_k^{h_b}(u)
=A_u^{h_b}.
\]
This proves \eqref{eqn:finiteA}.

Summing the recursion for $g_k$ gives
\[
g(u)=G(u)-\int_u^b h'(r)P_{u,r}\mathcal K g(r)\,dr.
\]
Suppose first that $h$ is smooth on $[0,b]$. We claim that,
in distributions,
\begin{equation}\label{eqn:backwardrigorous}
\mathcal Lg=h'(u)\mathcal Kg,\qquad
\mathcal L=\partial_u+\partial_w^2-h'(u)\partial_w.
\end{equation}
Indeed, direct differentiation of the Gaussian kernel gives
$\mathcal L(P_{u,r}F)=0$ for $u<r$, and
\eqref{eqn:Sharmonic} gives $\mathcal LG=0$.
Put $F(r,w)=h'(r)\mathcal Kg(r,w)$ and
\[
V_\varepsilon(u,w)
=\int_{u+\varepsilon}^b
[P_{u,r}F(r,\cdot)](w)\,dr,\qquad u<b-\varepsilon.
\]
The difference $r-u$ is bounded below by $\varepsilon$, so differentiation
under the integral is justified by the Gaussian bounds. Only the
lower endpoint contributes, giving
\[
\mathcal LV_\varepsilon(u,w)
=-[P_{u,u+\varepsilon}F(u+\varepsilon,\cdot)](w).
\]
By \eqref{eqn:finiteheatbound}, $V_\varepsilon\to G-g$ locally
uniformly as $\varepsilon\downarrow0$. The Gaussian on the
right is an approximate identity, and
$h(u+\varepsilon)-h(u)\to0$. Since $h'$ is continuous and
$\partial_wg$ is jointly continuous, the right-hand side converges
to $-F$ locally in $L^1$, including across the possible jump of
$F$ at $w=0$. The exponential bounds on $F$ control the Gaussian
tails in this assertion. Testing against a smooth compactly
supported function and passing to the limit therefore gives
$\mathcal L(G-g)=-F$, proving \eqref{eqn:backwardrigorous}.
On $w>0$, the reflection $\widehat g(u,w)=g(u,-w)$ satisfies
$\mathcal L\widehat g=2h'(u)(\partial_w g)(u,-w)=\mathcal Lg$.
Hence, in distributions,
\begin{equation}\label{eqn:sbbackward}
\partial_us_b+\partial_w^2s_b-h'(u)\partial_ws_b=0,
\qquad 0<u<b,\quad w>0.
\end{equation}
Also $s_b(u,0)=0$ and $s_b(b,w)=G(b,w)-G(b,-w)$. The change of variables $v=h(u)+w$ is a
smooth diffeomorphism, so
$\bar s_b(u,v)=s_b(u,v-h(u))$ solves
$(\partial_u+\partial_v^2)\bar s_b=0$ in distributions on
$\{0<u<b,\ v>h(u)\}$.

For general $h$, with $h'$ only bounded and measurable, extend $h$
by constants outside $[0,b]$ and mollify it. This gives smooth
$h_n$ with $\|h_n'\|_\infty\leq D_b$, $h_n\to h$ uniformly on
$[0,b]$, and $h_n'\to h'$ almost everywhere. The estimates above
depend on $h$ only through $D_b$. The kernels of $P_{u,r}$ depend
continuously on $h(r)-h(u)$, so dominated convergence in the
iterated integrals shows that each $g_k$, and its first derivative in $w$, converges locally uniformly when $h$ is replaced by
$h_n$. By \eqref{eqn:finitepicardbound}, the same holds for $g$.
Hence $\bar s_b^{(n)}\to\bar s_b$ locally uniformly. Let $\phi$ be
a smooth function with compact support in $\{0<u<b,\ v>h(u)\}$.
Its support lies in $\{v>h_n(u)\}$ for all large $n$, so
\[
\int\!\!\int\bar s_b\,(-\partial_u\phi+\partial_v^2\phi)\,du\,dv
=\lim_{n\to\infty}\int\!\!\int\bar s_b^{(n)}\,
(-\partial_u\phi+\partial_v^2\phi)\,du\,dv=0.
\]
Thus $\bar s_b$ solves the heat equation in distributions on
$v>h(u)$, and interior regularity for the heat equation makes it
smooth there. It is continuous at the graph and at $u=b$
and has at most exponential growth, by the weighted estimates.
Fix $0<u<b$ and $v=h(u)+w$ with $w>0$. For all sufficiently
large $n$, define
\[
\sigma_n=(b-1/n)\wedge
\inf\{t\geq u:B(t)-h(t)\leq1/n
                  \text{ or }|B(t)|\geq n\}.
\]
Before $\sigma_n$, the path $(t,B(t))$ stays in a compact subset
of the region where $\bar s_b$ is smooth. Since $B$ has quadratic
variation $2t$, It\^o's formula and the backward heat equation give
\[
\bar s_b(\sigma_n,B(\sigma_n))
=\bar s_b(u,v)
+\int_u^{\sigma_n}\partial_v\bar s_b(t,B(t))\,dB(t).
\]
The derivative is bounded on this compact set, so the stochastic
integral is square integrable and has mean zero. Hence
\[
\bar s_b(u,v)
=\mathbb E_{(u,v)}[\bar s_b(\sigma_n,B(\sigma_n))].
\]
For $u=0$, apply the same stopped formula starting at
$\varepsilon\wedge\sigma_n$ and let $\varepsilon\downarrow0$;
continuity and boundedness on the stopped region give this
identity at zero as well.

Continuity of $B$ and $h$ gives $\sigma_n\uparrow\tau\wedge b$.
Moreover, the weighted estimates above imply
\[
|\bar s_b(\sigma_n,B(\sigma_n))|
\leq C\exp\left(a\sup_{u\leq t\leq b}|B(t)|\right).
\]
The right side is integrable, since the reflection principle
gives Gaussian tails for the Brownian supremum on a finite
interval. Dominated convergence and continuity up to the graph
and at $u=b$ therefore give
\[
\bar s_b(u,v)
=\mathbb E_{(u,v)}
[\bar s_b(\tau\wedge b,B(\tau\wedge b))].
\]
On $\{\tau<b\}$ the value is zero because $B(\tau)=h(\tau)$.
On $\{\tau>b\}$ it is
$G(b,B(b)-h(b))-G(b,h(b)-B(b))$.
On $\{\tau=b\}$ both arguments are zero, so this difference
also vanishes. Inserting the definition of $G$ proves
\eqref{eqn:finitekilled}.
\end{proof}

\subsection{Brownian estimates} \label{sec:bridgerigorous}
In this section we fix $\xi = x$ and $\eta$, and write
$$\varphi(t) = \mathcal{S}_{\eta-t}\big(h_0(t),x\big), \qquad t \geq 0,$$
for the values of $\mathcal{S}_{\eta-t}(\cdot,x)$ on the graph of $h_0$. Let $C_{\mathrm{Ai}} = \sup_{y \geq 0} \mathrm{Ai}(y)\,e^{\frac23 y^{3/2}}$, which is finite.

\begin{lemma}[Airy decay below a line] \label{lem:airybelowline}
Let $C \geq 0$, $c = \max(C + D\eta - x, 0)$ and $\sigma_0 = \max(4D, 2\sqrt{c}, 1)$. If $\sigma = t - \eta \geq \sigma_0$, then
$$ \sup_{v \leq C + Dt}\, \big|\mathcal{S}_{\eta-t}(v,x)\big| \leq C_{\mathrm{Ai}}\, \exp\Big(-\tfrac43\sigma^3 + 2D\sigma^2 + 2c\sigma\Big).$$
Moreover, for every $T > 0$ there is a constant $C_T$ such that $|\mathcal{S}_\tau(v,x)| \leq C_T\, e^{T|v|}$ for all $|\tau| \leq T$ and $v \in \R$.
\end{lemma}

\begin{proof}
Set $y=x-v+\sigma^2$. Then $y\geq y_0=\sigma^2-D\sigma-c
\geq\sigma^2/2$, and
\[
|\mathcal S_{\eta-t}(v,x)|\leq C_{\mathrm{Ai}}e^{g(y)},\qquad
g(y)=\tfrac13\sigma^3-\sigma y-\tfrac23y^{3/2}.
\]
The function $g$ decreases. With
$\epsilon=(D\sigma+c)/\sigma^2\leq1/2$, convexity gives
$y_0^{3/2}\geq\sigma^3-\frac32\sigma(D\sigma+c)$. Therefore
\[
g(y)\leq g(y_0)\leq-\tfrac43\sigma^3+2D\sigma^2+2c\sigma.
\]
The estimate on a bounded interval follows directly from the formula for
$\mathcal S_\tau$ and boundedness of $\mathrm{Ai}$ on $\R$.
\end{proof}

Since $h_0(t) \leq D + Dt$, Lemma \ref{lem:airybelowline} with $C = D$ shows that $\varphi$ is bounded on $[0,\infty)$. Set
$$ \epsilon_b = \sup_{t \geq b}|\varphi(t)| + \sup_{v \leq h_0(b)}\big|\mathcal{S}_{\eta-b}(v,x)\big|.$$
The bound in Lemma \ref{lem:airybelowline} decreases in $\sigma \geq \sigma_0$. So, with $c = \max(D + D\eta - x,0)$ and $\sigma = b - \eta \geq \sigma_0$,
\begin{equation} \label{eqn:epsilonb}
\epsilon_b \leq 2C_{\mathrm{Ai}}\,\exp\Big(-\tfrac43\sigma^3 + 2D\sigma^2 + 2c\sigma\Big).
\end{equation}
In particular, $\epsilon_b \to 0$ as $b \to \infty$.

\begin{lemma}[Bounds on finite intervals]\label{lem:compacttimebounds}
Fix $U<\infty$ and $\xi_1,\xi_2,\eta_1,\eta_2\in\R$, and put
$\Psi(u,v)=\mathcal S_{u-\eta_2}(v,\xi_2)$.
There are $C,c>0$ such that, for $0\leq u\leq U$ and $v\in\R$,
\begin{equation}\label{eqn:compacttimebounds}
\begin{split}
|H_u^{\eta_1}(v,\xi_1)|&\leq Ce^{-c|v|^{3/2}},\\
|\Psi(u,v)|+|\partial_v\Psi(u,v)|&\leq Ce^{C|v|}.
\end{split}
\end{equation}
\end{lemma}

\begin{proof}
Use $\varphi$ and $\epsilon_T$ above with
$(\eta,x)=(\eta_1,\xi_1)$, and put
$M=\sup_{t\geq0}|\varphi(t)|<\infty$.
For large positive $v$, choose $T=\sqrt v$ so that $T>U$ and
$D(1+T)\leq v/2$. The process starts above the graph, and a
finite hit satisfies $B(\tau)=h_0(\tau)$. Splitting the expectation
at $T$ gives
\[
|H_u^{\eta_1}(v,\xi_1)|
\leq M\,\mathbb P_{(u,v)}(\tau\leq T)
       +\sup_{t\geq T}|\varphi(t)|
\leq M\,\mathbb P_{(u,v)}(\tau\leq T)+\epsilon_T.
\]
On $\{\tau\leq T\}$ we have
$B(\tau)=h_0(\tau)\leq D(1+T)\leq v/2$.
Thus Brownian motion started at $v$ must fall by at least $v/2$
before time $T$. Since its variance over a time interval of length
$s$ is $2s$, the reflection principle gives
\[
\mathbb P_{(u,v)}(\tau\leq T)
\leq2\Phi\left(-\frac{v}{2\sqrt{2(T-u)}}\right)
\leq2\exp\left(-\frac{v^2}{16(T-u)}\right)
\leq2e^{-v^{3/2}/16},
\]
where $\Phi$ is the standard normal distribution function and
the last inequality uses $T-u\leq T=\sqrt v$.
Equation \eqref{eqn:epsilonb} also gives
\[
\epsilon_T\leq C e^{-\frac43T^3+CT^2}
=C e^{-\frac43v^{3/2}+Cv}\leq C'e^{-c v^{3/2}}
\]
for large $v$. These bounds are uniform in $u\in[0,U]$.

For $v\leq-D(1+U)$, the bound $h_0(u)\geq-D(1+U)$ implies
$\tau=u$. Hence
$H_u^{\eta_1}(v,\xi_1)=\mathcal S_{\eta_1-u}(v,\xi_1)$.
Its Airy argument is $\xi_1-v+(\eta_1-u)^2=|v|+O(1)$,
uniformly in $u\in[0,U]$. The positive-argument Airy decay
therefore gives
\[
|H_u^{\eta_1}(v,\xi_1)|
\leq C e^{C|v|-c|v|^{3/2}}
\leq C'e^{-c'|v|^{3/2}}
\]
for large negative $v$. On bounded sets of $v$, a start above
the graph gives $|H_u|\leq M$, while a start below it gives
$H_u=\mathcal S_{\eta_1-u}$, which is uniformly bounded there.
Increasing $C$ proves the first estimate for all $v$.

For the second estimate, write $\theta=u-\eta_2$ and
$y=\xi_2-v+\theta^2$. The parameter $\theta$ stays in a bounded
interval, and
\[
\begin{split}
\Psi(u,v)&=e^{2\theta^3/3+\theta(\xi_2-v)}\mathrm{Ai}(y),\\
\partial_v\Psi(u,v)
&=-e^{2\theta^3/3+\theta(\xi_2-v)}
       \bigl(\theta\mathrm{Ai}(y)+\mathrm{Ai}'(y)\bigr).
\end{split}
\]
Use the Airy function bounds
$|\mathrm{Ai}(y)|\leq C$ and
$|\mathrm{Ai}'(y)|\leq C(1+|y|)^{1/4}$.
The prefactor is bounded by $Ce^{C|v|}$, and the remaining
polynomial factor is absorbed by increasing $C$.
\end{proof}

\begin{lemma}[Decay of the integral involving $H$] \label{lem:hittingpairing}
Fix $\xi_1,\xi_2,\eta_1,\eta_2$, and put
\[
R(u)=\int_\R H_u^{\eta_1}(v,\xi_1)
\mathcal S_{u-\eta_2}(v,\xi_2)\,dv,\qquad u\geq0.
\]
This integral is absolutely convergent. There are constants $C,U_0$
such that, for $U\geq U_0$,
\begin{equation}\label{eqn:hittingpairingdecay}
|R(U)|\leq C(1+U^2)e^{-\frac43U^3+CU^2}.
\end{equation}
In particular, $R(U)\to0$ as $U\to\infty$.
\end{lemma}

\begin{proof}
At a hit from above, $B(\tau)=h_0(\tau)\leq D+D\tau$.
Below the graph, $\tau=u$ and $B(\tau)\leq h_0(u)$.
Thus the definition of $\epsilon_U$, with $(\eta,x)=(\eta_1,\xi_1)$,
gives the uniform bound
\begin{equation}\label{eqn:Huniform}
\sup_{v\in\R}|H_U^{\eta_1}(v,\xi_1)|\leq\epsilon_U.
\end{equation}

For $r\geq1$, changing variables $y=\xi-v+r^2$ gives
\[
\int_\R|\mathcal S_r(v,\xi)|\,dv
=e^{-r^3/3}\int_\R e^{ry}|\mathrm{Ai}(y)|\,dy
\leq C(1+r^2).
\]
Indeed, boundedness of $\mathrm{Ai}$ controls $y<0$. For $y\geq0$,
use $|\mathrm{Ai}(y)|\leq C e^{-2y^{3/2}/3}$ and
$ry-2y^{3/2}/3\leq r^3/3$. The interval $[0,4r^2]$ contributes
at most $Cr^2$; beyond $4r^2$, the integrand after multiplication
by $e^{-r^3/3}$ is at most $Ce^{-y^{3/2}/6}$.
Taking $r=U-\eta_2$ and using \eqref{eqn:epsilonb} proves
\eqref{eqn:hittingpairingdecay}.

For every fixed $u$, absolute convergence of $R(u)$ follows from
Lemma \ref{lem:compacttimebounds}.
\end{proof}

\begin{lemma}[Optional stopping] \label{lem:optstop}
Let $u \geq 0$, $v > h_0(u)$ and $b > u$. Under $\mathbb{P}_{(u,v)}$ the following hold.
\begin{enumerate}
    \item $M_t = \mathcal{S}_{\eta-t}(B(t),x)$, $u \leq t \leq b$, is a martingale with $\mathbb{E}\big[\sup_{u \leq t \leq b} M_t^2\big] < \infty$.
    \item $\mathbb{E}\big[\mathcal{S}_{\eta-b}(B(b),x);\,\tau > b\big] = \mathcal{S}_{\eta-u}(v,x) - \mathbb{E}\big[\varphi(\tau);\,\tau \leq b\big]$.
    \item The expectation defining $H^\eta_u(v,x)$ converges absolutely, and
    $$ \Big| N^\eta_u(v,x) - \mathbb{E}\big[\mathcal{S}_{\eta-b}(B(b),x);\,\tau > b\big]\Big| \leq \epsilon_b\, \mathbb{P}(\tau > b).$$
    In particular, $N^\eta_u(v,x) = \lim_{b \to \infty}\mathbb{E}\big[\mathcal{S}_{\eta-b}(B(b),x);\,\tau > b\big]$.
\end{enumerate}
\end{lemma}

\begin{proof}
By \eqref{eqn:Sharmonic} and It\^o's formula, $M$ is a local
martingale. The estimate on a bounded interval of Lemma
\ref{lem:airybelowline} bounds its supremum by
$C_Te^{T\sup_{[u,b]}|B(t)|}$, where
$T=\max(|\eta-u|,|\eta-b|)$. Gaussian tails make this bound square
integrable, proving (1). Since $B(\tau)=h_0(\tau)$ on
$\{\tau<\infty\}$, bounded optional stopping gives (2).
The graph values $\varphi$ are bounded, so $H$ converges absolutely,
and subtracting (2) from $N=\mathcal S-H$ gives
\[
N^\eta_u(v,x)-\mathbb E[M_b;\tau>b]
=-\mathbb E[\varphi(\tau);b<\tau<\infty].
\]
Its absolute value is at most $\epsilon_b\mathbb P(\tau>b)$,
which proves (3).
\end{proof}

\begin{lemma}[Survival above a lower line]\label{lem:neargraph}
Let $0\leq u<t$ and suppose
$h_0(r)\geq h_0(u)-d(r-u)$ for $u\leq r\leq t$, where $d\geq0$.
Then, for $w>0$,
\begin{equation}\label{eqn:survivalprob}
\mathbb P_{(u,h_0(u)+w)}(\tau>t)
\leq w\left(d+\frac1{\sqrt{\pi(t-u)}}\right).
\end{equation}
In particular, for the profiles considered here, $b\geq u+1$
implies $\mathbb P_{(u,h_0(u)+w)}(\tau>b)\leq C_1w$, with
$C_1=D+1/\sqrt\pi$. If the profile is nondecreasing on $[u,t]$,
we may take $d=0$ in \eqref{eqn:survivalprob}.
\end{lemma}

\begin{proof}
The line $\ell(r)=h_0(u)-d(r-u)$ lies below the graph, so
$\tau\leq\tau_\ell$. Relative to this line, Brownian motion
has drift $d$ and starts at height $w$. Put $s=t-u$.
The Bachelier--L\'evy formula gives its survival probability as
\[
p_s(w)=
\Phi\left(\frac{w+ds}{\sqrt{2s}}\right)
-e^{-dw}\Phi\left(\frac{ds-w}{\sqrt{2s}}\right).
\]
Writing $\phi=\Phi'$ for the standard normal density, differentiation
gives
\[
p_s'(w)=\sqrt{\frac2s}\,
\phi\left(\frac{w+ds}{\sqrt{2s}}\right)
+d e^{-dw}\Phi\left(\frac{ds-w}{\sqrt{2s}}\right)
\leq\frac1{\sqrt{\pi s}}+d.
\]
Since $p_s(0)=0$, this proves \eqref{eqn:survivalprob}.
For the particular bounds, use $d=D$ and $s\geq1$, or $d=0$
when the graph is nondecreasing.
\end{proof}

For $u \geq 0$, $v > h_0(u)$ and $b > u$, let $\rho_{u,b}(v,\cdot)$ be the density of $B(b)$ on the event $\{\tau > b\}$ under $\mathbb{P}_{(u,v)}$. It is supported on $(h_0(b),\infty)$.

\begin{lemma}[The killed density at the graph] \label{lem:killeddensity}
Let $b > u \geq 0$, $s = b-u$ and $y > h_0(b)$.
\begin{enumerate}
    \item For $w > 0$, with $z = y - h_0(u) + Ds$ and $q_s$ the heat kernel defined above,
    $$ \rho_{u,b}\big(h_0(u)+w, y\big) \leq \frac{wz}{s}\, e^{D(z-w)/2}\, q_s(z-w).$$
    \item The one-sided derivative $\nu_{u,b}(y) = \partial_v \rho_{u,b}(v,y)\big|_{v \downarrow h_0(u)}$ exists, and $u \mapsto \nu_{u,b}(y)$ is continuous on $[0,b)$.
    \item If $h_0(r)\geq h_0(u)-d(r-u)$ on $[u,b]$, with $d\geq0$, then
\begin{equation}\label{eqn:survivalmass}
\int_{h_0(b)}^\infty \nu_{u,b}(y)\,dy
\leq d+\frac1{\sqrt{\pi(b-u)}}.
\end{equation}
\end{enumerate}
\end{lemma}

\begin{proof}
(1) Staying above $h_0$ implies staying above
$\ell(t)=h_0(u)-D(t-u)$. Relative to this line the Brownian motion
has drift $D$. Its killed transition density from $w$ to $z$ is
\[
e^{D(z-w)/2-D^2s/4}\bigl(q_s(z-w)-q_s(z+w)\bigr).
\]
Use $q_s(z+w)=e^{-wz/s}q_s(z-w)$, $1-e^{-wz/s}\leq wz/s$,
and $e^{-D^2s/4}\leq1$. The endpoint $B(b)=y$ corresponds to
$z=y-h_0(u)+Ds$.

(2) Reversing the time direction of a Brownian bridge gives
\begin{equation}\label{eqn:reversal}
\rho_{u,b}(v,y)=\widetilde\rho_{b-u}(y,v),
\end{equation}
where $\widetilde\rho$ is the density killed at the reversed graph
$h_0(b-\cdot)$. Extend that graph constantly beyond $b$. It is
Lipschitz, and $y$ starts strictly above it. The boundary-derivative
results of \cite[Theorems 1 and 2]{Lee}, after reflection and
conversion to variance $2t$, give existence of the inward derivative
of $\widetilde\rho_{b-u}(y,\cdot)$ and its continuity as $u$ varies
in $[0,b)$. The time-reversal identity gives (2).

(3) The density vanishes at the starting boundary, and hence
$\nu_{u,b}(y)=\lim_{w\downarrow0}
w^{-1}\rho_{u,b}(h_0(u)+w,y)\geq0$.
Fatou's lemma and Lemma \ref{lem:neargraph} give
\[
\int_{h_0(b)}^\infty\nu_{u,b}(y)\,dy
\leq\liminf_{w\downarrow0}
\frac{\mathbb P_{(u,h_0(u)+w)}(\tau>b)}w
\leq d+\frac1{\sqrt{\pi(b-u)}}.
\]
\end{proof}

The proof of Lemma \ref{lem:killeddensity} uses only a bound on
$|h_0'|$ over $[u,b]$. Its conclusions therefore also apply to
profiles whose derivative is bounded on finite intervals.

\subsection{\texorpdfstring{$A_u$ as a derivative at the graph}{A as a derivative at the graph}}\label{sec:Aflux}
We first compare the finite-time solution with $N$.
Fix $x,\eta$ and, for $0\leq u\leq b$, extend it by zero below the graph:
\begin{equation} \label{eqn:Nbdef}
N_b(u,v)=
\begin{cases}
s_b(u,v-h_0(u)),&v>h_0(u),\\
0,&v\leq h_0(u).
\end{cases}
\end{equation}

\begin{lemma}[Finite-time approximation and continuity]\label{lem:Hcontinuity}
For $b>u$ and $w>0$,
\begin{equation}\label{eqn:finiteNapprox}
|s_b(u,w)-N_u^\eta(h_0(u)+w,x)|
\leq2\epsilon_b\,\mathbb P_{(u,h_0(u)+w)}(\tau>b).
\end{equation}
The functions $(u,v)\mapsto N_u^\eta(v,x)$ and
$(u,v)\mapsto H_u^\eta(v,x)$ are jointly continuous on
$[0,\infty)\times\R$.
\end{lemma}

\begin{proof}
Recall the formula for $s_b$ in \eqref{eqn:finitekilled}.
On the event $\{\tau>b\}$, Brownian motion has stayed above
the graph up to time $b$, so $B(b)>h_0(b)$. Reflecting $B(b)$
across the height $h_0(b)$ gives $2h_0(b)-B(b)<h_0(b)$.
By the definition of $\epsilon_b$,
\[
\sup_{z\leq h_0(b)}|\mathcal S_{\eta-b}(z,x)|\leq\epsilon_b.
\]
Consequently, the second expectation in \eqref{eqn:finitekilled}
satisfies
\[
\begin{split}
&\left|\mathbb E_{(u,h_0(u)+w)}
[\mathcal S_{\eta-b}(2h_0(b)-B(b),x);\,\tau>b]\right|\\
&\hspace{15mm}\leq\epsilon_b\,
\mathbb P_{(u,h_0(u)+w)}(\tau>b).
\end{split}
\]
The first expectation differs from $N_u^\eta(h_0(u)+w,x)$
by at most the same bound, by Lemma \ref{lem:optstop}(3).
This proves \eqref{eqn:finiteNapprox}.

Proposition \ref{prop:finiteconstruction} shows that $N_b$ is
continuous, including at the graph, where $s_b(u,0)=0$.
Since $N$ also vanishes below the graph,
\eqref{eqn:finiteNapprox} gives, for every $U<b$,
\[
\sup_{\substack{0\leq u\leq U\\v\in\R}}
|N_b(u,v)-N_u^\eta(v,x)|\leq2\epsilon_b\longrightarrow0.
\]
Thus $N$ is a uniform limit of continuous functions on
$[0,U]\times\R$. The identity $H_u^\eta=\mathcal S_{\eta-u}-N_u^\eta$
proves continuity of $H$ as well. As $U$ is arbitrary, the
claim follows.
\end{proof}

\begin{proposition}\label{prop:Aflux}
For every $u\geq0$,
\[
A_u(\xi,\eta)=
\lim_{w\downarrow0}\frac{N_u^\eta(h_0(u)+w,\xi)}w
=\left.\partial_vN_u^\eta(v,\xi)\right|_{v=h_0(u)+}.
\]
This derivative is continuous in $u$.
\end{proposition}

\begin{proof}
For $b\geq u+1$ and $0<w\leq1$, combine
\eqref{eqn:finiteNapprox} with Lemma \ref{lem:neargraph} to obtain
\[
\left|\frac{N_u^\eta(h_0(u)+w,x)}w-A_u\right|
\leq2C_1\epsilon_b+
\left|\frac{s_b(u,w)}w-A_u^{h_b}\right|+|A_u^{h_b}-A_u|.
\]
First let $w\downarrow0$, using \eqref{eqn:finiteA}, and then
$b\to\infty$, using \eqref{eqn:epsilonb} and Proposition
\ref{prop:rankone}(3). This proves existence and the stated
value of the derivative. Its continuity follows from that of $A_u$.
\end{proof}

\subsection{\texorpdfstring{Proof of Theorem \ref{thm:MQRbridge}}{Proof of the scattering identification}}
\label{sec:MQRproof}
Write $H_u(v)=H_u^{\eta_1}(v,\xi_1)$,
$N_u(v)=N_u^{\eta_1}(v,\xi_1)$, and
$\Psi(u,v)=\mathcal S_{u-\eta_2}(v,\xi_2)$.
We first retain the boundary term in the heat equation.
Use the extension $N_b$ defined in \eqref{eqn:Nbdef},
with $(x,\eta)=(\xi_1,\eta_1)$. 

Recall Proposition \ref{prop:finiteconstruction} gives $s_b(u,0)=0$
and $\left.\partial_w s_b(u,w)\right|_{w=0}= A^{h_b}_u$. So
$N_b$ is continuous across the graph, and its $v$-derivative satisfies
$$ \partial_v N_b(u,v) = \ind{v > h_0(u)} \,\partial_ws_b(u,v-h_0(u)).$$
Differentiating in $v$ once more picks up the jump in the derivative:
$$\partial^2_vN_b = \ind{v > h_0(u)}\, \partial^2_ws_b + A^{h_b}_u\delta_{h_0(u)}(v).$$
The boundary moves with $u$, so $\partial_u N_b$ picks up a contribution of
$-h_0'(u)s_b(u,0)\delta_{h_0(u)}(v)$ at the boundary, but this vanishes due to $s_b(u,0)=0$.
The remaining contribution is
$$\partial_uN_b = \ind{v > h_0(u)}\, (\partial_u s_b - h'_0(u)\partial_ws_b).$$
Recall $s_b$ satisfies \eqref{eqn:sbbackward} above the graph of $h_0$. So the above
calculation yields the identity, in distributions on $0 < u < b$,
\begin{equation} \label{eqn:Nbheat}
(\partial_u+\partial_v^2)N_b(u,v)
=A_u^{h_b}\delta_{h_0(u)}(v).
\end{equation}

To justify this calculation without assuming second derivatives
at the graph, take a smooth compactly supported test function
$\phi(u,v)$ and test the equation above the graph with
$\phi(u,v)\theta(w/\varepsilon)$, where $w=v-h_0(u)$,
$\theta$ vanishes near zero and equals one for $w\geq1$.
On compact intervals of the $u$-variable,
$s_b(u,w)=A_u^{h_b}w+o(w)$ uniformly. Since
$\int_0^\infty w\,\partial_w^2\theta(w/\varepsilon)\,dw=-1$,
the term with the second cutoff derivative tends to
$-\int_0^b A_u^{h_b}\phi(u,h_0(u))\,du$; the terms with only
one cutoff derivative tend to zero. Moving this term to the
other side gives
\[
\int_0^b\!\int_\R N_b(u,v)
(-\partial_u\phi+\partial_v^2\phi)(u,v)\,dv\,du
=\int_0^b A_u^{h_b}\phi(u,h_0(u))\,du,
\]
which is precisely \eqref{eqn:Nbheat}.

Equation \eqref{eqn:finiteNapprox} gives local uniform convergence
$N_b\to N$, and Proposition \ref{prop:rankone}(3) gives local
uniform convergence $A^{h_b}\to A$. Passing to the limit, and
subtracting from \eqref{eqn:Sharmonic}, proves
\begin{equation}\label{eqn:Hboundarysource}
(\partial_u+\partial_v^2)H_u(v)
=-A_u(\xi_1,\eta_1)\delta_{h_0(u)}(v).
\end{equation}

Fix $U<\infty$. By Lemma \ref{lem:compacttimebounds}, there is an
integrable function
\[
m(v)=Ce^{-c|v|^{3/2}+C|v|}
\]
such that
$|H_u(v)|\bigl(|\Psi(u,v)|+|\partial_v\Psi(u,v)|\bigr)\leq m(v)$
for all $0\leq u\leq U$. In particular,
\[
\int_0^U\!du\int_\R |H_u(v)\Psi(u,v)|\,dv
\leq U\int_\R m(v)\,dv<\infty.
\]
Fubini's theorem therefore permits interchange of the integrals in $v$ and $u$. The same bound applies to the terms containing
$\partial_v\Psi$ and bounded cutoff factors.

Choose a smooth compactly supported function $\chi$, with
$0\leq\chi\leq1$ and $\chi=1$ on $[-1,1]$, and put
$\chi_L(v)=\chi(v/L)$. Write
\[
E_L(u)=\int_\R H_u(v)
\bigl(\chi_L''(v)\Psi(u,v)+2\chi_L'(v)\partial_v \Psi(u,v)\bigr)\,dv.
\]
Testing \eqref{eqn:Hboundarysource} against $\chi_L(v)\Psi(u,v)$,
and using $\partial_u\Psi=\partial^2_v\Psi$, gives, in distributions on $0<u<U$,
\[
\frac{d}{du}\int_\R H_u(v)\chi_L(v)\Psi(u,v)\,dv
=-A_u\chi_L(h_0(u))\Psi(u,h_0(u))-E_L(u).
\]
The derivatives of $\chi_L$ vanish for $|v|<L$, and satisfy
$|\chi_L'|\leq C/L$ and $|\chi_L''|\leq C/L^2$. Hence
\[
\sup_{0\leq u\leq U}|E_L(u)|
\leq C\left(\frac1L+\frac1{L^2}\right)
\int_{|v|\geq L}m(v)\,dv\longrightarrow0.
\]
In particular,
\[
\left|\int_u^{u'}E_L(t)\,dt\right|
\leq U\sup_{0\leq t\leq U}|E_L(t)|\longrightarrow0,
\qquad 0\leq u<u'\leq U.
\]
For the cutoff integral itself, $\chi_L=1$ on $[-L,L]$ and
$0\leq\chi_L\leq1$ give
\[
\sup_{0\leq u\leq U}
\left|\int_\R H_u(v)\chi_L(v)\Psi(u,v)\,dv-R(u)\right|
\leq\int_{|v|\geq L}m(v)\,dv\longrightarrow0.
\]
Both estimates are uniform in $u$, because the bounds on the
right do not depend on it. Since $h_0$ is bounded on $[0,U]$,
we also have $\chi_L(h_0(u))=1$ throughout this interval for all large $L$.

Lemma \ref{lem:Hcontinuity} gives joint continuity of $H$, and
$\Psi$ is continuous. Dominated convergence with the bound $m$
therefore shows that the cutoff integral, $E_L(u)$ and $R(u)$
are continuous on $[0,U]$. So is $u\mapsto A_uB_u$, by
Proposition \ref{prop:rankone}. A continuous function whose
distributional derivative is continuous is continuously differentiable.
We may therefore integrate the derivative identity between any two
values of $u$ in $(0,U)$ and include the endpoints by continuity.
Letting $L\to\infty$ gives
\begin{equation}\label{eqn:cancelledgreen}
R(u)-R(u')=\int_u^{u'}A_tB_t\,dt,\qquad
R(u)=\int_\R H_u(v)\Psi(u,v)\,dv .
\end{equation}
Throughout this argument, the difference $H=\mathcal S-N$ stays inside the integral.

Finally, take $u=0$ and $u'=U$. Proposition \ref{prop:rankone},
in the form of Remark \ref{rem:rankoneonesided}, and Lemma
\ref{lem:hittingpairing} give
\[
\mathcal J^{h_0}=\int_0^\infty A_tB_t\,dt
=R(0)-\lim_{U\to\infty}R(U)=R(0).
\]
Since $H_0^{\eta_1}=S^{\mathrm{hypo}(h_0)}_{\eta_1}$, this is
\eqref{eqn:MQRbridge}. The extended kernel follows from
Theorem \ref{thm:KPZfpformula}.
\hfill $\blacksquare$

\subsection{\texorpdfstring{The series for $\mathcal{J}^{h_0}$ as a Dyson series}{The kernel as a Dyson series}} \label{sec:dyson}
The method of images enforces a zero boundary value by subtracting
 a reflected solution. For Brownian motion killed at zero, for example,
 its transition density is $q_t(y-w)-q_t(y+w)$.
 The reflected term accounts for paths that have reached zero.
 We explain how Proposition \ref{prop:finiteconstruction} adapts
 this construction to a varying boundary, and how its ordered
 corrections give the Brownian hitting representation of our kernel.
 For related Volterra expansions for Brownian first-passage densities,
 see \cite{DurbinWilliams,Peskir}.

Fix a finite interval $[0,b]$. Measuring the Brownian height $v$
 relative to the graph means changing coordinates to $w=v-h_0(u)$.
 The boundary is then $w=0$. If $F(u,v)$ solves
 $(\partial_u+\partial_v^2)F=0$, the chain rule shows that
 $f(u,w)=F(u,h_0(u)+w)$ satisfies
\[
\mathcal Lf=0,\qquad
\mathcal L=\partial_u+L_u,\qquad
L_u=\partial_w^2-h_0'(u)\partial_w.
\]
Thus the drift term records the change in height relative to the
 graph. In particular,
 $G(u,w)=\mathcal S_{\eta-u}(h_0(u)+w,\xi)$ satisfies this equation.
 For $h_0 \equiv 0$, $G(u,w)-G(u,-w)$ also solves it and
 vanishes at zero, so the method of images gives the killed solution
 directly. For a varying profile, however,
\[
\mathcal L\bigl(G(u,-w)\bigr)
=2h_0'(u)(\partial_wG)(u,-w).
\]
The reflected difference still vanishes at zero, but this additional term prevents it from solving the required equation.

Proposition \ref{prop:finiteconstruction} corrects $G$ before
 taking its reflected difference. The reflection error suggests
\[
\mathcal Kf(w)=2\mathbf1_{\{w>0\}}f'(-w),\qquad
V_uf=h_0'(u)\mathcal Kf.
\]
We construct the corrected $g$ on the whole $w$-line so that
 $\mathcal Lg=V_ug$, with $g(b,\cdot)=G(b,\cdot)$.
 On $w<0$ the right side vanishes. Consequently, on $w>0$,
\[
\mathcal L\bigl(g(u,-w)\bigr)
=2h_0'(u)(\partial_wg)(u,-w)=\mathcal Lg(u,w).
\]
So $s_b(u,w)=g(u,w)-g(u,-w)$ satisfies
 $\mathcal Ls_b=0$ and $s_b(u,0)=0$. This is the corrected method of images solution.
 Its terminal value is
 $G(b,w)-G(b,-w)$, and the stopped It\^o argument in Proposition
 \ref{prop:finiteconstruction} identifies it with the killed
 Brownian expectation \eqref{eqn:finitekilled}.

The equation for $g$ has the integral form
\[
g(u)=P_{u,b}G(b,\cdot)-\int_u^bP_{u,r}V_rg(r)\,dr,
\]
where $P_{u,r}$ is the transition operator in Section
 \ref{sec:finiteconstruction}. Successive substitution gives
\begin{equation}\label{eqn:dyson}
\begin{split}
g(u)={}&\sum_{k\geq0}(-1)^k
\int_{u<r_1<\cdots<r_k<b}
P_{u,r_1}V_{r_1}P_{r_1,r_2}V_{r_2}\cdots\\
&\hspace{20mm}\cdots
P_{r_{k-1},r_k}V_{r_k}P_{r_k,b}G(b,\cdot)\,
dr_1\cdots dr_k.
\end{split}
\end{equation}
This is called the \emph{Dyson series}.

The function $s_b$ connects this series with Brownian hitting.
 Its boundary derivative is
\[
\partial_ws_b(u,0)=2\partial_wg(u,0)
=\sum_{k\geq0}(-1)^ka_k^{h_b}(u)=A_u^{h_b}.
\]
Lemma \ref{lem:Hcontinuity} shows that, as $b\to\infty$,
 $s_b(u,w)\to N_u^\eta(h_0(u)+w,\xi)$, where
 $N_u^\eta=\mathcal S_{\eta-u}-H_u^\eta$ and $H_u^\eta$ is the
 Brownian hitting functional. Proposition \ref{prop:Aflux} identifies
 $A_u(\xi,\eta)=\partial_vN_u^\eta(h_0(u)+,\xi)$.
 Thus the boundary derivative of the corrected image construction
 is precisely the factor computed by our contour series.
 Finally, Section \ref{sec:MQRproof} uses this derivative to obtain
 $R'(u)=-A_uB_u$ and $R(u)\to0$.
This is how the Dyson series, through $g$ and its reflected
 difference $s_b$, gives the Brownian scattering formula.

\subsection{Example: half-parabolic initial data} \label{sec:parabolaexample}
Consider
\[
h_0(u)=\begin{cases}\kappa u^2,&u\geq0,\\-\infty,&u<0,\end{cases}
\qquad 0<\kappa<1.
\]
At the origin, the variational formula becomes
\[
\mathcal L(h_0;0,1)
=\sup_{u\geq0}\{\mathcal A_2(u)-(1-\kappa)u^2\}.
\]
The generator is $G_v=2\kappa v(K+Z)-Z^2$. We transform its
finite-time evolution into a killed Brownian problem, which leads
to an Airy half-line operator \cite{Gr}. Although $h_0'$ is unbounded,
the construction of Proposition \ref{prop:finiteconstruction} applies
on every finite interval. For $0<\kappa<3/4$, estimates uniform in
a smooth truncation justify passage to the limit and give the
Fredholm formula below.

\subsubsection{A Duhamel formula for $A_u$}
Recall $\mathrm{Ai}_\theta(a)=e^{2\theta^3/3+\theta a}
\mathrm{Ai}(a+\theta^2)$, and let
$q_t(y)=(4\pi t)^{-1/2}e^{-y^2/(4t)}$.
For a differentiable profile $h_0$ whose derivative is bounded on
finite intervals, let $p^{\mathrm{kill}}_{u,t}(w,y)$ be the transition
density, killed at zero, of
\[
X(t)=w-h_0(t)+h_0(u)+W(t)-W(u), \quad t \geq u,
\]
where $W$ is a Brownian motion with generator $\partial^2$. Write
$n_{u,t}(y)=\left.\partial_w p^{\mathrm{kill}}_{u,t}(w,y) \right|_{w=0}$.
This boundary derivative exists by Lemma \ref{lem:killeddensity},
applied on the finite interval $[u,t]$. In its notation,
$n_{u,t}(y)=\nu_{u,t}(h_0(t)+y)$, so the mass estimate
\eqref{eqn:survivalmass} applies to $n_{u,t}$ as well.

\begin{proposition}[Duhamel formula]\label{prop:Aduhamel}
For $b>u$ set $h_b(v)=h_0(\min(v,b))$. Then
\begin{equation}\label{eqn:Aduhamelfinite}
\begin{split}
A_u^{h_b}(x,\eta)
={}&-2\mathrm{Ai}'_{\eta-u}(x-h_0(u))\\
&+\int_u^b dt\int_0^\infty dy\,
2h_0'(t)\mathrm{Ai}'_{\eta-t}(x+y-h_0(t))n_{u,t}(y).
\end{split}
\end{equation}
If $h_0'$ is bounded on $[0,\infty)$, then
\begin{equation}\label{eqn:Aduhamel}
\begin{split}
A_u(x,\eta)
={}&-2\mathrm{Ai}'_{\eta-u}(x-h_0(u))\\
&+\int_u^\infty dt\int_0^\infty dy\,
2h_0'(t)\mathrm{Ai}'_{\eta-t}(x+y-h_0(t))n_{u,t}(y),
\end{split}
\end{equation}
and the integral is absolutely convergent.
\end{proposition}

\begin{proof}
Use the solution $s_b$ of Proposition \ref{prop:finiteconstruction}.
Put $G(t,w)=\mathrm{Ai}_{\eta-t}(x-h_0(t)-w)$,
$S(t,w)=G(t,w)-G(t,-w)$ and
$\mathcal L=\partial_t+\partial_w^2-h_0'(t)\partial_w$.
The reflection calculation gives
\[
\mathcal LS=Q,\qquad
Q(t,w)=2h_0'(t)\mathrm{Ai}'_{\eta-t}(x+w-h_0(t)).
\]
Put $V=S-s_b$. Then $\mathcal LV=Q$, with $V(t,0)=0$ and
$V(b,w)=0$. Start $B$ at $B(u)=h_0(u)+w$, put
$X(t)=B(t)-h_0(t)$, and let $\tau$ be its first hit of zero.
Apply It\^o's formula with the stopping times $\sigma_n$ of
Proposition \ref{prop:finiteconstruction}. Taking expectations
removes the stopped stochastic integral and gives
\[
\mathbb E[V(\sigma_n,X(\sigma_n))]
=V(u,w)+\mathbb E\left[\int_u^{\sigma_n}Q(t,X(t))\,dt\right].
\]
The original-coordinate calculation used there also applies here:
the Airy terms are smooth functions of $t$, $B(t)$ and the
absolutely continuous function $h_0(t)$.
The same exponential growth bound dominates the stopped values
of $V$, and $Q$ is bounded on $[u,b]\times[0,\infty)$.
Thus the dominated-convergence argument of that proposition
permits $n\to\infty$. Since $\sigma_n\uparrow\tau\wedge b$
and $V$ vanishes at both the boundary and $u=b$,
the expectation on the left tends to zero. Hence
\[
V(u,w)=-\mathbb E\left[\int_u^{\tau\wedge b}Q(t,X(t))\,dt\right].
\]
Fubini's theorem and the definition of the killed transition
density now give the claimed expression:
\[
\begin{split}
(S-s_b)(u,w)
&=-\int_u^b\mathbb E[Q(t,X(t));\,\tau>t]\,dt\\
&=-\int_u^b dt\int_0^\infty
p^{\mathrm{kill}}_{u,t}(w,y)Q(t,y)\,dy.
\end{split}
\]

The density bound in Lemma \ref{lem:killeddensity}(1) permits
differentiation under the $y$ integral at $w=0$.
For the $t$ integral, Lemma \ref{lem:neargraph} and
\eqref{eqn:survivalmass}, applied with a bound $D$ for $|h_0'|$
on $[u,b]$, give the integrable bound
$D+1/\sqrt{\pi(t-u)}$ for the density quotient and its boundary
limit after integration in $y$. Since $Q$ is bounded on the
finite interval and $\left.\partial_ws_b(u,w)\right|_{w=0}=A_u^{h_b}$, this proves
\eqref{eqn:Aduhamelfinite}.

For a globally bounded derivative, the Airy bound, also applied to
$\mathrm{Ai}'$, gives
$\sup_{y\geq0}|\mathrm{Ai}'_{\eta-t}(x+y-h_0(t))|
\leq Ce^{-ct^3}$ for large $t$. Equation \eqref{eqn:survivalmass}
therefore gives absolute convergence on $[u,\infty)$.
Proposition \ref{prop:rankone}(3) now permits taking $b\to\infty$.
\end{proof}

\subsubsection{The parabola and the Airy half-line problem}
For $h_0(t) = \kappa t^2$ the drift of $X$ is $-2\kappa t$. It depends on time, and the method of images no longer applies. We remove the drift with the Cameron--Martin--Girsanov theorem, at the cost of a linear potential. This is the classical approach to parabolic Brownian boundaries in \cite{Gr,Salminen}, although in these papers the parabola has negative curvature so the formulas do not readily apply.

Let $Y$ be a Brownian motion with generator $\partial^2$ started from $w$ at time $u$. For a drift $b(t)$, the law of $X$ on $[u,t]$ has density $\exp\big(\frac12\int_u^t b\,dY - \frac14\int_u^t b^2\,dr\big)$ with respect to the law of $Y$. With $b(r) = -2\kappa r$, and using $\int_u^t r\,dY(r) = tY(t) - uY(u) - \int_u^tY(r)\,dr$, this density equals
$$\exp\Big(-\kappa\big(tY(t) - uw\big) + \kappa\int_u^t Y(r)\,dr - \tfrac{\kappa^2}{3}(t^3-u^3)\Big).$$
By the Feynman--Kac formula,
\begin{equation} \label{eqn:girsanov}
p^{\mathrm{kill}}_{u,t}(w,y) = e^{-\kappa(ty - uw) - \frac{\kappa^2}{3}(t^3-u^3)}\; k_{t-u}(w,y), \qquad k_\sigma = \Big[e^{\sigma(\partial_y^2 + \kappa y)}\Big]_{\mathrm{Dir}},
\end{equation}
where $k_\sigma(w,y)$ is the kernel of the semigroup generated by $\partial_y^2 + \kappa y$ on $(0,\infty)$ with a Dirichlet condition at $0$. Since $k_\sigma(0,y) = 0$, only the derivative of $k$ contributes to $n_{u,t}$:
$$n_{u,t}(y) = e^{-\kappa ty - \frac{\kappa^2}{3}(t^3 - u^3)}\,\partial_wk_{t-u}(0,y).$$

We need only the boundary derivative of $k_\sigma$. Put
\[
\psi_\mu(r)=\mathrm{Bi}(-\mu)\mathrm{Ai}(-r-\mu)
-\mathrm{Ai}(-\mu)\mathrm{Bi}(-r-\mu),\qquad
D(\mu)=\mathrm{Ai}(-\mu)^2+\mathrm{Bi}(-\mu)^2.
\]
The Airy equation and Wronskian give
$(-\partial_r^2-r)\psi_\mu=\mu\psi_\mu$,
$\psi_\mu(0)=0$ and $\psi_\mu'(0)=1/\pi$.

\begin{lemma}[Boundary derivative of the Dirichlet kernel]\label{lem:spectralkernel}
For $\sigma>0$ and almost every $y>0$,
\[
\partial_wk_\sigma(0,y)
=\frac{\kappa^{2/3}}\pi\int_\R
 e^{-\kappa^{2/3}\sigma\mu}
 \frac{\psi_\mu(\kappa^{1/3}y)}{D(\mu)}\,d\mu.
\]
The integral is absolutely convergent.
\end{lemma}

\begin{proof}
Brownian scaling gives
\[
k_\sigma(w,y)=\kappa^{1/3}\widetilde k_{\kappa^{2/3}\sigma}
(\kappa^{1/3}w,\kappa^{1/3}y),
\]
where $\widetilde k$ is the
Dirichlet Feynman--Kac kernel of $\partial_r^2+r$.
It therefore suffices to treat $\kappa=1$.
For $T=-\partial_r^2-r$ with a Dirichlet condition at zero,
the Weyl--Titchmarsh expansion \cite{Titchmarsh} has eigenfunctions
$\psi_\mu$ and measure $D(\mu)^{-1}d\mu$.
To check the normalization, the solution square integrable at
infinity for $\mathrm{Im}\,z>0$ is proportional to
$\mathrm{Ai}(-r-z)-\mathbf i\mathrm{Bi}(-r-z)$.
Its logarithmic derivative at zero has imaginary part
$1/(\pi D(\mu))$ as $z\to\mu$ from above. The spectral density
for the solution with derivative one at zero is consequently
$1/(\pi^2D(\mu))$; our solution is $\psi_\mu$ with derivative
$1/\pi$.

We justify the use of this expansion for the positive potential.
Take $f\in C_c^\infty((0,\infty))$, supported in $(0,R]$, and set
\[
\widehat f(\mu)=\int_0^\infty f(r')\psi_\mu(r')\,dr',\qquad
V(\sigma,r)=\int_\R e^{-\sigma\mu}
\frac{\widehat f(\mu)\psi_\mu(r)}{D(\mu)}\,d\mu.
\]
For $m\geq1$, the Airy function bounds give
\[
|\psi_{-m}(r)|\leq Ce^{r\sqrt m},\qquad
D(-m)^{-1}\leq C\sqrt m\,e^{-4m^{3/2}/3}.
\]
For $\mu\geq1$, they give $|\psi_\mu(r)|\leq C\mu^{-1/2}$
and $D(\mu)^{-1}\leq C\mu^{1/2}$. Integrating by parts twice,
using $T\psi_\mu=\mu\psi_\mu$, gives
$\widehat f(\mu)=\mu^{-2}\int(T^2f)\psi_\mu=O(\mu^{-5/2})$.
Thus, for $0\leq\sigma\leq\Sigma$, the negative part of the
integrand defining $V$ is bounded by
\[
C\sqrt m\exp\{\Sigma m+(r+R)\sqrt m-4m^{3/2}/3\},
\]
and the positive part by $C\mu^{-5/2}$. These bounds, also for
derivatives with the additional polynomial factors, justify
$\partial_\sigma V=(\partial_r^2+r)V$ for $\sigma>0$,
$V(\sigma,0)=0$, and continuity at $\sigma=0$.
The spectral expansion gives $V(0,r)=f(r)$, first in $L^2$
and then pointwise by continuity. The same bounds give
$|V(\sigma,r)|\leq Ce^{Cr^{3/2}}$ for $0\leq\sigma\leq\Sigma$.

Apply the stopped It\^o argument of Proposition
\ref{prop:finiteconstruction} to
$e^{\int_0^sY(v)\,dv}V(\sigma-s,Y(s))$, where $Y$ has generator
$\partial^2$ and is stopped on reaching zero or a large level.
The growth bound above and the Gaussian tails of
$\sup_{s\leq\sigma}|Y(s)|$ justify passage to the limit, giving
\[
V(\sigma,r)=\mathbb E_r\big[e^{\int_0^\sigma Y(s)\,ds}
 f(Y(\sigma));\,\tau_0>\sigma\big]
=\int_0^\infty\widetilde k_\sigma(r,r')f(r')\,dr'.
\]
Finally, the Airy function bounds permit differentiation of the
spectral integral at $r=0$. On the Feynman--Kac side,
\eqref{eqn:girsanov} and Lemma \ref{lem:killeddensity}(1)
bound $\widetilde k_\sigma(r,r')/r$, uniformly for $0<r\leq1$,
by a Gaussian in $r'$ times $e^{Cr'}$. We may therefore take the
boundary derivative under both integrals. Since
$\psi_\mu'(0)=1/\pi$ and $f$ is arbitrary, this proves the
formula almost everywhere. Absolute convergence follows from
the same Airy function bounds.
\end{proof}

Combining the lemma with \eqref{eqn:girsanov} gives the formula
for $n_{u,t}$ below. Its identification almost everywhere suffices,
since it enters only through integrals in $y$.

\begin{proposition}[Half-parabolic initial data]\label{prop:parabolaA}
Let $h_0(u)=\kappa u^2$ for $u\geq0$ and $h_0=-\infty$ on
$(-\infty,0)$, with $0<\kappa<3/4$. The finite-dimensional
distribution of $\mathcal L(h_0;\cdot,1)$ is given by the Fredholm
determinant of Theorem \ref{thm:KPZfpformula}, with
\[
\mathcal J^{h_0}(\xi_1,\eta_1;\xi_2,\eta_2)
=\int_0^\infty A_u(\xi_1,\eta_1)
          \mathrm{Ai}_{u-\eta_2}(\xi_2-\kappa u^2)\,du,
\]
where
\begin{equation*}
    \mathrm{Ai}_\theta(a)=e^{2\theta^3/3+\theta a} \mathrm{Ai}(a+\theta^2),
\end{equation*}
\begin{equation} \label{eqn:parabolaA}
A_u(x,\eta) = -2\,\mathrm{Ai}'_{\eta-u}(x - \kappa u^2) + \int_u^\infty dt\int_0^\infty dy\; 4\kappa t\,\mathrm{Ai}'_{\eta-t}(x + y - \kappa t^2)\; n_{u,t}(y),
\end{equation}
and
\begin{equation} \label{eqn:parabolan}
n_{u,t}(y) = \frac{\kappa^{2/3}}{\pi}\,e^{-\kappa ty - \frac{\kappa^2}{3}(t^3-u^3)}\int_\R e^{-\kappa^{2/3}(t-u)\mu}\;\frac{\psi_\mu(\kappa^{1/3}y)}{\mathrm{Ai}(-\mu)^2 + \mathrm{Bi}(-\mu)^2}\,d\mu .
\end{equation}
Here $\psi_\mu(r) = \mathrm{Bi}(-\mu)\mathrm{Ai}(-r-\mu) - \mathrm{Ai}(-\mu)\mathrm{Bi}(-r-\mu)$.

The spectral integral in \eqref{eqn:parabolan} is evaluated first.
It converges absolutely for fixed $u<t$ and $y>0$.
The integrals in \eqref{eqn:parabolaA} and in the formula for
$\mathcal J^{h_0}$ are also absolutely convergent.
\end{proposition}

\begin{proof}
Choose a smooth nonincreasing function $\chi:[0,\infty)\to[0,1]$
which equals one on $[0,1]$ and zero on $[2,\infty)$, and set
\[
h^{(b)}(t)=\int_0^t2\kappa s\,\chi(s/b)\,ds,\qquad t\geq0,
\]
with $h^{(b)}=-\infty$ on the negative half-line.
Each profile has a bounded derivative, agrees with $\kappa t^2$
for $t\leq b$, and is constant after $2b$. Moreover,
$0\leq h^{(b)}(t)\leq\kappa t^2$,
$0\leq(h^{(b)})'(t)\leq2\kappa t$, and
$h^{(b)}\uparrow h_0$ as $b\to\infty$.

For a nondecreasing profile, Lemma \ref{lem:killeddensity}(3),
applied with $d=0$, gives
\begin{equation}\label{eqn:monotonemass}
\int_0^\infty n_{u,t}(y)\,dy
\leq\frac1{\sqrt{\pi(t-u)}}.
\end{equation}
This applies both to the parabola and to all $h^{(b)}$.

For $|\eta|\leq B$, $\xi\geq a$, and any $0\leq H(t)\leq\kappa t^2$,
the Airy function bounds give constants $C,c>0$ such that
\begin{equation}\label{eqn:parabolauniform}
\begin{split}
\sup_{y\geq0}|\mathrm{Ai}'_{\eta-t}(\xi+y-H(t))|
&\leq Ce^{-\xi-ct^3},\\
|\mathrm{Ai}_{t-\eta}(\xi-H(t))|
&\leq Ce^{-\xi+Ct^2}.
\end{split}
\end{equation}
For the first bound, the cubic coefficient in the exponent at
$H(t)=\kappa t^2$ and $y=0$ is
\[
\kappa-\frac23-\frac23(1-\kappa)^{3/2}<0
\quad\text{when }0<\kappa<3/4.
\]
For large $t$, the exponent decreases with $\xi+y$ at a rate
at least two. We can therefore extract $e^{-\xi}$ and absorb
the polynomial factor from $\mathrm{Ai}'$; decreasing $H(t)$
also improves the bound. Bounded $t$ is covered by the usual
Airy decay. For the second bound, take the Airy contour to be
the vertical line $\Re z=d>B+2$. Its Gaussian integral is bounded
by $Ce^{-d\xi+dH(t)+d^2t}$.

Apply \eqref{eqn:Aduhamelfinite} to $h^{(b)}$, with terminal value of the $u$-variable
$2b$, and use \eqref{eqn:monotonemass}--\eqref{eqn:parabolauniform}.
Uniformly in $b$,
\begin{equation}\label{eqn:parabolaAuniform}
|A_u^{h^{(b)}}(\xi,\eta)|\leq Ce^{-\xi-cu^3},
\end{equation}
after adjusting $C,c$. For $u\geq2b$ only the zeroth term occurs,
and the same bound holds. For fixed $u$, the integrands in the
Duhamel formula agree with those of the parabola for $u<t<b$.
The remaining tails are bounded by a constant times
\[
e^{-\xi}\int_b^\infty
\frac{t e^{-ct^3}}{\sqrt{t-u}}\,dt,
\]
which tends to zero. Hence $A_u^{h^{(b)}}$ converges to
\eqref{eqn:parabolaA}, and that integral is absolutely convergent.
The calculation of the killed density above gives
\eqref{eqn:parabolan}.

The second bound in \eqref{eqn:parabolauniform}, together with
\eqref{eqn:parabolaAuniform}, bounds the rank-one integrand by
\[
Ce^{-\xi_1-\xi_2-cu^3+Cu^2},
\]
uniformly in $b$.
Thus the kernels converge pointwise, and all are bounded by
$Ce^{-\xi_1-\xi_2}$. After the same conjugation as in Lemma
\ref{lem:conjugationdecay}, dominated convergence of the Fredholm
series follows exactly as in Section \ref{sec:mainthmproof}.
Finally, the variational formula gives
\[
\mathcal L(h^{(b)};\eta,1)\uparrow\mathcal L(h_0;\eta,1).
\]
For fixed observation points and thresholds, the corresponding
events decrease to the event for $h_0$. Their probabilities
therefore converge to the required distribution, proving the
stated determinant.
\end{proof}

\begin{remark}[Larger curvature]\label{rem:parabolachecks}
The proof uses the negative cubic exponent in the first estimate
of \eqref{eqn:parabolauniform}. It does not cover $\kappa\geq3/4$.
The term $\mathcal{J}_0$ still has cubic decay $e^{-\frac43(1-\kappa)^{3/2}u^3}$ for $\kappa<1$.
However, the remaining terms in \eqref{eqn:parabolaA} do not share this
decay, since their Airy factor is evaluated at a later time $t>u$.
Balancing its growth against the decay of $n_{u,t}$ suggests
that this approach extends at most to $\kappa < 8/9$.
\end{remark}
\bigskip

\appendix

\section{Determinantal point processes and Fredholm determinants}\label{sec:Adet}
See \cite[Sections 2 and 4]{BorDPP} and \cite{Josurvey} for background on determinantal point processes.
Let $\mathcal X$ be a locally compact, complete, separable metric
space with Radon measure $\lambda$. Let $\mathcal D(\mathcal X)$
be its locally finite counting measures, with the sigma-algebra
generated by counts in relatively compact sets. A simple point
process $\Xi$ is \emph{determinantal} with kernel $K$ if, for every
bounded measurable compactly supported $f$ on $\mathcal X^k$,
\begin{equation}\label{eqn:dpp}
\int_{\mathcal D(\mathcal X)}\sum_{\substack{(x_1,\ldots, x_k) \in \xi^k \\ \,x_1, \ldots, x_k \; \text{distinct}}}
 f(x_1,\ldots,x_k)\,\Xi(d\xi)
=\int_{\mathcal X^k}f(x_1,\ldots,x_k)
 \det[K(x_i,x_j)]_{i,j=1}^k\,\prod_i\lambda(dx_i).
\end{equation}
The determinants
are the correlation functions of the point process, which determine the law under the
usual growth conditions \cite{Le}. On a discrete space we use
counting measure; the condition above then becomes
$\Xi(\{\xi:A\subset\xi\})=\det[K(x,y)]_{x,y\in A}$ for finite $A$.
We also use this correlation identity for signed measures of total
mass one, as in Section \ref{sec:BLPP}.

\subsection{Fredholm determinants}\label{sec:AFredholm}
For an integral kernel $F$, we use the Fredholm series
\begin{equation}\label{eqn:Fdet}
\det(I+F)_{L^2(\mathcal X,\lambda)}
=1+\sum_{k\geq1}\frac1{k!}\int_{\mathcal X^k}
\det[F(x_i,x_j)]_{i,j=1}^k\,\prod_i\lambda(dx_i).
\end{equation}
Throughout the paper, convergence follows from the separable bound
$|F(x,y)|\leq f(x)g(y)$, with $f,g\geq0$, one bounded and the
other integrable. Hadamard's inequality gives absolute convergence.
The same bound, uniform in $n$, gives convergence of the determinants
when $F_n\to F$ pointwise, by dominated convergence
\cite{Josurvey}. These statements concern the kernel series;
when the associated operator is trace class, we use its usual
Fredholm determinant.

Conjugating a kernel by $F(x,y)\mapsto c(x)F(x,y)/c(y)$, with
$c$ nonzero, leaves every determinant in \eqref{eqn:Fdet} and
\eqref{eqn:dpp} unchanged. We use conjugation to obtain the
separable bound above, and omit its factors in theorem statements.
For a determinantal process and measurable $J\subset\mathcal X$,
\[
\Xi(\{\xi:\xi\subset J\})
=\det(I-\chi_{J^c}K\chi_{J^c}),\qquad
\chi_{J^c}f(x)=\mathbf1_{x\notin J}f(x),
\]
whenever the Fredholm series is absolutely convergent
\cite{Josurvey}.

\section{The Eynard--Mehta theorem}\label{sec:AEM}
Consider a normalised, possibly signed measure on $(\mathcal X^n)^m$
with density
\[
\frac1Z\det[\Phi_1(i,x_j^1)]
\prod_{r=1}^{m-1}\det[\Phi_{r,r+1}(x_i^r,x_j^{r+1})]
\det[\Phi_m(x_i^m,j)],
\]
with respect to $\prod_{r=1}^m\lambda^{\otimes n}(dx^r)$.
All determinants are $n\times n$; assume the integrals converge
absolutely and $Z\ne0$. Products of kernels mean composition
against $\lambda$. Put
\[
\Phi_{i,j}=\Phi_{i,i+1}\cdots\Phi_{j-1,j}\quad(i<j),\qquad
\Phi_{i,i}=I,\qquad M=\Phi_1\Phi_{1,m}\Phi_m.
\]
Then $Z=(n!)^m\det M$, and the points $(x_i^r,r)$ form a
determinantal ensemble on $\mathcal X\times[m]$, with kernel
\begin{equation}\label{eqn:EMkernel}
K(x,i;y,j)
=\bigl(\Phi_{i,m}\Phi_mM^{-1}\Phi_1\Phi_{1,j}\bigr)(x,y)
-\Phi_{i,j}(x,y)\mathbf1_{i<j}.
\end{equation}
In particular, its probability (or signed mass) of having all
points in $J$ is $\det(I-\chi_{J^c}K\chi_{J^c})$.
The theorem and its signed version follow from the same determinant
algebra; see \cite{BR,EM,Josurvey,TW1} and
\cite[Theorem 4.2]{BorDPP}.

\section{Non-intersecting paths and random walks}\label{sec:ANIW}
\subsection{The Lindstr\"om--Gessel--Viennot lemma}
Let $\kappa(a,b)$ count directed paths from $a$ to $b$ in a locally
finite, acyclic, directed graph. Let $A=(a_1,\ldots,a_n)$ and
$B=(b_1,\ldots,b_n)$ have distinct entries. Assume these path counts
are finite and that any vertex-disjoint family of paths joining $A$ to a
permutation of $B$ always joins $a_i$ to $b_i$.
This will be the case for us due to planarity. Then,
\cite{GV,Lid}
\begin{equation}\label{eqn:LGV}
\det[\kappa(a_i,b_j)]_{i,j=1}^n
=\#\{\text{vertex-disjoint path families from $a_i$ to $b_i$}\}.
\end{equation}

\subsection{Nonintersecting random walks}\label{sec:NIW}
Let $P^t$ be the $t$-step kernel of a Bernoulli walk, which jumps
one unit right with probability $p$ and otherwise stays put.
On $\Z^n_<=\{x_1<\cdots<x_n\}$, the Vandermonde
$\Delta(x)=\prod_{i<j}(x_j-x_i)$ is positive and harmonic for $n$
independent walks killed at collision. Their Doob transform has
transition kernel \cite{KOCR,KMG}
\begin{equation}\label{eqn:NIW}
\mathbb P(X^{NIW}(t)=y\mid X^{NIW}(0)=x)
=\frac{\Delta(y)}{\Delta(x)}\det[P^t(x_i,y_j)]_{i,j=1}^n.
\end{equation}
The determinant is the killed transition kernel by the
Karlin--McGregor identity. Weakly ordered coordinates $X_i$ are
put in these strict coordinates by $Y_i=X_i-(n-i)$.
By the nonintersecting Bernoulli random walk process, we mean the process $X^{NIW} = (Y_1 < Y_2 < \cdots < Y_n)$
with transition probability \eqref{eqn:NIW}.

\section{The Andr\'eief--Heine and Cauchy--Binet identities}\label{sec:ACB}
For bounded integrable functions $f_i,g_j$ on a measure space
$(\mathcal X,\nu)$, Andr\'eief's identity is \cite{Josurvey}
\begin{equation}\label{eqn:CB}
\det\left[\int_{\mathcal X}f_i(x)g_j(x)\,\nu(dx)\right]_{i,j=1}^n
=\frac1{n!}\int_{\mathcal X^n}
\det[f_i(x_j)]\det[g_j(x_i)]\,\prod_i\nu(dx_i).
\end{equation}
If $\mathcal X$ is totally ordered, the integrand is symmetric
and vanishes when coordinates coincide. Thus, writing
$\mathcal X^n_<=\{x_1<\cdots<x_n\}$ and
$\mathcal X^n_\leq=\{x_1\leq\cdots\leq x_n\}$,
\begin{equation}\label{eqn:CBsym}
\frac1{n!}\int_{\mathcal X^n}\det[f_i(x_j)]\det[g_j(x_i)]\,d\nu^{\otimes n}
=\int_{\mathcal X^n_<}\det[f_i(x_j)]\det[g_j(x_i)]\,d\nu^{\otimes n},
\end{equation}
and likewise with $\mathcal X^n_\leq$.
For a kernel $k:\mathcal X\times\mathcal Y\to\R$ on countable
ordered sets, define its minor kernel by
\begin{equation}\label{eqn:kernelminor}
K(x,y)=\det[k(x_i,y_j)]_{i,j=1}^n,
\qquad x\in\mathcal X^n_<,\ y\in\mathcal Y^n_<.
\end{equation}
If $L,M$ are the corresponding minor kernels of $l$ and $kl$,
respectively, \eqref{eqn:CBsym} gives, whenever the sums converge
absolutely,
\begin{equation}\label{eqn:M}
M=KL.
\end{equation}
In particular, the minor kernel of $k^{-1}$ is the inverse of $K$.

\section*{Acknowledgement}
This work started in collaboration with B\'alint Vir\'ag, with the goal of a better understanding of formulas
appearing in the KPZ universality class. B\'alint and I have worked on this project, on and off, for the past five years!
Our discussions motivated several ideas in the paper, and I am very grateful to him for sharing his thoughts.
In the end, he wished not to be a coauthor. Nevertheless, I thank him sincerely for his role, without
which the paper would not exist.

\section*{AI usage disclosure}
The author worked on this project for the past several years and completed a final draft without using AI tools.
In the final month, the author used AI tools (Claude Opus 5.5) to do the following.
AI assisted in checking for correctness, performed a literature search and streamlined some proofs.
More significantly, it played a role in the proof of Theorem \ref{thm:MQRbridge} and
in the writing of Section \ref{sec:parabolaexample} by carrying out several technical steps.
The author retains responsibility for the correctness of proofs and the clarity of exposition.

\end{document}